\documentclass[12pt,reqno]{amsart}
\usepackage[shortlabels]{enumitem}
\usepackage{mathtools,amssymb,mathrsfs}
\usepackage{etoolbox,needspace,booktabs}
\usepackage{xcolor}
\usepackage[unicode,colorlinks,linkcolor=blue,citecolor=black,urlcolor=blue]{hyperref}
\IfFileExists{orcidlink.sty}{\usepackage{orcidlink}}{}
\ifdefined\orcidlink\else
  \DeclareRobustCommand{\orcidlink}[1]{%
    \href{https://orcid.org/#1}{%
      \begingroup
      \setlength{\unitlength}{1pt}%
      \begin{picture}(7,7)
        \put(3.5,3.5){\color[HTML]{A6CE39}\circle*{7}}%
        \put(0,0){\makebox(7,7){\color{white}\sffamily\bfseries
          \fontsize{5}{5}\selectfont iD}}%
      \end{picture}%
      \endgroup}}%
\fi
\usepackage{bookmark}
\makeatletter
\@ifundefined{subjclassname@2020}{%
  \@namedef{subjclassname@2020}{\textup{2020} Mathematics Subject Classification}%
}{}
\makeatother
\usepackage{mathptmx}
\usepackage[T1,OT1]{fontenc}
\allowdisplaybreaks
\expandafter\patchcmd\csname\string\proof\endcsname
  {\itshape}{\bfseries\itshape}{}{\PackageError{proofstyle}{Cannot style the proof label}{}}
\DeclareMathAlphabet{\headingmath}{OT1}{ptm}{b}{it}
\newcommand{\proofheading}[1]{%
  \textbf{\textit{#1.}}\nobreak\enspace\ignorespaces}
\newcommand{\firstproofstep}[2]{\proofheading{Step~#1.\enspace #2}}
\newcommand{\proofstep}[2]{%
  \par\Needspace{3\baselineskip}%
  \addvspace{\medskipamount}%
  \noindent\firstproofstep{#1}{#2}}
\AtBeginDocument{%
  \ifdefined\NewCommandCopy
    \NewCommandCopy{\originalcite}{\cite}%
  \else
    \let\originalcite\cite
  \fi
  \renewcommand{\cite}[2][]{\begin{NoHyper}%
    \ifstrempty{#1}{\originalcite{#2}}{\originalcite[#1]{#2}}%
    \end{NoHyper}}}
\newcommand{\R}{\mathbb R}
\newcommand{\Z}{\mathbb Z}
\newcommand{\T}{\mathbb T}
\newcommand{\eps}{\varepsilon}
\theoremstyle{plain}
\numberwithin{equation}{section}
\newtheorem{theorem}{Theorem}[section]
\newtheorem{lemma}[theorem]{Lemma}
\newtheorem{proposition}[theorem]{Proposition}
\newtheorem{corollary}[theorem]{Corollary}
\theoremstyle{remark}
\newtheorem{remark}[theorem]{Remark}
\newtheorem{introremark}{Remark}[section]
\hypersetup{pdfstartview={},
  pdftitle={Sharp Strichartz estimates and global well-posedness for the periodic quintic nonlinear Schr\"odinger equation},
  pdfauthor={Fan Xu, Bo Yang, Lei Zhang},
  pdfsubject={Short-time Strichartz estimates and global well-posedness}}
\begin{document}
\title[Sharp Strichartz estimates and the periodic quintic NLS]{Sharp Strichartz estimates and global well-posedness\\[3pt]
for the periodic quintic nonlinear Schr\"odinger equation}
\author[Fan Xu]{Fan Xu\texorpdfstring{\textsuperscript{\orcidlink{0009-0003-2040-5339}}}{}}
\author[Bo Yang]{Bo Yang\texorpdfstring{\textsuperscript{\orcidlink{0009-0000-1561-883X}}}{}}
\author[Lei Zhang]{Lei Zhang\texorpdfstring{\textsuperscript{\orcidlink{0000-0003-1514-3795}}}{}}
\address{School of Mathematics and Statistics,
  Hubei Key Laboratory of Engineering Modeling and Scientific Computing,
  Huazhong University of Science and Technology, Wuhan 430074, Hubei, P.R. China.}
\email[Fan Xu]{\nolinkurl{2026510746@hust.edu.cn}}
\email[Bo Yang]{\nolinkurl{boyang_0717@hust.edu.cn}}
\email[Lei Zhang]{\nolinkurl{lei_zhang@hust.edu.cn}}
\subjclass[2020]{35Q55, 35B30, 35B35, 42A05, 11B30}
\keywords{Periodic quintic nonlinear Schr\"odinger equation, global well-posedness, inverse Strichartz estimate, profile decomposition, near resonances.}
\date{}
\begin{abstract}
We study the mass-critical nonlinear Schr\"odinger equation on the circle
\[
 i\partial_t u+\partial_x^2u=\mu |u|^4u,\quad x\in\T,\quad \mu\in\{1,-1\}.
\]
In the defocusing case \((\mu=1)\), we establish global
well-posedness in \(H^s(\T)\) for every \(s>0\) and arbitrary
initial mass, settling the positive-regularity part of the
conjecture of Christ~et~al.~\cite[p.~4]{CCT}. In the focusing
case \((\mu=-1)\), we obtain the same conclusion for initial
mass strictly below that of the ground state on the line,
a threshold shown to be sharp by the blow-up example of
Ogawa and Tsutsumi~\cite{OT}. At the heart of the proof is
a sharp \(L^6\) Strichartz estimate for the free evolution on
the circle, together with its inverse. For data supported on
an arbitrary set of \(m\) Fourier modes, we obtain a lossless
bound on the optimal time scale \((\log(2+m))^{-1}\), long
enough to iterate the local Sobolev estimates globally.
On intervals of smaller order, the inverse estimate shows that
if the \(L^6\) norm of a free solution of unit mass stays bounded
away from zero, then a wave packet captures a fixed fraction of
the mass. This concentration gives rise to profiles on the line,
whose nonlinear evolution we control by Dodson's scattering
theorems~\cite{DodsonF,DodsonD}.
\end{abstract}
\maketitle
\begingroup
\value{tocdepth}=1\relax
\tableofcontents
\endgroup

\section{Introduction}

We study the quintic nonlinear Schr\"odinger equation on the circle \(\T=\R/(2\pi\Z)\),
\begin{equation}\label{eq:nls}
 \begin{cases}
  i\partial_t u+\partial_x^2u=\mu |u|^4u,\quad (t,x)\in\R\times\T,\\
  u(0,x)=u_0(x),
 \end{cases}
 \quad \mu\in\{1,-1\},
\end{equation}
where the sign \(\mu=1\) corresponds to the defocusing equation and
\(\mu=-1\) to the focusing equation. With Lebesgue measure on \(\T\),
the conserved mass and energy of a smooth solution are
\[
 M(u)=\int_\T |u|^2\,dx,\quad
 \mathcal E(u)=\frac12\int_\T |u_x|^2\,dx+\frac{\mu}{6}\int_\T |u|^6\,dx .
\]
In the defocusing case these quantities control the \(H^1\) norm,
but the energy can be infinite for data in \(H^s\) with \(0<s<1\).
The difficulty in continuing a solution at this regularity is
already apparent on the line, where the scaling
\(u(t,x)\mapsto\sqrt{\lambda}u(\lambda^2t,\lambda x)\) preserves
both mass and the spacetime \(L^6\) norm. Concentration on a short
arc of the circle can therefore produce a large \(L^6\) norm
even on an arbitrarily short time interval.

In connection with their instability result for \(s<0\),
Christ~et~al.~\cite[p.~4]{CCT} conjectured local and global
well-posedness in \(H^s(\T)\) for all \(s\ge0\), discussing both
signs with the opposite time convention. Bourgain's local theory
\cite{Bourgain} reduces the question for \(s>0\) to global
continuation. We prove global well-posedness for every \(s>0\)
at arbitrary mass in the defocusing case and strictly below the
mass of the ground state on the line in the focusing case.
The proof rests on a sharp short-time \(L^6\) Strichartz estimate
and an inverse estimate that detects concentration on still
shorter intervals.

For defocusing data of arbitrary mass, Bourgain \cite{BourgainI}
combined normal forms with the \(I\)-method to control the energy
of a smoothed solution. Refined bilinear estimates
\cite{DSPST} and a decomposition of the resonant energy increment
\cite{LWX} improved the regularity threshold, which Dodson
\cite[Theorem~1]{DodsonT} lowered to \(s>1/3\) using long-time
Strichartz estimates. The difficulty at lower regularity is that
the gain in the energy increment must offset the increasing cost
of smoothing the data.

For small mass, short-time \(L^6\) estimates led Schippa
\cite{Schippa} to \(s>1/3\) and McConnell \cite{McConnell}
to \(s>131/624\). Skouloudis and Yu \cite[Theorems~1.1 and~1.2]{SY}
obtained a uniform estimate for frequencies up to \(N\) on
intervals of length \((\log N)^{-C}\) for some \(C>1\).
Combined with the \(I\)-method, this gave global well-posedness
for both signs and all \(s>0\) at sufficiently small mass.
They asked whether refined trilinear estimates could remove
the smallness assumption in the defocusing case \cite[p.~5]{SY}.

The role of the time interval can already be seen in
Bourgain's estimates \cite{Bourgain} for the \(L^6\) norm over a
full period. His upper bound loses an arbitrarily small power of
the frequency cutoff, while his example of consecutive modes
forces a logarithmic loss. Deng~et~al.~\cite[Corollary~1.2]{DFGGL} and,
independently, Li and Yung \cite[Theorem~1.2]{LY} proved that the
sharp uniform loss for sets of \(m\) modes is \((\log(2+m))^{1/6}\),
with no restriction on their spacing. In the related problem of
\(\ell^2(L^6)\) decoupling for the parabola, Du \cite{DuSharp}
obtained the sharp loss \((\log N)^{1/6}\) for caps of dimensions
\(N^{-1}\times N^{-2}\), following work of Bourgain and Demeter
\cite{BD}, Guth~et~al.~\cite{GMW} and Guo~et~al.~\cite{GLY}.

Even on intervals where the logarithmic loss disappears, the free
evolution of large data can concentrate. For the cubic equation on
\(\T^2\), Herr and Kwak combined a sharp short-time \(L^4\) estimate
\cite[Theorem~1.2]{HKsmall} with an inverse estimate
\cite[Theorem~1.4]{HK} to describe such concentration in terms of
profiles on \(\R^2\). As Dodson \cite[p.~2]{DodsonT} observed, it
is natural to seek a one-dimensional analogue. The difficulty here
is that the sixth moment involves pairs of triples in place of the
rectangles counted by the fourth moment, and even approximate
resonances contribute on short intervals.

\subsection{Main results}
Our first result gives global well-posedness for every \(s>0\),
with a restriction on the mass only in the focusing case. To state
this restriction, we recall that the positive even ground state
\(Q\) on the line satisfies
\[
 -Q''+Q-Q^5=0,\quad Q(x)=\frac{\sqrt[4]{3}}{\sqrt{\cosh(2x)}},\quad
 M_{\R}(Q)=\|Q\|_{L^2(\R)}^2=\frac{\sqrt{3}\pi}{2}.
\]
For either sign, we call \(u\in C_tH^s_x\) a distributional
solution if \(|u|^5\in L^1_{\mathrm{loc}}\) in spacetime,
\(u\) solves \eqref{eq:nls} in distributions and
\(u(t)\to u_0\) in \(H^s\) as \(t\to0\).

\begin{theorem}[Global well-posedness]\label{gwp}
Let \(s>0\) and \(u_0\in H^s(\T)\), with arbitrary mass if \(\mu=1\)
and with \(M(u_0)<M_{\R}(Q)\) if \(\mu=-1\).
Then \eqref{eq:nls} admits a unique distributional solution
\(u\in C(\R,H^s(\T))\), with uniqueness on every compact time
interval containing zero. On each compact interval \(J\), the
solution is mild and belongs to \(L^6(J\times\T)\cap Y^s(J)\),
where \(Y^s\) is the Fourier variation space defined in
Section~\ref{sec:continuation}. For every \(A>0\) the solution
map into \(C([-A,A],H^s(\T))\) is Lipschitz on bounded subsets
of \(H^s(\T)\), subject in the focusing case to a uniform bound
\(\|u_0\|_2\le M_0<\|Q\|_{L^2(\R)}\).
\end{theorem}

For defocusing data of arbitrary mass, Theorem~\ref{gwp} covers
the range \(0<s\le1/3\) left open by Dodson's result
\cite{DodsonT}. It thereby settles the defocusing case of the
conjecture of Christ~et~al.~\cite[p.~4]{CCT} for every \(s>0\)
and answers the global well-posedness question discussed by
Deng~et~al.~\cite[Section~1.1, p.~5]{DFGGL}. Our profile argument
removes the small-mass hypothesis of Skouloudis and Yu \cite{SY}
for the defocusing equation and extends their focusing result
to all masses below \(M_{\R}(Q)\). The blow-up example of
Ogawa and Tsutsumi \cite{OT} shows that equality cannot be included
(see \cite[Theorem~4]{BGT} and Remark~\ref{rem:focusing-threshold}).
Table~\ref{tab:gwp} compares these results with earlier work.

\begin{table}[!htb]
\centering
\small
\renewcommand{\arraystretch}{1.30}
\begin{tabular*}{\linewidth}{@{\extracolsep{\fill}}lccc@{}}
\toprule
\textbf{Work} & \textbf{Equation} & \textbf{Initial mass \(M(u_0)\)} & \textbf{Sufficient regularity} \\
\midrule
Bourgain (2004) \cite{BourgainI} & Defocusing & Arbitrary & \(s>\frac{1}{2}\) \\
De~Silva~et~al.~(2007) \cite{DSPST} & Defocusing & Arbitrary & \(s>\frac{4}{9}\) \\
Li~et~al.~(2011) \cite{LWX} & Defocusing & Arbitrary & \(s>\frac{2}{5}\) \\
Dodson (2026) \cite{DodsonT} & Defocusing & Arbitrary & \(s>\frac{1}{3}\) \\
Skouloudis and Yu (2026) \cite{SY} & Both signs & Sufficiently small & \(s>0\) \\
\midrule
\textbf{Theorem~\ref*{gwp}} & Defocusing & Arbitrary & \(\boldsymbol{s>0}\) \\
\textbf{Theorem~\ref*{gwp}} & Focusing & \(M(u_0)<M_{\R}(Q)\) & \(\boldsymbol{s>0}\) \\
\bottomrule
\end{tabular*}
\par\addvspace{\abovecaptionskip}
\setlength{\belowcaptionskip}{0pt}
\caption{Selected global well-posedness results for the quintic NLS on \(\T\)}
\label{tab:gwp}
\end{table}

\begin{introremark}[Uniqueness and the solution class]\label{intro:uniqueness}
The Lipschitz bound gives continuous dependence in \(C_tH^s_x\)
as in Christ~et~al.~\cite[p.~1]{CCT} and identifies the solution map
as the unique continuous extension of the smooth flow. Uniqueness
among distributional solutions in \(C_tH^s_x\) requires no
a priori \(L^6_{t,x}\) or \(Y^s\) bound. For \(s\ge3/10\), the embedding
\(H^s(\T)\subset L^5(\T)\) ensures local integrability of the
nonlinearity, and local uniqueness in \(C_tH^s_x\) is due to
Kishimoto \cite[Theorem~1.1]{Kishimoto}. For \(0<s<3/10\),
Proposition~\ref{auto:uniq} derives both bounds from the equation
when \(|u|^5\in L^1_{\mathrm{loc}}\).
\end{introremark}

To iterate the local theory in the proof of Theorem~\ref{gwp},
we need a lossless Strichartz estimate on intervals whose lengths
have divergent sum. This leads to the short-time problem
discussed by Skouloudis and Yu \cite[p.~3]{SY}, Dodson
\cite[(3.16)]{DodsonT} and Deng~et~al.~\cite[(1.18)]{DFGGL}.
For frequencies up to \(N\), the question is whether restricting
time to an interval of length \((\log N)^{-1}\) removes the
logarithmic loss and yields
\begin{equation}\label{intro:forward}
 \|e^{it\partial_x^2}P_{\le N} f\|_{L^6([0,(\log N)^{-1}]\times\T)}
 \lesssim \|f\|_{L^2(\T)},\quad N\ge 2 .
\end{equation}
Here \(P_S\) projects onto the modes \(e_k(x)=e^{ikx}/\sqrt{2\pi}\),
\(k\in S\subset\Z\), and \(P_{\le N}=P_{[-N,N]\cap\Z}\).
The notation \(A\lesssim B\) means that \(A\le CB\), with subscripts
indicating the dependence of \(C\), and \(A\asymp B\) means that
both \(A\lesssim B\) and \(B\lesssim A\) hold.

Theorem~\ref{linear} extends \eqref{intro:forward} to arbitrary
sets of \(m\) modes on the time scale \((\log(2+m))^{-1}\).
For large data, the resulting bound need not be small enough for
a perturbative argument. On intervals of smaller order, the inverse
estimate shows that a free solution of unit mass whose \(L^6\) norm
stays bounded away from zero must concentrate a fixed fraction of
its mass in a single wave packet. We use this concentration to extract
profiles on \(\R\) in Section~\ref{sec:nlprofiles}.

To state both estimates, we work on \(\T_1=\R/\Z\), write
\(e(z)=\exp(2\pi i z)\) and set
\[
 Ea(x,t)=\sum_{n\in\Z}a_n e(nx+n^2t),\quad
 E_Ia=E(\mathbf{1}_I a),\quad
 \mathcal P_J(a)=\sup_{\substack{I,\ t\in J\\x\in\T_1}}
 \frac{|E_Ia(x,t)|}{\sqrt{|I|}},
\]
where \(I\) ranges over nonempty finite intervals of consecutive
integers. The factor \(\sqrt{|I|}\) normalizes the packets across
scales, and continuity allows us to replace \(J\) by its closure.

\begin{theorem}[Sharp short-time Strichartz estimate and its inverse]\label{linear}
Let \(S\subset\Z\) be a finite set of cardinality \(m\), let \(a\)
be a sequence supported on \(S\) and let \(J\) be a bounded time
interval of length \(T\).

\smallskip
\noindent\textup{(i)} \textbf{Forward estimate.}
For every such \(S\), \(a\) and \(J\), we have
\begin{equation}\label{lin:forward}
 \|Ea\|_{L^6(\T_1\times J)}
 \lesssim (1+T\log(2+m))^{\frac{1}{6}}\|a\|_{\ell^2}.
\end{equation}

\noindent\textup{(ii)} \textbf{Inverse estimate.}
Consider a sequence of such triples \((S_j,a^{(j)},J_j)\)
with \(\|a^{(j)}\|_{\ell^2}\le1\) and
\(|J_j|\log(2+\#S_j)\to0\). If
\(\mathcal P_{J_j}(a^{(j)})\to0\), then
\begin{equation}\label{lin:inverse}
 \|Ea^{(j)}\|_{L^6(\T_1\times J_j)}\longrightarrow0 .
\end{equation}
\end{theorem}

\begin{introremark}[Formulation in terms of the Schr\"odinger flow]\label{intro:formulations}
In the original variables, \eqref{lin:forward} gives
\[
 \|e^{it\partial_x^2}P_S f\|_{L^6(J\times\T)}^6
 \lesssim \big(1+|J|\log(2+m)\big)\|P_S f\|_2^6 .
\]
This recovers \eqref{intro:forward} for \(S=[-N,N]\cap\Z\)
and the full-period estimate of \cite{DFGGL,LY} for general \(S\).
In these variables, \eqref{lin:inverse} has the following equivalent
form, proved in Section~\ref{sec:free-consequences}. For every \(\eps>0\)
there exist \(\delta_\eps,c_\eps>0\) such that if
\[
 \|P_S f\|_2=1,\quad |J|\log(2+m)\le\delta_\eps,\quad
 \|e^{it\partial_x^2}P_S f\|_{L^6(J\times\T)}\ge\eps ,
\]
then some nonempty finite interval \(I\) of consecutive integers satisfies
\begin{equation}\label{intro:inverse}
 \sup_{(t,x)\in J\times\T}
  |(e^{it\partial_x^2}P_I P_S f)(x)|\ge c_\eps \sqrt{|I|}.
\end{equation}
\end{introremark}

\begin{introremark}[Optimality of the time scale]\label{intro:optimal}
The time scale \(T\log(2+m)=O(1)\) for the lossless forward
estimate is optimal. Indeed, a lossless bound on intervals of
length \(0<T\le1\), uniform over all sets of \(m\) modes, would
give a full-period sixth moment of \(O(T^{-1})\) for normalized
data by subdivision. Since \(m\) consecutive modes
can give a sixth moment of order \(\log(2+m)\) \cite{BB,Bourgain},
this forces \mbox{\(T\lesssim(\log(2+m))^{-1}\)}.
For the inverse estimate, the stronger condition
\(T\log(2+m)\to0\) in \eqref{lin:inverse} reflects the dependence
of \(\delta_\eps\) on \(\eps\) in Remark~\ref{intro:formulations}.
Indeed, for any fixed \(\tau>0\), Remark~\ref{six:sharp-time}
constructs widely spaced modes for which the sixth moment stays
above \(c\tau\) on intervals of length \(\frac{\tau}{\log(2+m)}\)
while the packet supremum tends to zero.
\end{introremark}

To count the near resonances underlying Theorem~\ref{linear},
let \(\mathbf n\in\Z^6\) and write
\[
 \Delta_j(\mathbf n)=\sum_{i=1}^3(n_i^j-n_{i+3}^j),\quad j=1,2.
\]
Over a full period the sixth moment of \(E\mathbf 1_S\) counts
solutions of \(\Delta_1=\Delta_2=0\) in \(S^6\)
\cite[Corollary~1.5]{DFGGL}. On an interval of length \(T=H^{-1}\),
spatial integration still imposes \(\Delta_1=0\), but phases with
\(|\Delta_2|\le H\) need not cancel. The weighted bound \eqref{six:weighted} for
these near resonances is equivalent to \eqref{lin:forward}.
When all six weights coincide and \(H\) is sufficiently large
compared with \(\log(2+m)\), the inverse estimate shows that
a count comparable to the upper bound forces the common weight
to concentrate on a frequency interval.

\begin{corollary}[Weighted six-wave near resonances]\label{cor:six}
Let \(H\ge1\) and let \(a^{(1)},\ldots,a^{(6)}\) be supported on a finite set \(S\subset\Z\) of cardinality \(m\). Then
\begin{equation}\label{six:weighted}
 \sum_{\substack{\Delta_1(\mathbf n)=0\\|\Delta_2(\mathbf n)|\le H}}
       \prod_{i=1}^6 |a^{(i)}_{n_i}|
 \ \lesssim\ (H+\log(2+m))\prod_{i=1}^6\|a^{(i)}\|_{\ell^2}.
\end{equation}
For \(a^{(i)}=\mathbf{1}_S\) and \(S=\{1,\ldots,m\}\), the two sides are comparable uniformly for \(1\le H\le m^2\).

Moreover, for each \(\eta>0\) there exist constants \(C_\eta,c_\eta>0\) with the following property. If \(H\ge C_\eta\log(2+m)\), \(a^{(i)}=a\), \(\|a\|_{\ell^2}=1\) and the sum in \eqref{six:weighted} is at least \(\eta H\), then there exists an interval \(I\) of consecutive integers such that
\begin{equation}\label{six:inverse}
               \sum_{n\in I}|a_n|\ge c_\eta \sqrt{|I|}.
\end{equation}
In particular, for \(a=m^{-1/2}\mathbf{1}_S\) we have \(|I|\asymp_\eta m\) and \(\#(S\cap I)\gtrsim_\eta m\).
\end{corollary}

In the proof of Theorem~\ref{gwp}, the forward bound sets the time
scale for continuation, while the inverse bound detects concentration
if uniform \(L^6\) control fails on shorter intervals.

\subsection{Strategy of the proof}

To see why the logarithmic time scale suffices, fix \(s>0\) and
a bound \(M_0\) for \(\|u_0\|_2\), with \(M_0<\|Q\|_{L^2(\R)}\)
in the focusing case. For all sufficiently large \(R\) we seek
\[
 \|u(0)\|_{H^s}\le R^s
 \quad\Longrightarrow\quad
 \sup_{0\le t\le \frac{c}{\log R}}\|u(t)\|_{H^s}\le (CR)^s .
\]
Here \(0<c\le1\) and \(C>1\) depend only on \(s,M_0\).
A bound on every initial subinterval of existence suffices,
since the local theory then extends the solution to the right
endpoint. Conservation of mass allows us to repeat the argument
at scales \(C^jR\). The time increments
\(\frac{c}{\log R+j\log C}\) have divergent sum, whereas replacing
\(\log R\) by \((\log R)^{1+\eps}\) would give a convergent series
for every \(\eps>0\).

By Proposition~\ref{nl:persist} and Lemma~\ref{nl:localflow}, it
suffices to bound the \(L^6\) norm uniformly on these intervals.
Here and below we abbreviate \(L^p(J\times\T)\) to \(L^p(J)\)
when the spatial domain is clear. Under a prescribed spacetime
bound, \eqref{nl:pers} gives \(\|P_{>R^2}u\|_{L^6(J)}=O(R^{-s})\)
on each such interval \(J\). For the remaining
\(m=2\lfloor R^2\rfloor+1\) modes and \(T=\frac{c}{\log R}\),
we have \(T\log(2+m)\to2c\). Hence \eqref{lin:forward} controls
the free evolution and, by duality, the projected Duhamel
integral \eqref{nl:ret}. At large mass this bound need not be
small, and the limit \(2c\) precludes a direct application of
\eqref{lin:inverse}. If the uniform spacetime bound failed for
every \(c>0\), we could let \(c\downarrow0\) and find solutions
with \(R_n\to\infty\) and unbounded \(L^6\) norms on
\(J_n=[0,T_n]\) with \(T_n\log R_n\to0\). The projected data
would then satisfy the time-scale hypothesis of the inverse
estimate.

To see how the two parts of Theorem~\ref{linear} distinguish
concentration from repeated interactions, we decompose \(|Ea|^2\)
into products of waves on pairs of frequency intervals.
The Whitney summation \eqref{lin:whitney} retains the mass of
each interval, reducing the main estimate to two waves with
coefficient norms at most one on intervals of width \(D\)
separated by a distance between \(D\) and \(2D\).
On a time interval \(J\) of length \(T\le1\)
centered at zero, packets of width \(d=\lfloor T^{-1/2}\rfloor\)
have bounded quadratic phase in their moving frames.
For \(D\ge C_0d\), averaging along the packet trajectories
gives the initial densities \(B_1,B_2\) in \eqref{lin:B}.
For the set \(A_\alpha\) where both amplitudes exceed a fixed
multiple of \(\alpha\), Lemma~\ref{lin:initial} gives, for every
\(\beta>0\),
\[
 \alpha^6|A_\alpha|
 \lesssim T\beta^2+
 \alpha^2\int_{\T_1\times 3J}
 \mathbf 1_{\{B_1+B_2>\beta\}} B_1B_2\,dx\,dt .
\]
The integral measures simultaneous concentration at the initial
scale, while \(T\beta^2\) accounts for all subsequent scales.
To separate these contributions we first truncate the packets
at a large multiple of \(\beta/\alpha\). Building on the
packet projections and quartic identity of Du~\cite{Du}, we
smooth subsequent cutoffs along each packet trajectory. This
bounds the errors in the quartic identity by the energy removed
at each scale and yields the variance estimate \eqref{lin:variance}.
Testing density increments on disjoint stopping squares and
combining this estimate with directional derivative bounds
gives \eqref{lin:stop} without a maximal estimate.

For the forward estimate, we bound \(B_1B_2\) by
\(\frac14(B_1+B_2)^2\) and use orthogonality in time at each
nonzero spatial frequency. At each dyadic level of comparable
amplitudes, removing large coefficients and choosing \(\beta\)
according to the coefficient sizes gives the bound
\(O(T+p_\alpha)\) in \eqref{lin:levels}, with
\(\sum_\alpha p_\alpha\lesssim1\). Since a wave on \(m\) modes
has amplitude at most \(\sqrt m\), only \(O(\log(2+m))\) levels
above unit amplitude contribute \(T\). Absorbing the contribution
of widely differing amplitudes gives the factor \(1+T\log(2+m)\)
in the sixth moment, independently of the spacing of the modes.

For the inverse estimate we retain the product \(B_1B_2\),
since either density may be large where the other is small.
When \(T\log(2+m)\to0\), a refinement of the summation leaves
only a bounded number of levels up to an arbitrarily small error.
At a nonempty level the vanishing packet supremum of one of the
original waves implies \(D/\alpha^2\to\infty\). Choosing
\(\beta=\kappa d\) makes the first term at most \(\kappa^2\).
For fixed \(\kappa>0\), a nonvanishing integral term would force
both families to concentrate together at \(\gtrsim D/\alpha^2\)
times separated by at least \(2/D\). The retained coefficients
control the distribution of packet velocities, and Fourier analysis
in velocity forces the discretized times to have large additive
energy. The Balog--Szemer\'edi--Gowers and Freiman theorems then
give a large subset with a bound on the number of times in any
short interval. Testing at two widely separated Fourier frequencies
forces too many near coincidences of linear combinations of times
for this bound to hold. Lemma~\ref{lin:incidence} rules out
such a set of times, yielding the decay in
Lemma~\ref{lin:simultaneous}. Letting \(\kappa\) tend to zero
and summing over Whitney pairs yields \eqref{lin:inverse}.

\Needspace{5\baselineskip}
Returning to the sequence on \(J_n\), we apply the inverse
estimate whenever the free evolution of a remainder has a
nonvanishing \(L^6\) norm. We remove a slowly growing number of
the largest Fourier coefficients at negligible cost in \(L^6(J_n)\)
to force the detected packet width to diverge. Restoring those
coefficients changes the normalized
pairing by \(o(1)\), so rescaling yields a nonzero weak limit in
\(L^2(\R)\). Iterating this extraction gives the profile decomposition
in Proposition~\ref{nl:decomp}. In the focusing case mass decoupling
keeps each profile strictly below the mass of the optimizer \(Q\)
in the sharp Gagliardo--Nirenberg inequality \cite{Weinstein}.
Thus Dodson's scattering theorems \cite{DodsonF,DodsonD} give a
finite \(L^6(\R^2)\) norm for every nonlinear profile in either case.

Since the rescaled intervals may be arbitrarily long, we transfer
the Euclidean solutions to the circle by combining periodization on
bounded rescaled intervals with the decay in
Lemma~\ref{lin:profile-decay} obtained from quadratic exponential
sums near rational times.
This also gives the comparison of Duhamel integrals in
\eqref{nl:duh}. The small-data estimate and orthogonality give
a common \(L^6\) bound for each fixed finite sum of transferred
profiles once \(n\) is sufficiently large. The mixed terms
vanish as \(n\to\infty\) for a fixed number of profiles, after
which \eqref{nl:remainder} makes the error in the projected
equation small as the number of profiles increases.

We can now compare the periodic solution with the sum of profiles
up to the first time its \(L^6\) norm reaches a fixed threshold
above their common bound. On this initial interval \eqref{nl:pers}
controls the high-frequency tail by \(O(R_n^{-s})\), so stability
of the projected equation keeps the norm strictly below the
threshold. This contradiction yields the uniform spacetime bound
needed for global continuation. Finitely many iterations on each
compact time interval also propagate the local Lipschitz bound.

To prove uniqueness in Theorem~\ref{gwp}, we still need spacetime
control of an arbitrary distributional solution. On each compact
interior interval \(I\), local integrability of \(|u|^5\) gives
\[
 Z_A=\int_{I\times\T}\min\{|u|^6,A|u|^5\}\,dx\,dt<\infty
 \quad (A>0).
\]
Below amplitude \(A\) this truncated moment controls the
nonlinearity in \(L^{6/5}\), while above
\(A\) the \(L^1\) estimate controls the variation of individual
Fourier coefficients in the interaction representation. For \(s>0\)
the decay of the mass on frequency shells allows us to absorb
the high-frequency contribution before taking \(A\to\infty\).
The resulting \(L^6\) bound yields variation control at regularity
\(s/2\), where local uniqueness identifies the distributional
solution with the \(H^s\) flow. Continuity in \(H^s\) extends the
identity to the endpoints.

\subsection{Organization}
In Section~\ref{sec:linear} we prove Theorem~\ref{linear},
establish the optimality of the time scale and derive
Corollary~\ref{cor:six}. Section~\ref{sec:continuation} develops
the local theory and proves uniqueness for distributional
solutions. In Section~\ref{sec:nlprofiles} we transfer the
Euclidean spacetime bounds to the circle, complete the proof
of Theorem~\ref{gwp} and show that the focusing mass threshold
is sharp.

\section{Short-time Strichartz estimates and near resonances}\label{sec:linear}

Both parts of Theorem~\ref{linear} reduce to estimating products
of two free solutions with separated Fourier supports. We isolate
the contribution of the initial frequency scale because the two
arguments differ there. For \eqref{lin:forward} we sum over
coefficient sizes, whereas for \eqref{lin:inverse} we bound the
number of separated times at which the solutions can concentrate
together. All coefficient sequences in this section have finite
support.

\subsection{A tangential cutoff and its variance}\label{sec:mask}

To track local energy as the caps on the parabola widen, we use
the packet projections and quartic identity of Du
\cite[Sections~2 and 4]{Du}. We smooth the cutoff in the direction
tangent to each packet. This lets us control the \(L^1\) norm of
two normal derivatives of the discarded part by the energy lost
at the same scale, even when both derivatives in the quartic
identity fall on that factor.

To describe the construction, we write \(Z=(X,Y)\in\R^2\) and
\(\zeta=(\xi,\eta)\in\R^2\) for the physical and Fourier variables,
respectively. We use \(dZ=dX\,dY\) and \(d\zeta=d\xi\,d\eta\). With \(D_X=(2\pi i)^{-1}\partial_X\) and the analogous
convention for \(D_Y\), we introduce the operators
\[
 \mathcal N_c=D_Y-2cD_X+c^2,\quad \mathcal P=D_Y-D_X^2
 =\mathcal N_c-(D_X-c)^2 .
\]
Suppose finitely many Schwartz functions \(g_\theta\) satisfy
\[
 |\xi-\gamma_\theta|\le L\delta,\quad |\eta-\xi^2|\le L\delta^2
 \quad\text{on }\operatorname{supp}\widehat g_\theta,\quad
 |\gamma_\theta|\le6,\quad
 |\gamma_\theta-\gamma_{\theta'}|\ge\delta\quad(\theta\ne\theta').
\]
Let \(\|g_\theta\|_\infty\le\Lambda\) for all \(\theta\), with
\(\Lambda>0\), and set \(h_0=\sum_\theta g_\theta\). Fix an energy
bound \(E_*\ge\sum_\theta\|g_\theta\|_2^2+\|h_0\|_2^2\).
For a fixed \(0<r_*<1\), we use the scales \(r_j=K^j\delta\),
\(0\le j\le J_*\), with \(K\delta<r_*\) and
\(r_{J_*}<r_*\le Kr_{J_*}\). The choice of the integer \(K\ge2\)
depends only on \(L\) and the fixed cutoffs.

\begin{lemma}\label{lin:mask}
There are Schwartz functions \(h_j\) with \(\|h_j\|_2^2\le E_*\)
and Fourier support within \(4r_j\) of that of \(h_0\), and an even
probability kernel \(\kappa_r(Z)=r^2\kappa(rZ)\) with
\(\kappa(Z)\asymp(1+|Z|)^{-8}\) and \(\widehat\kappa\) supported in
the ball of radius two. To describe the energy retained and discarded
at each scale, set \(H_r(h)=\kappa_r*|h|^2\) and
\[
 C_j=H_{r_j}(h_{j-1})-H_{r_j}(h_j),\quad
 M_j=H_{r_j}(h_j)+\sum_{b=1}^j C_b .
\]
For \(1\le j\le J_*\) the losses \(C_j\) are nonnegative, and for
\(0\le j\le J_*\) the densities \(M_j\) satisfy
\(|h_0-h_j|\lesssim M_j/\Lambda\) and
\(M_j(Z)\lesssim(1+r_j|Z-Z'|)^8 M_j(Z')\).
Moreover, at each scale \(r=r_j\), \(j\ge1\), the centers
\(c_k=(k+1/2)r\) determine a decomposition \(h_{j-1}=\sum_k f_k\) with
\(|c_k|\lesssim1\) for active indices and
\begin{equation}\label{lin:tangent}
 \operatorname{supp}\widehat f_k\subset\{|\xi-c_k|\le2r\},\quad
 \sum_k\|f_k\|_2^2\le E_*,\quad
 \|\mathcal N_{c_k} f_k\|_\infty+r^2\|f_k\|_\infty\lesssim r^2\Lambda .
\end{equation}
Finally, with \(w(z)=e^{-\pi z^2}-e^{-\pi K^2z^2}\), the variance satisfies
\begin{equation}\label{lin:variance}
 \sum_{j=1}^{J_*}\int_{\R^2} w\bigl(\tfrac{\xi}{r_j}\bigr)
 \big|\widehat{|h_{j-1}|^2}(\xi,\eta)\big|^2\,d\xi\,d\eta
 \lesssim\Lambda^2 E_* .
\end{equation}
The implicit constants may depend on \(r_*,L\) and the chosen \(K\).
\end{lemma}

\begin{proof}
\firstproofstep{1}{Local energy loss}
At scale \(r=r_j\), let \(P_q\) have symbol \(\rho\bigl(\frac{\zeta-q}{r}\bigr)\),
where \(\rho\) is real and smooth, supported in the unit ball and
normalized by \(\|\rho\|_2=1\). With \(d\omega(q)=r^{-2}\,dq\), the
map \(Th(Z,q)=P_qh(Z)\) is an isometry from \(L^2(dZ)\) into
\(L^2(dZ\,d\omega)\), with adjoint
\(T^*F=\int_{\R^2} P_q F_q\,d\omega(q)\). To control the effect of the
orthogonal projection \(\Pi=TT^*\) on local energy, we choose a
large fixed \(\Gamma\) and set
\[
 W(Z)=\frac{3}{\pi\Gamma^2}\bigl(1+\tfrac{|Z|^2}{\Gamma^2}\bigr)^{-4},
 \quad W_r(Z)=r^2 W(rZ),\quad \kappa=W*|\check\rho|^2.
\]
Plancherel's theorem, the rapid decay of \(\check\rho\) and the
positive integral of \(|\check\rho|^2\) on a fixed ball give the
asserted properties of \(\kappa\). In particular, for each \(Z_0\),
Plancherel in \(q\) expresses \(H_r(h)(Z_0)\) as
\(\iint_{\R^2\times\R^2}|Th(Z,q)|^2\omega_0(Z)\,dZ\,d\omega(q)\), where
\(\omega_0(Z)=W_r(Z_0-Z)\).
The kernel of \(\Pi\) relative to \(dZ'\,d\omega(q')\) is bounded by
\(C_n r^2\mathbf1_{|q-q'|\le2r}(1+r|Z-Z'|)^{-n}\)
by Fourier inversion. Hence
\[
 \|\omega_0\Pi F\|_1+\Gamma\|[\Pi,\omega_0]F\|_1
 \lesssim\|\omega_0 F\|_1
\]
uniformly in \(\Gamma\ge1\). Indeed, writing \(a=r|Z-Z'|\), we see that
the ratio \(\frac{\omega_0(Z)}{\omega_0(Z')}\) is at most \(C(1+a)^8\)
and differs from one by at most \(\frac{Ca}{\Gamma}(1+a)^8\).
The two bounds follow by integrating the kernel estimate with \(n>11\).

For \(z=Th_{j-1}\), the energy estimate requires only that the
smooth mask \(0\le m\le1\) constructed in Step~2 vanish where
\(|z|<\Lambda\) and equal one where \(|z|\ge4\Lambda\).
Denote the discarded and retained parts by \(R\) and \(S\),
respectively, and set
\begin{align*}
 R&=mz,\quad S=z-R,\quad h_j=T^*S,\quad v_j=T^*R,\\
 G&=(2m-m^2)|z|^2,\quad V_j=\iint_{\R^2\times\R^2}G(Z,q)\,dZ\,d\omega(q).
\end{align*}
Then \(v_j=h_{j-1}-h_j\), \(\Lambda|R|\le G\),
\(\|S\|_\infty\le4\Lambda\) and
\(\|h_j\|_2^2+V_j\le\|h_{j-1}\|_2^2\).
Since both projections use the same \(q\), the Fourier support
enlarges by at most \(2r\) per step, which gives the asserted
support bound upon summation over the geometric scales.

For the local bound, set
\(A=\iint_{\R^2\times\R^2}\omega_0(Z)G(Z,q)\,dZ\,d\omega(q)\) and \(b=(1-\Pi)S=-(1-\Pi)R\).
The weighted projection bound then gives
\(\|\omega_0 b\|_1\lesssim\|\omega_0R\|_1\le A/\Lambda\).
Writing \(\langle\cdot,\cdot\rangle\) for the unweighted pairing in
\((Z,q)\), we have
\begin{align*}
 C_j(Z_0)-A
 &=2\operatorname{Re}\langle S,\omega_0 b\rangle
                         -\|\sqrt{\omega_0}b\|_2^2\\
 &=\|\sqrt{\omega_0}b\|_2^2+
       2\operatorname{Re}\langle S,[\Pi,\omega_0]b\rangle .
\end{align*}
The second equality uses the self-adjointness of \(\Pi\) and the
identity \(\Pi b=0\). Since \(\|S\|_\infty\le4\Lambda\), the first
line bounds the difference above by \(CA\), while the commutator
estimate in the second line bounds it below by \(-\frac{CA}{\Gamma}\).
We can therefore fix \(\Gamma\) large enough that
\(C_j(Z_0)\asymp A\). The kernel of \(P_q\) is bounded in modulus
by \(C_\Gamma W_r\), so the same local energy loss controls
\(|v_j(Z_0)|\lesssim A/\Lambda\). Summing these bounds for the
discarded parts and comparing the weights at \(Z,Z'\) gives the
assertions about \(M_j\).

\proofstep{2}{Smoothing the mask}
The mask must satisfy the two threshold conditions above and
allow us to control the normal derivative in \eqref{lin:tangent}.
For \(q=(q_1,q_2)\) and fixed \(Z\), the
\(l\)-th derivative of \(e(q_1^2s)z_q(Z+s(-2q_1,1))\) at zero is
\((2\pi i)^l\mathcal N_{q_1}^l z_q(Z)\). At the current scale we assume
\begin{equation}\label{lin:packetind}
 \|\mathcal N_{q_1}^l z_q\|_\infty\le A_l\Lambda r^{2l},
 \quad l=0,1,2 ,
\end{equation}
with fixed \(A_l\ge1\), to be justified in Step~3. Choose a smooth
function \(\theta\) on \([0,\infty)\) with values in \([0,1]\), zero
up to \(2\) and one from \(3\) onwards, and a nonnegative smooth
function \(\phi\) supported in \([-1,1]\) with integral one.
At the scale \(\tau=(4\pi A_1 r^2)^{-1}\) we set
\[
 m_q(Z)=\int_{\R} \theta\Bigl(\tfrac{|z_q(Z+s(-2q_1,1))|}{\Lambda}\Bigr)
                   \phi\bigl(\tfrac{s}{\tau}\bigr)\,\frac{ds}{\tau}.
\]
By \eqref{lin:packetind} the modulus changes by at most \(\Lambda/2\)
over this shift, so the mask satisfies the conditions of Step~1.
Since the active \(q\) range over a compact set and the cutoff is
constant near zero, synthesis yields a Schwartz function.

With \(L_q=D_Y-2q_1D_X\), differentiation of the kernel gives
for \(l=1,2\)
\[
 \|L_q^lm_q\|_\infty\lesssim_l\tau^{-l},\quad
 \|L_q^lm_q\|_1\lesssim_l\tau^{-l}\int_{\R^2}m_q(Z)\,dZ .
\]
Here the \(L^1\) estimate follows from translation invariance and
\(\int_{\R}\phi(s)\,ds=1\). Since \(|z_q|\le4\Lambda\) on the support of these
derivatives, the product rule, with \(L_q\) acting on \(m_q\) and
\(\mathcal N_{q_1}\) on \(z_q\), gives
\begin{align*}
 \|\mathcal N_{q_1}S_q\|_\infty&\le C A_1\Lambda r^2,\\
 \|\mathcal N_{q_1}^2S_q\|_\infty&\le (A_2+C A_1^2)\Lambda r^4 .
\end{align*}
For \(R_q=m_q z_q\) the derivatives of the mask fall on the
smoothing kernel. Hence the \(L^1\) estimate above uses only
\(\int_{\R^2}m_q(Z)\,dZ\), and \(\Lambda^2m_q\le G_q\) together with
\eqref{lin:packetind} gives
\begin{equation}\label{lin:l1remove}
 \int_{\R^2}\|\mathcal N_{q_1}^l R_q\|_1\,d\omega(q)
 \lesssim_{A_0,A_1,A_2} \frac{r^{2l}V_j}{\Lambda},\quad 0\le l\le2 .
\end{equation}

\proofstep{3}{Closing the induction and decomposing the packets}
To verify \eqref{lin:packetind} across scales, we group the packets
according to the intervals \(I_k=[kr,(k+1)r)\) in the first
frequency coordinate.
By Step~1 all active \(q\) with \(q_1\in I_k\) satisfy
\(|q_2-c_k^2|\lesssim_L r\), so their \(\omega\)-measure is
\(O_L(1)\) independently of \(K\). For \(|c-q_1|\lesssim s\),
\(s\ge r\), we compare the two centers using
\[
 \mathcal N_c=\mathcal N_{q_1}+2(q_1-c)(D_X-q_1)+(q_1-c)^2.
\]
The \(a\)-th power of the last two terms together, composed with
\(P_q\), has kernel of \(L^1\) norm \(O_a(s^{2a})\), by rescaling.

At the initial scale at most \(O_L(K)\) caps meet the projection,
and on each such cap \(\mathcal N_{q_1}\) has symbol of size \(O_L(r^2)\),
with the same bound for the rescaled derivatives in cap coordinates.
Indeed the symbol is \(\eta-2\gamma_\theta\xi+\gamma_\theta^2
+2(\gamma_\theta-q_1)(\xi-\gamma_\theta)+(\gamma_\theta-q_1)^2\).
Inserting a smooth cap cutoff proves \eqref{lin:packetind} at this
scale with \(A_l=C_L K\) after increasing \(C_L\).

To check the dependence on \(K\) at the next scale \(s=Kr\), write
\(P_{q'}^{(s)}\) for the multiplier at that scale. Then
\[
 P_{q'}^{(s)}h_j
 =\int_{|q-q'|\le r+s}P_{q'}^{(s)}P_q S_q\,d\omega(q).
\]
Only \(O(K)\) intervals \(I_k\) meet this domain in the first
coordinate, so the active set of \(q\)'s has \(\omega\)-measure
\(O_L(K)\). For \(0\le a\le2\), the change of center above and
the uniform kernel bound for \(P_{q'}^{(s)}\) give
\[
 \big\|(\mathcal N_{q'_1}-\mathcal N_{q_1})^a P_{q'}^{(s)}P_q
 \big\|_{L^\infty\to L^\infty}\lesssim_a s^{2a}
 \quad (|q-q'|\le r+s).
\]
Expanding \(\mathcal N_{q'_1}^l\) in powers of \(\mathcal N_{q_1}\)
and using Step~2, we find that the normalized upper bounds in
\eqref{lin:packetind} at that scale, in order \(l=0,1,2\), are at most
\[
 CK,\quad CK+C K^{-1}A_1,\quad
 CK+C K^{-1}A_1+C K^{-3}(A_2+A_1^2).
\]
Each of the \(i\) derivatives acting at scale \(r\) contributes
a factor \(r^2/s^2=K^{-2}\) after normalization.
Summing over \(O(K)\) intervals gives \(K^{1-2i}\). Since \(C\)
is independent of \(K,A_l\), first choose \(K\) so that the
coefficients of \(A_1\) in the second bound and \(A_2\) in the
third are below \(1/2\). Then choose \(A_0,A_1,A_2\) in order
to cover both the initial and inductive bounds.

With these constants fixed, we define the pieces at scale \(r\) by
\[
 (f_k,g_k,v_k)=\int_{I_k\times\R}P_q(z_q,S_q,R_q)\,d\omega(q),
\]
where \(P_q\) acts componentwise. The three families decompose
\(h_{j-1},h_j,v_j\), respectively, and the nonnegative multipliers in
the first decomposition sum to one. This gives
\(\sum_k\|f_k\|_2^2\le E_*\), while the change of center with \(s=r\)
yields \eqref{lin:tangent}.
Since \(\mathcal P=\mathcal N_{q_1}-(D_X-q_1)^2\), the same kernel
bounds, Step~2 and \eqref{lin:l1remove} imply, for \(0\le l\le2\),
\begin{align}
 \sup_k\big(\|\mathcal P^l f_k\|_\infty+\|\mathcal P^l g_k\|_\infty\big)
 &\lesssim \Lambda r^{2l},\nonumber\\
 \sum_k\|\mathcal P^l v_k\|_1&\lesssim \frac{r^{2l} V_j}{\Lambda} .
 \label{lin:removedpieces}
\end{align}
In each case the Fourier support lies in \(|\xi-c_k|\le2r\).

\proofstep{4}{Quartic summation}
We express the variance as a telescoping sum of quartic forms
and use the frequency localization of the pieces to control each
increment. For a symbol \(m\) we write
\[
 \mathcal I_h[m]=\int_{\zeta_1+\zeta_2=\zeta_3+\zeta_4}
 m\widehat h(\zeta_1)\widehat h(\zeta_2)
 \overline{\widehat h(\zeta_3)\widehat h(\zeta_4)}\,
 d\zeta_1\,d\zeta_2\,d\zeta_3 .
\]
To exploit the symmetry of this expression, put \(u=\xi_1-\xi_3\),
\(v=\xi_1-\xi_4\), \(\nu_l=\eta_l-\xi_l^2\), \(p(z)=e^{-\pi z^2}\)
and define
\[
 Q_r(h)=\mathcal I_h\Bigl[p\bigl(\tfrac{u}{r}\bigr)p\bigl(\tfrac{v}{r}\bigr)\Bigr],\quad
 B_r(h)=\mathcal I_h\Bigl[\bigl(1-p\bigl(\tfrac{u}{r}\bigr)\bigr)\bigl(1-p\bigl(\tfrac{v}{r}\bigr)\bigr)\Bigr],\quad L_r=Q_r-B_r.
\]
By symmetry in the last two slots and Plancherel,
\[
 L_r(h)=2\int_{\R^2}p\bigl(\tfrac{\xi}{r}\bigr)|\widehat{|h|^2}(\xi,\eta)|^2\,d\xi\,d\eta
         -\int_{\R^2}|h(Z)|^4\,dZ.
\]
Twice the left side of \eqref{lin:variance} therefore equals
\begin{equation}\label{lin:quartictel}
 L_{r_{J_*}}(h_{J_*})-L_\delta(h_0)
 +\sum_{j=1}^{J_*}\big[L_{r_j}(h_{j-1})-L_{r_j}(h_j)\big].
\end{equation}

The term \(B_r\) involves interactions with large frequency differences.
The identity \(\nu_1+\nu_2-\nu_3-\nu_4=-2uv\) lets us replace those
differences by normal derivatives. In fact, with
\(a(z)=\frac{1-p(z)}{z^2}\) extended smoothly at zero, the multiplier of \(B_r\) is
\[
 a\bigl(\tfrac{u}{r}\bigr)a\bigl(\tfrac{v}{r}\bigr)\frac{(\nu_1+\nu_2-\nu_3-\nu_4)^2}{4r^4}.
\]
Expanding the square distributes a total of two powers of
\(\mathcal P\) among the four inputs. Both \(a\) and \(p\), together
with their first two derivatives, are bounded by \(C(1+|z|)^{-2}\).
For pieces of indices \(k,k+d+e+l,k+d,k+e\), the frequency constraint
implies \(|l|\le8\), so we may insert smooth cutoffs equal to one on
\(|u/r+d|\le 4\), \(|v/r+e|\le4\) and supported in slightly larger
intervals. The product of the two localized multipliers has
Fourier \(L^1\) norm at most \(C(1+|d|)^{-2}(1+|e|)^{-2}\), by
two integrations by parts in each variable. Fourier inversion
leaves integrals of products of spatial translates, so H\"older
applies with this summable coefficient.

Expanding each quartic difference in \eqref{lin:quartictel}
one slot at a time leaves one discarded piece per term. We
estimate that piece with its derivatives in \(L^1\) and the
other three in \(L^\infty\), then sum over \(k\) for fixed
\(d,e,l\) by \eqref{lin:removedpieces}, shifting indices if
necessary. In \(B_r\) the two powers of \(\mathcal P\) supply
the factor \(r^4\) that cancels the denominator, even when both
powers fall on \(v_k\). Since \(Q_r\) requires no derivatives,
each quartic difference is bounded by \(C\Lambda^2 V_j\).

It remains to estimate the two boundary terms in \eqref{lin:quartictel}.
At \(r=\delta\) we group the original caps by \(\gamma_\theta\in I_k\).
The groups have bounded cardinality and width \(O_L(\delta)\), so
the preceding argument applies after enlarging the cutoffs and
the range of \(l\) by fixed factors. For the grouped pieces \(b_k\),
\[
 \sup_k\|\mathcal P^l b_k\|_\infty\lesssim\Lambda\delta^{2l},
 \quad
 \sum_k\|\mathcal P^l b_k\|_2^2\lesssim\delta^{4l}E_*,
 \quad 0\le l\le2,
\]
by smooth cap localization and Plancherel. Estimating two factors
in \(L^\infty\) and summing the \(L^2\) bounds on the other two by
Cauchy--Schwarz gives \(|L_\delta(h_0)|\lesssim\Lambda^2 E_*\).
At the final scale \(r_{J_*}\ge r_*/K\) there are boundedly many
\(g_k\), so \(\|h_{J_*}\|_\infty\lesssim\Lambda\). The formula for
\(L_r\) therefore bounds the last boundary term by
\(3\|h_{J_*}\|_4^4\lesssim\Lambda^2 E_*\). Combining the two boundary
bounds with \(\sum_j V_j\le E_*\) in \eqref{lin:quartictel} proves
\eqref{lin:variance}.
\end{proof}

\subsection{Two separated intervals}

We apply Lemma~\ref{lin:mask} to the simultaneous level sets of
two free solutions. For a time interval of length \(0<T\le1\)
take \(d=\lfloor T^{-1/2}\rfloor\) as the initial frequency
width, so \(1/4<Td^2\le1\). A time translation changes only
the coefficient phases, so we may assume \(J=[-T/2,T/2]\).
Let \(b_i\), \(i=1,2\), satisfy \(\|b_i\|_{\ell^2}\le 1\) and have
supports in two half-open intervals of length \(D\) separated by a
distance between \(D\) and \(2D\). A common integer translation of
the frequencies is also harmless, since for \(c_n=b_{n+k}\) we have
\[
 Ec(x,t)=e(-kx+k^2t)Eb(x-2kt,t).
\]
This shear preserves spacetime measure and the packet supremum
when we translate the frequency intervals accordingly. We may thus
place both support intervals in \([0,5D]\) before choosing the grid.

Assume \(D\ge C_0d\) for a sufficiently large absolute constant
\(C_0\). To measure the mass at the initial scale, we partition the
integers into intervals \(\theta=[kd,(k+1)d)\) with centers
\(c_\theta\) and define
\begin{align}
 W_\theta(x,t)&=d^3(1+d|x+2c_\theta t|+d^2|t|)^{-4},\nonumber\\
 B_i&=\sum_\theta W_\theta*|E_\theta b_i|^2,\quad B=B_1+B_2 .
 \label{lin:B}
\end{align}
We convolve on \(\R^2\), extending periodically in \(x\).
Cauchy--Schwarz gives \(B_i\lesssim d\). Since the active centers
satisfy \(|c_\theta|\lesssim D\), translation by \((u,v)\) increases
the kernel by a factor of at most \(C(1+d|u|+Dd|v|)^4\).
Thus \(B_i\) takes comparable values throughout any rectangle of
width \(1/d\) in \(x\) and height \(\frac1{Dd}\) in \(t\).

The next lemma separates large initial densities from the
contribution of later scales. Choosing the threshold \(\beta\)
independently of the level \(\alpha\) will allow us to sum over
\(\alpha\).

\Needspace{12\baselineskip}
\begin{lemma}\label{lin:initial}
Let \(J=[-T/2,T/2]\), \(0<T\le1\), \(d=\lfloor T^{-1/2}\rfloor\)
and \(D\ge C_0d\). Suppose that \(\|b_i\|_{\ell^2}\le1\) and the
two support intervals in \([0,5D]\) have length \(D\) and mutual
distance in \([D,2D]\). Define \(B_i,B\) by \eqref{lin:B}.
Let \(H\ge 2\), \(\alpha>0\), \(\beta>0\) and
\[
 A=\left\{(x,t)\in\T_1\times J:\ |Eb_i(x,t)|\ge\frac{\alpha}{H}
            \text{ for }i=1,2\right\}.
\]
Then
\begin{equation}\label{lin:level}
 \alpha^6|A|\lesssim_H
 T\beta^2+\alpha^2\int_{\T_1\times 3J}\mathbf{1}_{\{B>\beta\}}B_1B_2\,dx\,dt .
\end{equation}
Here \(3J\) denotes the concentric interval of triple length, and
the estimate requires only the lower bounds on the two amplitudes.
\end{lemma}

\begin{proof}
\firstproofstep{1}{Initial localization and truncation}
We adapt the stopping argument in \cite[Section~3]{Du} to retain
the contribution from the initial scale. To put the two frequency
intervals at unit separation, we use the variables
\(Z=(X,Y)=(Dx,D^2t)\), with \(dZ=D^3\,dx\,dt\), and set \(\delta=d/D\). Choose a Schwartz
function \(\chi\) bounded below by one on \([-1,1]\) with Fourier
support in \([-1,1]\). For an integer \(R\ge 10D\), we define
\[
 f_{i,\theta}(X,Y)=\chi\bigl(\tfrac{x}{R}\bigr)\chi\bigl(\tfrac{t}{T}\bigr) E_\theta b_i(x,t).
\]
Writing \(\gamma_\theta=c_\theta/D\), we see that the Fourier
support of each of these functions lies in the cap
\[
 |\xi-\gamma_\theta|\lesssim\delta,\quad
 |\eta-2\gamma_\theta\xi+\gamma_\theta^2|\lesssim\delta^2.
\]
Indeed, the horizontal uncertainty \(\frac{1}{RD}\) is at most \(\delta^2\)
and the vertical uncertainty is at most \(4\delta^2\). Within each
family the centers are \(\delta\)-separated. Orthogonality in \(x\) and
the decay of \(\chi\) give
\[
 \sum_{i,\theta}\|f_{i,\theta}\|_{L^2(\R^2)}^2\lesssim D^3RT.
\]
In the rest of the proof, functions of \((x,t)\) such as \(B_i\) are
evaluated at \((X/D,Y/D^2)\) whenever we work in the scaled variables.

The initial truncation must keep the error small wherever \(B\le\beta\).
We therefore choose \(\lambda=\frac{C_H\beta}{\alpha}\), with \(C_H\) to be
fixed below. Let \(P_\theta\) be smooth Fourier multipliers equal to
one on the caps above and supported in fixed dilates of those caps.
For a smooth nondecreasing function \(\sigma\) that vanishes on
\([0,1]\) and equals one on \([2,\infty)\), put
\(S_\lambda(z)=\Bigl(1-\sigma\bigl(\frac{|z|}{\lambda}\bigr)^4\Bigr)z\).
Truncating each function and projecting it back to its cap gives
\[
 g_{i,\theta}=P_\theta S_\lambda(f_{i,\theta}),\quad
 h_{i,0}=\sum_\theta g_{i,\theta}.
\]
By rescaling fixed smooth cutoffs, we may choose the multipliers
\(P_\theta\) so that their kernels in the original variables are bounded
in absolute value by \(C W_\theta\). It follows that
\begin{align}
 \sup_{i,\theta}\|g_{i,\theta}\|_\infty&\lesssim\lambda,\quad
 \sum_{i,\theta}\|g_{i,\theta}\|_2^2\lesssim D^3RT, \nonumber\\
 \left|\sum_\theta f_{i,\theta}-h_{i,0}\right|&\lesssim \lambda^{-1}B_i,
 \quad \sum_\theta |g_{i,\theta}|^2\lesssim B_i .\label{lin:firstclip}
\end{align}
For the second line, we use \(|z-S_\lambda(z)|\lesssim\lambda^{-1}|z|^2\)
for the truncation error and apply Cauchy--Schwarz to the kernel
integral for the square sum. The projection after truncation allows
us to keep the cap width \(\delta\) independent of the choice of \(\beta\).

\proofstep{2}{Density bound on disjoint squares}
To control the density after further truncations, we first check
that Lemma~\ref{lin:mask} applies to the projected caps. The center
of each occupied \(\theta\) lies within \(d/2\) of the
corresponding support. Thus the scaled centers lie in
\([-6,6]\), with separation at least \(1-d/D\ge1/2\)
between the two families. Moreover,
\[
 \eta-\xi^2=(\eta-2\gamma_\theta\xi+\gamma_\theta^2)-(\xi-\gamma_\theta)^2,
 \quad
 \|h_{i,0}\|_2^2\lesssim\sum_\theta\|g_{i,\theta}\|_2^2
       \lesssim D^3RT
\]
where the norm estimate follows from bounded overlap. This verifies
the cap hypotheses with fixed \(L\), \(\Lambda=C\lambda\) and
\(E_*=C D^3RT\). We choose \(r_*\) so that \(2(L+4)r_*\le1/4\),
take \(K\) as in the lemma and choose \(C_0>K/r_*\). These choices
ensure that the two families remain horizontally separated by at
least \(1/4\) up to the final index \(j_*=J_*\).
Writing \(M_j=M_{1,j}+M_{2,j}\) for the combined density, we obtain
from the sign of \(C_{i,j}\) and comparison of the kernels that
\[
 M_{i,j}\ge H_{r_j}(h_{i,j-1})\quad(j\ge1),\quad
 M_{i,j}(Z)\lesssim (1+r_j|Z-Z'|)^8 M_{i,j}(Z').
\]
\begin{subequations}
The same lemma also controls the error from the successive truncations by
\begin{equation}\label{lin:discard}
 |h_{i,0}-h_{i,j}|\lesssim\lambda^{-1}M_{i,j}.
\end{equation}
We use \eqref{lin:discard} until the first scale of large density.
For any finite collection of disjoint squares \(Q\) of side
length \(r_{j(Q)}^{-1}\) with \(1\le j(Q)\le j_*\) and
\(M_{j(Q)}\ge2M_0\) throughout \(Q\), we claim that
\begin{equation}\label{lin:stop}
 \sum_Q\int_Q M_{j(Q)}^2\,dZ\lesssim \lambda^2 D^3RT .
\end{equation}
We test the increments of \(M_j\) on these squares, suppressing
the family index in each increment but using the combined density
in the tests. Put \(\chi_0=\widehat\kappa_1\), \(\zeta=(\xi,\eta)\)
and \(d_j(\zeta)=\chi_0\bigl(\frac{\zeta}{r_j}\bigr)
-\chi_0\bigl(\frac{K\zeta}{r_j}\bigr)\).
The loss \(C_j\) cancels the term \(H_{r_j}(h_j)\), so the
increment for this family is \(d_j(D_X,D_Y)|h_{j-1}|^2\).
\end{subequations}
To compare this multiplier with the weight in \eqref{lin:variance},
observe that \(d_j\) is supported in \(|\zeta|\le2r_j\) and satisfies
\(|d_j|\lesssim_K\frac{|\zeta|^2}{r_j^2}\), since \(\kappa_1\) is even
with finite second moment.

First consider the cone \(\mathcal C=\{|\eta|\le A_{\mathcal C}|\xi|\}\)
with \(A_{\mathcal C}\) a sufficiently large fixed constant. Set
\(m_j=\mathbf1_{\mathcal C}\frac{d_j}{\sqrt{w\bigl(\frac{\xi}{r_j}\bigr)}}\), taking zero
when the denominator vanishes. Since \(w(z)\gtrsim_K z^2\) for
\(|z|\le2\),
\[
 |m_j(\zeta)|\lesssim_K
 \mathbf1_{\{|\xi|\le2r_j\}}\frac{|\xi|}{r_j},\quad
 \sum_j |m_j(\zeta)|^2\lesssim_K1.
\]
Fix a nonnegative smooth bump supported inside the unit square with
integral one, and let \(\psi_Q\) denote its translate and dilation
to \(Q\), of integral \(|Q|\). Write
\[
 a_Q=\inf_Q M_{j(Q)},\quad Z_*=\sum_Q a_Q^2|Q|,\quad
 V_j=\sum_{j(Q)=j}a_Q\psi_Q,\quad V=\sum_j V_j,\quad
 V_{\ge j}=\sum_{l\ge j}V_l.
\]
By disjointness,
\(\|V\|_2^2=\sum_j\|V_j\|_2^2\lesssim Z_*\) and
\(\|\partial_X V_l\|_2\lesssim r_l\|V_l\|_2\).
Consequently
\[
 \sum_j\|m_j\widehat V_{\ge j}\|_2^2\lesssim Z_* .
\]
Indeed, in the decomposition \(V_{\ge j}=V-\sum_{l<j}V_l\), the
pointwise square sum of the multipliers controls the term with \(V\).
For \(l<j\) the derivative bound gives
\(\|m_j\widehat V_l\|_2\lesssim K^{l-j}\|V_l\|_2\). Thus Young's
inequality in the scale index gives
\[
 \sum_j\Big\|m_j\sum_{l<j}\widehat V_l\Big\|_2^2
 \lesssim \sum_j\Big(\sum_{l<j}K^{l-j}\|V_l\|_2\Big)^2
 \le \Big(\sum_{a\ge1}K^{-a}\Big)^2\sum_l\|V_l\|_2^2 .
\]
Cauchy--Schwarz and \eqref{lin:variance} with \(\Lambda=C\lambda\)
now yield
\[
 \left|\sum_j\int_{\mathcal C}d_j(\xi,\eta)
 \widehat{|h_{j-1}|^2}(\xi,\eta)\,\overline{\widehat V_{\ge j}(\xi,\eta)}\,d\xi\,d\eta\right|
 \lesssim \lambda\sqrt{E_*Z_*}.
\]

Outside the cone, \(|\xi|\) may be too small for the variance weight
to control \(d_j\). Instead we use tangential differentiation as in
\cite[Section~4.5]{Du}. At \(r=r_j\), take the decomposition
\(h_{j-1}=\sum_k f_k\) of \eqref{lin:tangent} and choose
\(A_{\mathcal C}>4\sup_k|c_k|+4\), taking the supremum over active indices
at all scales. The multiplier \(\mathbf1_{\mathcal C^c}d_j\) annihilates
\(f_k\overline{f_l}\) unless \(|k-l|\le6\), so the two factors
can be differentiated using the same center.
By \eqref{lin:tangent} and Bernstein's inequality,
\(\|\mathcal N_{c_k} f_i\|_\infty\lesssim_K\lambda r^2\)
for \(i=k,l\), since \(|c_k-c_l|\lesssim r\) and
\(\mathcal N_c=\mathcal N_b+2(b-c)(D_X-b)+(b-c)^2\).
To exploit this bound we use the product identity
\[
 (D_Y-2cD_X)(f\overline g)
 =(\mathcal N_c f)\overline g-f\overline{\mathcal N_c g}.
\]
Outside the cone, \(|\eta-2c_k\xi|\gtrsim|\zeta|\), so the
quadratic vanishing of \(d_j\) and its support give
\(\big|\frac{d_j}{\eta-2c_k\xi}\big|\lesssim_K r^{-1}\).
Plancherel therefore bounds each pair in \(L^2\) by
\(C_K\lambda r(\|f_k\|_2+\|f_l\|_2)\).
Summing over the \(O(r^{-1})\) pairs by Cauchy--Schwarz gives
\[
 \|\mathbf1_{\mathcal C^c}d_j\widehat{|h_{j-1}|^2}\|_2
 \lesssim_K \lambda \sqrt{r_j}\sqrt{E_*}.
\]
Since \(\sum_j \sqrt{r_j}\lesssim1\) and
\(\|V_{\ge j}\|_2\lesssim\sqrt{Z_*}\), the off-cone pairing
obeys the same bound as the cone pairing.

Restoring the two family indices, the stopping condition gives
\[
 \tfrac12 Z_*\le\sum_j\langle M_j-M_0,V_j\rangle
 =\sum_j\langle M_j-M_{j-1},V_{\ge j}\rangle
 \lesssim\lambda\sqrt{E_*Z_*}.
\]
Since the translation bound gives \(\sup_Q M_{j(Q)}\lesssim a_Q\)
on each square, this proves \eqref{lin:stop} for finite collections
and hence, by exhaustion, for countable ones.

To relate the stopping condition to the original densities \(B_i\),
we now show that
\[
 M_{i,0}\lesssim \kappa_\delta*\sum_\theta|g_{i,\theta}|^2\lesssim B_i .
\]
Indeed, the convolution eliminates the cross terms between caps whose
centers are more than \((2L+2)\delta\) apart. As the remaining pairs
have bounded multiplicity, the first inequality follows from the
positivity of the kernel and \(2|zw|\le |z|^2+|w|^2\). For the second,
we use \eqref{lin:firstclip} and observe that the ratio of the translated \(B_i\)
to the original one is at most \(C(1+\delta|Z|)^4\) for a shift \(Z\)
in the scaled variables.

\proofstep{3}{Local orthogonality}
The link between \eqref{lin:stop} and the level set is a local
estimate for the product of the truncated waves. By separation
of the Fourier supports, for every square \(Q\) of side length
\(r_j^{-1}\), \(j\ge1\), we have
\begin{equation}\label{lin:localortho}
 \int_Q |h_{1,j-1}h_{2,j-1}|^2\,dZ\lesssim\int_Q M_j^2\,dZ,\quad
 |h_{i,j_*-1}|^2\lesssim M_{j_*}.
\end{equation}
To see this, set \(r=r_j\) and choose \(\psi\in C_c^\infty(\R^2)\) whose
integer translates sum to one. Let \(P_{r,k}\) be the multiplier with
symbol \(\psi(\zeta/r-k)\). For any Schwartz function \(h\), we have
\begin{align*}
 \sum_{k\in\Z^2}|P_{r,k}h(Z)|^2
 &=\sum_{k\in\Z^2}\left|\int_{\R^2}e(k\cdot U)\check\psi(U)
                         h\bigl(Z-\tfrac{U}{r}\bigr)\,dU\right|^2\\
 &\lesssim\int_{\R^2}(1+|U|)^{-8}\Bigl|h\bigl(Z-\tfrac{U}{r}\bigr)\Bigr|^2\,dU
 \lesssim H_r(h)(Z).
\end{align*}
The first inequality follows by periodizing in \(U\), applying Parseval's
identity on the unit square and using Cauchy--Schwarz in the sum over
translates. For \(h=h_{i,j-1}\), each frequency square meeting the
Fourier support lies within distance \(O(r)\) of the parabola over a
bounded interval. Hence there are only \(O(1)\) such squares for each
horizontal index. At the last scale \(r\ge r_*/K\), their total number
is \(O(1)\), which gives the second estimate in \eqref{lin:localortho}.

For the first estimate, choose a Schwartz cutoff \(\varphi_Q\) adapted
to \(Q\), bounded below by one there and with Fourier support in a ball
of radius \(O(r)\). The Fourier supports of the products
\(\varphi_Q(P_{r,k}h_{1,j-1})(P_{r,l}h_{2,j-1})\) have bounded overlap.
Indeed, each lies within distance \(O(r)\) of a point \((u+v,u^2+v^2)\),
where \(u,v\) belong to the two ordered, separated supports. Since
\(|v-u|\) is bounded below, the map has a Lipschitz inverse on this set.
Thus each output frequency corresponds to only \(O(1)\) pairs of
horizontal indices. By Plancherel's theorem and the preceding square
sum estimate,
\[
 \int_Q |h_{1,j-1}h_{2,j-1}|^2\,dZ
 \lesssim\int_{\R^2}|\varphi_Q|^2 M_{1,j}M_{2,j}\,dZ
 \lesssim |Q|\inf_Q M_j^2 .
\]
The last inequality follows from the translation bound and the
rapid decay of \(\varphi_Q\), completing the proof of \eqref{lin:localortho}.

\proofstep{4}{Completion of the level-set estimate}
We combine \eqref{lin:stop} and \eqref{lin:localortho} on squares
where the density first becomes large after the initial scale.
To treat the initial scale separately, we tile the plane by
squares of side length \(\delta^{-1}\) and set aside those for
which \(\inf_Q B>\beta\). These squares account for the integral
in \eqref{lin:level}, since the original functions
\(F_i=\sum_\theta f_{i,\theta}\) satisfy
\begin{equation}\label{lin:rawortho}
 \int_Q |F_1 F_2|^2\,dZ\lesssim \int_Q B_1 B_2\,dZ.
\end{equation}
Indeed, applying the preceding cutoff argument at scale \(\delta\) to
the original caps in place of the frequency squares, we obtain the
same bounded overlap. Plancherel's theorem then bounds the left-hand
side by a constant times the integral of the squared cutoff against
\((\sum_\theta |f_{1,\theta}|^2)(\sum_{\theta'}|f_{2,\theta'}|^2)\).
Each sum is bounded by \(C B_i\) in view of
\(P_\theta f_{i,\theta}=f_{i,\theta}\) and Cauchy--Schwarz. The
translation bound and the rapid decay of the cutoff now give
\eqref{lin:rawortho}.

On each of the remaining squares, \(B\lesssim\beta\) and \(M_0\le C\beta\).
We subdivide these squares successively into squares of side length
\(r_j^{-1}\) and stop at the first \(j\ge1\) for which \(\inf_Q M_j>2C\beta\).
The parent did not trigger stopping, so the translation bound
gives \(M_{j-1}\lesssim\beta\) throughout the stopped square.
For \(C_H\) sufficiently large, \eqref{lin:firstclip} and
\eqref{lin:discard} give
\(|F_i-h_{i,j-1}|\le C\frac{\beta}{\lambda}\le\frac{\alpha}{2H}\).
On the lift of \(A\) to \(|x|\le R\) we have
\(|F_i|\ge\alpha/H\). Thus both truncated factors have
modulus at least \(\frac{\alpha}{2H}\) on the part of the lift
in the stopped squares. By \eqref{lin:localortho}, \(\alpha^4\)
times the measure of this part is bounded by
\[
 C(H)\sum_{j,Q\ {\rm stopped}}\int_Q M_j^2\,dZ
 \lesssim_H \lambda^2 D^3RT .
\]
Here we used \eqref{lin:stop}, since the stopped squares are
disjoint and \(M_j>2C\beta\ge2M_0\) on each such~square.

For a last-scale square reached without stopping, the same
argument on its parent gives
\(|F_i-h_{i,j_*-1}|\le\frac{\alpha}{2H}\) there. Since
\(M_{j_*}\lesssim\beta\) by the translation estimate and the
failure of the stopping condition, \eqref{lin:localortho} implies
that such a square can meet the lift only if
\(\frac{\alpha}{2H}\lesssim\sqrt\beta\). In this case
\eqref{lin:level} follows directly from the bound
\(\alpha^2|A|\lesssim_H T\) given by spatial orthogonality.

We may thus assume that the lift is covered by the stopped squares
and the initial squares set aside above. Each initial square meeting
the lift lies in \(|x|\le R+1\) and \(t\in3J\), since its time width
in the original variables is \((Dd)^{-1}\le\frac{4T}{C_0}\). On the squares
set aside we have \(B>\beta\), so \eqref{lin:rawortho} applies with
this restriction. The lifted set has measure \(2RD^3|A|\) in the
scaled variables. After division by \(2RD^3\) and multiplication by
\(\alpha^2\), the stopped squares contribute at most
\(C(H)\alpha^2\lambda^2 T\lesssim_H T\beta^2\), while spatial
periodicity gives the second term in \eqref{lin:level} from the
initial squares.
\end{proof}

\subsection{The forward estimate}

\begin{proof}[Proof of Theorem~\ref{linear}~(i)]
To sum \eqref{lin:level} over dyadic \(\alpha\), we balance
\(T\beta^2\) against the contribution of large initial densities.
We first show that for \(\beta\ge C_1\), with \(C_1\) absolute,
\begin{equation}\label{lin:B-large}
 \int_{\T_1\times3J}\mathbf{1}_{\{B>\beta\}} B^2\,dx\,dt
 \lesssim \log\bigl(2+\tfrac{d}{\beta}\bigr)\sum_{i,n}|b_{i,n}|^4.
\end{equation}
Indeed, the coefficient of \(e(hx)\) in \(B_i\) is the sum, over all
\(n,n+h\) belonging to the same \(\theta\), of
\[
 \widehat W_\theta(h,2nh+h^2)b_{i,n+h}\overline{b_{i,n}}\,
 e((2nh+h^2)t).
\]
Since \(\|W_\theta\|_1\) is uniformly bounded, Cauchy--Schwarz
bounds each coefficient by an absolute constant. Hence the modes \(|h|\le c\beta\)
contribute at most \(\beta/2\) pointwise, provided \(c\) is sufficiently
small and \(C_1\) sufficiently large. For \(0<|h|<d\), orthogonality
on intervals of length \(\frac{1}{2|h|}\) bounds the squared \(L^2(3J)\) norm
of the coefficient by
\[
 C\bigl(T+\tfrac{1}{|h|}\bigr)\sum_n|b_{i,n}b_{i,n+h}|^2
 \lesssim |h|^{-1}\sum_n |b_{i,n}|^4 .
\]
On \(\{B>\beta\}\) the remaining modes control \(B\) up to a
factor of two, so Parseval's identity and summation of
\(|h|^{-1}\) over \(c\beta<|h|<d\) give \eqref{lin:B-large}.

For later use in estimating truncated moments, take \(\beta=C_1\)
in Lemma~\ref{lin:initial}. Since \(B_1B_2\le B^2/4\),
the level set \(A\) in that lemma satisfies
\begin{equation}\label{lin:fixed}
 \alpha^6 |A|\lesssim_H
 T+\alpha^2\log(2+d)\sum_{i=1}^2\sum_n |b_{i,n}|^4 .
\end{equation}
Time translation and the common frequency shift at the start of
the preceding subsection preserve this estimate, so it holds
on any interval of length \(T\) and for any common translate of
the frequency intervals.

For the full sixth moment we choose both \(\beta\) and the
sequences in \eqref{lin:B-large} at each amplitude. Given
\(a_i\) with the same support and norm bounds as above, define
for each dyadic \(\alpha>0\)
\begin{align*}
 A_\alpha&=\left\{(x,t)\in\T_1\times J:\ \frac{\alpha}{H}\le |Ea_i(x,t)|
                      \le H\alpha,\ i=1,2\right\},\\
 p_\alpha&=\sum_{i,n}|a_{i,n}|^2
 \min\{\alpha|a_{i,n}|,(\alpha |a_{i,n}|)^{-1}\}.
\end{align*}
Omitting zero coefficients, we sum the two geometric series
on either side of \(\alpha|a_{i,n}|=1\) to get
\(\sum_\alpha p_\alpha\lesssim1\). For \(C_H\) sufficiently
large, retain in \(b_i\) only the coefficients satisfying
\(\alpha|a_{i,n}|\le C_H\sqrt{p_\alpha}\). The resulting
estimates for the discarded part and the retained fourth moment are
\begin{equation}\label{lin:delete}
 \sum_{i,n}|a_{i,n}-b_{i,n}|\le\frac{\alpha}{2H},\quad
 \alpha^2\sum_{i,n}|b_{i,n}|^4\lesssim_H p_\alpha^{\frac{3}{2}}.
\end{equation}
We may assume \(p_\alpha>0\), since otherwise both sequences vanish.
To prove the first inequality, put \(u=\alpha|a_{i,n}|\) and
divide the left-hand side by \(\alpha\). The result is the sum of
\(\frac{|a_{i,n}|^2}{u}\) over the discarded coefficients. If
\(p_\alpha\ge(8H)^{-1}\), this sum is at most
\(\frac{2}{C_H\sqrt{p_\alpha}}\). Otherwise, the terms with \(u\ge1\)
contribute at most \(p_\alpha\), while on the discarded range
\(u<1\) we have \(u^{-1}\le \frac{u}{C_H^2 p_\alpha}\), giving a
contribution of at most \(C_H^{-2}\). This proves the first
inequality for \(C_H\) sufficiently large. On the retained range,
\(u\le C_H\sqrt{p_\alpha}\) and
\(p_\alpha\le2\) imply
\(u^2\lesssim_H\sqrt{p_\alpha}\min(u,1/u)\).
Multiplying by \(|a_{i,n}|^2\) and summing gives the second inequality.

By the first inequality in \eqref{lin:delete}, \(A_\alpha\) lies in
the set of Lemma~\ref{lin:initial} for the retained sequences with
\(2H\) in place of \(H\). Choosing \(\beta=C_1+d\sqrt{p_\alpha}\) in
\eqref{lin:level} and applying \eqref{lin:B-large} together with the
second inequality in \eqref{lin:delete}, we obtain
\begin{equation}\label{lin:levels}
 \alpha^6 |A_\alpha|
 \lesssim_H T+p_\alpha+
 p_\alpha^{\frac{3}{2}}\log(2+p_\alpha^{-\frac{1}{2}})
 \lesssim_H T+p_\alpha.
\end{equation}
For \(\alpha<1\) we use the sharper bound \(T\alpha^6\), while for
\(\alpha>H\sqrt m\) the set \(A_\alpha\) is empty whenever each sequence
is supported on at most \(m\) points. Consequently the term \(T\) occurs
at only \(O_H(\log(2+m))\) relevant levels, and summation gives
\begin{equation}\label{lin:balanced}
 \sum_{\alpha}\alpha^6|A_\alpha|
 \lesssim_H 1+T\log(2+m).
\end{equation}

To handle unequal amplitudes, let \(\mathcal K=\mathcal K(T,m)\)
be the supremum of \(\|Ea\|_{L^6(\T_1\times J)}\) over sequences
with \(\|a\|_{\ell^2}\le1\) and at most \(m\) nonzero entries.
It is invariant under time translation and bounded by
\(T^{1/6}\sqrt m\) by Cauchy--Schwarz, so we may absorb a
small multiple of \(\mathcal K^6\) below. Write \(u_i=|Ea_i|\)
for two such sequences with separated supports as above.
Where \(\max(u_1,u_2)>H^2\min(u_1,u_2)\), we have
\((u_1u_2)^3\le H^{-6}(u_1^6+u_2^6)\). Elsewhere, if
\(u_1u_2>0\),
choose dyadic \(\alpha\le\sqrt{u_1u_2}<2\alpha\).
Both factors then lie between \(\alpha/H\) and \(2H\alpha\). Applying
\eqref{lin:balanced} with this enlarged constant yields
\begin{equation}\label{lin:product}
 \|Ea_1 Ea_2\|_{L^3(\T_1\times J)}^3
 \le C_H(1+T\log(2+m))+2H^{-6}\mathcal K^6 .
\end{equation}

To pass from the bilinear bound \eqref{lin:product} to
\eqref{lin:forward}, we use a Whitney decomposition of the
frequency plane. We retain the mass of each interval in the
summation because the same decomposition will be needed for
the inverse estimate. For \(\|a\|_{\ell^2}\le1\), cover the
support of \(a\) by a translated dyadic interval with integer
endpoints and take all intervals in the grid to be half-open
on the right. Among its descendants use all ordered pairs
\((I,I')\) of length \(D\) with adjacent parents and mutual
distance \(D\) or \(2D\).
Let \(D_0\) be the smallest dyadic integer greater than or equal to \(C_0d\).
Enlarging the original interval if necessary, we may assume that its
length is at least \(4D_0\). We then have
\[
 |Ea|^2=G_0+\sum_{D\ge D_0}G_D,\quad
 G_D=\sum_{(I,I')\in\mathcal W_D} E_Ia\,\overline{E_{I'}a},
\]
where \(\mathcal W_D\) consists of the above pairs of length \(D\) and
\(G_0\) contains the terms corresponding to equal or adjacent intervals
of length \(D_0\). Indeed, one refines each pair until its two intervals
are no longer equal or adjacent, or until the smallest scale is
reached. Setting \(\mu_a=\sum_n|a_n|^2\delta_n\) and \(m_I=\mu_a(I)\), we obtain
\begin{equation}\label{lin:near}
 \|G_0\|_{L^3(\T_1\times J)}
 \lesssim\sum_{|I|=D_0}\|E_Ia\|_{L^6(\T_1\times J)}^2\lesssim 1 .
\end{equation}
Here we used \(\|E_Ia\|_6^6\le T D_0^2 m_I^3\), which follows from
Bernstein's inequality and conservation of the spatial \(L^2\) norm.

For the inverse estimate we need \(\|G_0\|_3\to0\) when
\(T,\mathcal P_J(a)\to0\). Each interval has at most two
neighbors, so
\[
 |G_0|\lesssim\sum_{|I|=D_0}|E_Ia|^2 .
\]

For the sum \(U=\sum_I|E_Ia|^2\) on the right we have \(U\le D_0\)
by Cauchy--Schwarz. Fix an integer \(R\ge2\) and consider first
\(I,I'\) at distance at least \(R D_0\). For these pairs we have
\[
 \int_{\T_1\times J}|E_Ia\, E_{I'}a|^2\,dx\,dt
 \lesssim (T+(R D_0)^{-1})m_I m_{I'}.
\]
Indeed, at fixed spatial frequency \(k\), distinct \(n,m\in I\)
with \(k-n,k-m\in I'\) give the temporal frequency gap
\[
 \big|n^2+(k-n)^2-m^2-(k-m)^2\big|
 =2|n-m|\,|n-(k-m)|\ge 2R D_0 .
\]
The estimate follows by majorizing the indicator of
the time interval by a Schwartz cutoff of width \(C(T+(R D_0)^{-1})\)
whose Fourier support has diameter smaller than this gap. For the
remaining pairs we use \(|E_{I'}a|^2\le D_0\mathcal P_J(a)^2\) and sum
over the \(O(R)\) possible choices of the second interval. Consequently,
\[
 \int_{\T_1\times J} U^3\,dx\,dt\le D_0\int_{\T_1\times J} U^2\,dx\,dt
 \lesssim T D_0+R^{-1}+R T D_0^2\mathcal P_J(a)^2 .
\]
Since \(C_0d\le D_0<2C_0d\), we have \(TD_0\to0\) and
\(TD_0^2\le4C_0^2\). Thus the upper limit is \(O(R^{-1})\) for
each fixed \(R\) as \(T,\mathcal P_J(a)\to0\). Sending \(R\) to
infinity proves the claim.

For the separated pairs in \(G_D\) we localize the time
frequencies to exploit spacetime orthogonality. Choose a
nonnegative Schwartz function \(\rho\) with compactly supported
Fourier transform and \(\int_{-1}^1\rho(t)\,dt\ge1\), and define
\[
 \psi_D=\mathbf{1}_{J+[-D^{-2},D^{-2}]}*D^2\rho(D^2\,\cdot).
\]
Then \(\psi_D\ge1\) on \(J\) and
\(\psi_D(t)\lesssim_A(1+D^2\operatorname{dist}(t,J))^{-A}\) for every
\(A\). With the norm taken over \(\T_1\times\R\), set
\[
 b_{I,I'}=\frac{\|\psi_D E_I a\,\overline{E_{I'}a}\|_3}
                  {\sqrt{m_I m_{I'}}}.
\]
Omitting terms with zero denominator and applying the spatial
Littlewood--Paley inequality followed by almost orthogonality at
each scale, we obtain
\begin{align}
 \Big\|\sum_{D\ge D_0}G_D\Big\|_{L^3(\T_1\times J)}^2
 &\lesssim \sum_D\|\psi_D G_D\|_3^2 \nonumber\\
 &\lesssim\sum_D\left(\sum_{\mathcal W_D}
   b_{I,I'}^{\frac{3}{2}}(m_I m_{I'})^{\frac{3}{4}}\right)^{\frac{4}{3}}
 \lesssim\sum_{D,\mathcal W_D} b_{I,I'}^2
       \frac{m_I m_{I'}}{\mu_a(9I)^{\frac{1}{3}}} .\label{lin:whitney}
\end{align}
Here \(9I\) denotes the concentric interval of length \(9D\).
The first inequality follows from the spatial frequency localization
\(D\le |u|\le4D\) and Minkowski's inequality. To prove the second,
observe that the spacetime Fourier support of each weighted product
is contained in the region
\[
 D\le |u|\le4D,\quad |v-2c_Iu|\lesssim D^2 ,
\]
where \(c_I\) is the midpoint of \(I\). Indeed, the slope of the
difference of two points on the parabola is the sum of their
abscissae, and \(\widehat\psi_D\) has support of width \(O(D^2)\).
We can therefore use multipliers
\(\chi\Bigl(\frac{u}{D},\frac{v-2c_Iu}{D^2}\Bigr)\), with a fixed smooth compactly
supported \(\chi\) equal to one on the rescaled regions and
vanishing for \(|u/D|\le1/2\). Before spatial periodization
their kernels are
\(D^3\check\chi(D(x+2c_I t),D^2t)\).
The change of variables has Jacobian \(D^3\), so the \(L^1\)
bound is independent of \(c_I\) and \(D\), and persists under
periodization. At each fixed \(D\) the supports have bounded overlap, since
\(\bigl|c_I-\frac{v}{2u}\bigr|\lesssim D\) and each \(I\) has only a bounded number of
partners. Thus the sum of the projections applied to the respective
inputs maps \(\ell^2(L^2)\) to \(L^2\) and \(\ell^1(L^\infty)\) to \(L^\infty\), so interpolation gives the desired
\(\ell^{3/2}(L^3)\) bound.
For the last inequality, put \(z_{I,I'}=\frac{b_{I,I'}^2m_I m_{I'}}{\mu_a(9I)^{\frac{1}{3}}}\).
At each scale, H\"older's inequality gives
\[
 \left(\sum_{\mathcal W_D} z_{I,I'}^{\frac{3}{4}}\mu_a(9I)^{\frac{1}{4}}\right)^{\frac{4}{3}}
 \le \left(\sum_{\mathcal W_D} z_{I,I'}\right)
      \left(\sum_{\mathcal W_D}\mu_a(9I)\right)^{\frac{1}{3}}.
\]
The last factor is bounded by the overlap of the intervals \(9I\)
and the bounded number of partners of each \(I\).

Two estimates control the weights of pairs with small mass
in \eqref{lin:whitney}. First, for \(0<r\le1\),
\begin{equation}\label{lin:massweights}
 \sum_{\substack{D,\mathcal W_D\\\mu_a(9I)\le r}}
   \frac{m_I m_{I'}}{\mu_a(9I)^{\frac{1}{3}}}\lesssim r^{\frac{2}{3}}.
\end{equation}
As in \cite[Section~3]{Du}, set
\(M_s(x)=\mu_a([x-s,x+s])\). For \(x\in I\), we have
\(M_{4D}(x)\le\mu_a(9I)\), and the partner intervals are contained in
\(\{y:D<|y-x|\le4D\}\) for integer \(x,y\). Hence the contribution at
scale \(D\) is bounded by
\begin{align*}
 &\int_{\{x:\,0<M_{4D}(x)\le r\}}\frac{M_{4D}(x)-M_D(x)}{M_{4D}(x)^{\frac{1}{3}}}\,d\mu_a(x)\\
 &\quad\lesssim \int_{\R}\left(\min(M_{4D}(x),r)^{\frac{2}{3}}
                  -\min(M_D(x),r)^{\frac{2}{3}}\right)\,d\mu_a(x).
\end{align*}
The sum telescopes separately over even and odd dyadic exponents,
proving \eqref{lin:massweights}. Second, when \(\mu_a(9I)>r\)
but both intervals have mass at most \(\eta\), \(0<\eta<1\),
we claim that
\begin{equation}\label{lin:tinypair}
 \sum_{\substack{D,\mathcal W_D\\\mu_a(9I)>r,\ \max(m_I,m_{I'})\le\eta}}
   \frac{m_I m_{I'}}{\mu_a(9I)^{\frac{1}{3}}}\lesssim \eta r^{-\frac{4}{3}}.
\end{equation}
Indeed, the \(D/3\) neighborhoods \(V,V'\) of \(I,I'\) are disjoint,
so at least one of \(9I\cap V,9I\cap V'\) has mass at most
\(\frac{\mu_a(9I)}{2}\). Denote the corresponding interval by \(I_*\) and
its neighborhood by \(V_*\). For every \(x\in I_*\),
\[
 9I\setminus V_*\subset\left\{y:\frac{D}{3}\le |y-x|\le10D\right\},\quad
 \mu_a(9I\setminus V_*)\ge\frac{\mu_a(9I)}{2}>\frac{r}{2} .
\]
Integrating over \(I_*\) and summing over pairs bounds the sum of
\(m_{I_*}\) by \(O(1/r)\), since the dyadic shells have bounded overlap
and each interval has boundedly many partners at each scale.
The other interval has mass at most \(\eta\), and the denominator
in the weight is at least \(r^{1/3}\), giving \eqref{lin:tinypair}.

To finish the proof of \eqref{lin:forward} for \(0<T\le1\),
split the integral defining \(b_{I,I'}^3\) at the endpoints of
\(J\). Outside \(J\) its contribution is \(O(1)\) by conservation
of the spatial \(L^2\) norm for one normalized factor, Bernstein's
inequality for the remaining four powers and
\(\int_{\R\setminus J}\psi_D(t)^3\,dt\lesssim D^{-2}\). On \(J\) apply
\eqref{lin:product} to the normalized factors. Combining
\eqref{lin:near}, \eqref{lin:whitney} and \eqref{lin:massweights}
with \(r=1\) gives
\[
 \mathcal K^4\lesssim 1+\sup b_{I,I'}^2
 \lesssim 1+\big(C_H(1+T\log(2+m))+C H^{-6}\mathcal K^6\big)^{\frac{2}{3}}.
\]
Here the supremum ranges over all the sequences defining \(\mathcal K\)
and all their Whitney pairs with nonzero masses, with value zero if
there are no such pairs. Raising the inequality to the power \(3/2\) gives
\[
 \mathcal K^6\le C_H'(1+T\log(2+m))+C' H^{-6}\mathcal K^6 .
\]
The uniform bounds on \(\psi_D\) and the mass sums make \(C'\)
independent of \(H,T,m\). Choosing \(H\) large enough to absorb
the last term proves \eqref{lin:forward} for \(0<T\le1\).
For \(T>1\), partition \(J\) into \(\lceil T\rceil\) intervals
of length at most one and sum the sixth powers to obtain
\eqref{lin:forward} for all \(T>0\).
\end{proof}

\subsection{The inverse estimate and concentration times}

To prove the inverse estimate we must improve \eqref{lin:B-large}
at the initial scale by showing that the two packet families
rarely concentrate at the same point. We first bound the number
of separated times at which a short spatial interval meets a
positive fraction of a family of trajectories. Write
\(\|z\|_{\T_1}=\operatorname{dist}(z,\Z)\) and take all limits
along the same sequence.

\begin{lemma}\label{lin:incidence}
Suppose \(d\to\infty\), \(D\to\infty\), \(L\ge1\) and \(D/L\to\infty\).
Let \(\nu\) be a positive measure of mass at most one on
\(\Omega_D=[-CD,CD]\times\T_1\) such that
\[
 \sup_{v_0}\nu([v_0,v_0+1]\times\T_1)\le \frac{C}{L}.
\]
Suppose \(\max_{1\le j\le k}|t_j|\to0\) and \(|t_j-t_l|\ge2/D\)
for \(j\ne l\). If for some \(x_j\in\T_1\) and fixed \(\sigma>0\),
\[
 \nu\left\{(v,y):\|y+v t_j-x_j\|_{\T_1}\le \frac{C}{d}\right\}\ge\sigma
 \quad(1\le j\le k),
\]
then \(k=o(D/L)\).
\end{lemma}

\begin{proof}
\firstproofstep{1}{A uniform covering estimate}
Suppose to the contrary that \(k\ge\gamma D/L\) along a
subsequence for some fixed \(\gamma>0\), so in particular \(k\to\infty\).
Allow the implicit constants to depend on \(\gamma,\sigma,C\).
To exploit the unit-interval mass bound, define for \(h\in\Z\)
\[
 V_h(w)=\int_{\Omega_D} e(hy+wv)\,d\nu(v,y).
\]
For each \(c>0\) we claim that
\(\{w\in[-1,1]:|V_h(w)|\ge c\}\) can be covered by
\(O_c(D/L)\) intervals of length \(1/D\),
uniformly in \(h\). Indeed, majorizing \(\mathbf1_{[-2,2]}\)
by a nonnegative Schwartz function with compactly supported
Fourier transform and expanding the squares gives
\[
 \int_{-2}^2 (|V_h(w)|^2+D^{-2}|V'_h(w)|^2)\,dw\lesssim L^{-1}.
\]
The Fourier cutoff restricts the velocity pairs to
\(|v-v'|\lesssim1\), of product measure \(O(L^{-1})\).
The phases involving \(hy\) have modulus one and differentiation
in \(w\) costs \(O(D)\). On the mesh intervals \(I\) of length
\(1/D\) meeting \([-1,1]\), the rescaled Sobolev inequality gives
\[
 \sum_I\sup_I|V_h|^2\lesssim
 D\int_{-2}^2(|V_h(w)|^2+D^{-2}|V'_h(w)|^2)\,dw\lesssim \frac{D}{L} ,
\]
as claimed.

\proofstep{2}{Distribution of concentration times}
To apply the covering estimate to differences of concentration
times, we detect the incidences at a common nonzero Fourier
frequency. Set \(z_j=y+vt_j-x_j\) and
\[
 F_q(z)=\left|q^{-1}\sum_{l=1}^q e(lz)\right|^2 .
\]
The Fourier coefficients of \(F_q\) are nonnegative, sum to
one and are at most \(1/q\). Fix \(q=\lceil64/\sigma^2\rceil\).
For large \(d\), \(F_q(z)\ge1/2\) on \(\|z\|_{\T_1}\le C/d\),
so \(\int_{\Omega_D}\sum_{j=1}^k F_q(z_j)\,d\nu(v,y)\ge\frac{\sigma k}{2}\).
The zero mode contributes at most \(k/q\), so some integer
\(1\le |a|<q\) satisfies
\(\big|\int_{\Omega_D}\sum_{j=1}^k e(az_j)\,d\nu(v,y)\big|\gtrsim_\sigma k\). Applying Cauchy--Schwarz
and expanding the square, we obtain
\[
 \sum_{j,l}|V_0(a(t_j-t_l))|\gtrsim_\sigma k^2 .
\]
Since \(|V_0|\le1\), at least \(c_\sigma' k^2\) pairs have
\(|V_0(a(t_j-t_l))|\ge c_\sigma'\) for some \(c_\sigma'>0\).
All the arguments lie in \([-1,1]\) eventually, since \(q\) is
fixed and \(\max_j|t_j|\to0\). Step~1 covers these arguments by
\(O(D/L)\) intervals of length \(1/D\).
The integers \(u_j=\lfloor Dt_j\rfloor\) are distinct by separation.
As \(|u_j-u_l-D(t_j-t_l)|<1\) and \(|a|\ge1\), each covering
interval accounts for at most four integer differences. Thus, if
\(r(h)=\#\{(j,l):u_j-u_l=h\}\), Cauchy--Schwarz on the set of
these differences gives
\[
 \sum_{h\in\Z}r(h)^2\gtrsim k^4\frac{L}{D}\ge\gamma k^3 .
\]

Applying the Balog--Szemer\'edi--Gowers theorem to this additive
energy bound gives a subset \(U\) of \(\{u_j\}\) with
\(\#U\gtrsim k\) and \(\#(U+U)\lesssim\#U\). Freiman's theorem in
\(\Z\) then places \(U\) in a proper generalized arithmetic
progression of bounded rank and volume \(O(k)\)
\cite[Theorems~2.31 and~5.33]{TaoVu}. Passing to a subsequence of fixed
rank, we write the progression as \(u_*+\sum_i l_i w_i\),
\(0\le l_i<N_i\), with integer steps. We may assume that each \(N_i\)
either remains bounded or tends to infinity. Fixing the bounded
coordinates by the pigeonhole principle, we obtain a set of indices
\(A\) of size \(\gtrsim k\). Since \(k\to\infty\), at least one side
is unbounded, and among the unbounded sides we choose \(i_0\)
maximizing \(N_i|w_i|\) and set \(R=\frac{N_{i_0}|w_{i_0}|}{D}\).
Then \(DR\to\infty\) and the selected times have diameter
\(O(R)\) by the bounded rank. For every interval \(W\) of length
\(\tau R\) we have
\begin{equation}\label{lin:diffuse}
 \#\{j\in A:t_j\in W\}\lesssim
 \Big(\tau+\frac{1}{N_{i_0}}\Big)k .
\end{equation}
Indeed, there are \(O(k/N_{i_0})\) choices
for the other coordinates by the volume bound. For each such
choice, at most \(\tau N_{i_0}+3\) values of the \(i_0\)-th
coordinate are possible, including the rounding error.
Thus in \eqref{lin:diffuse} the error in the proportion of times in \(W\) is
\(O(1/N_{i_0})\), uniformly in \(W\) and
independently of the cutoff \(Q\) chosen next.

\proofstep{3}{Comparison of two Fourier frequencies}
With the set \(A\) fixed, we test the incidences at two widely
separated frequencies. This will force more coincidences among
linear combinations of the selected times than \eqref{lin:diffuse}
permits. Fix an arbitrarily large integer \(Q\). For sufficiently
large \(d\), both \(F_q\) and \(F_Q\) are at least \(1/2\)
on the incidence interval.
Cauchy--Schwarz applied to the sum of the incidence indicators
therefore gives
\[
 \int_{\Omega_D}\Big(\sum_{j\in A}F_q(z_j)\Big)
       \Big(\sum_{l\in A}F_Q(z_l)\Big)\,d\nu(v,y)
 \ge \tfrac14\sigma^2(\#A)^2 .
\]
The Fourier terms for which the first index vanishes or the second
has modulus less than \(c_\sigma Q\) have total coefficient at most
\(1/q+2c_\sigma+1/Q\). Taking \(c_\sigma=\sigma^2/128\) and
\(Q\ge128/\sigma^2\) makes this sum less than \(\sigma^2/8\).
Since each exponential has modulus one and \(\nu\) has mass at most
one, we find indices \(a,b\) with \(1\le |a|<q\) and
\(c_\sigma Q\le |b|<Q\) such that
\[
 \sum_{j,l\in A}|V_{a+b}(a t_j+b t_l)|\gtrsim_\sigma (\#A)^2.
\]
For fixed \(Q\), all arguments eventually belong to \([-1,1]\), and
at least \(c(\sigma)(\#A)^2\) pairs satisfy
\(|V_{a+b}(at_j+bt_l)|\ge c(\sigma)\). Assigning each such pair to
one of the covering intervals of length \(1/D\) from Step~1 and
applying Cauchy--Schwarz, we find at least
\(c'(\sigma)\frac{L}{D}(\#A)^4\gtrsim k^3\) quadruples formed by two
pairs assigned to the same interval. Each such quadruple satisfies
\[
 |a(t_j-t_{j'})+b(t_l-t_{l'})|\le \frac{1}{D} .
\]
Although \(a,b\) may vary along the sequence, the lower bound
is uniform in \(Q\). Indeed, the Fourier coefficients of
\(F_q(z)F_Q(z')\) sum to one, Step~1 is uniform in the Fourier
index, and \(A\) was fixed before \(Q\). The diameter bound
on \(A\) gives \(|t_l-t_{l'}|\lesssim \frac{qR+D^{-1}}{c_\sigma Q}\).
For each \(l\) we apply \eqref{lin:diffuse} to this interval of
possible \(t_{l'}\). Given \(j,l,l'\), the constraint on \(t_{j'}\)
has length at most \(2/D\), so separation leaves at most
two choices of \(j'\). Comparing the two quadruple counts gives
\[
 c k^3\le C\Big(\frac{q}{Q}+\frac{1}{QDR}
                       +\frac{1}{N_{i_0}}\Big)k^3 ,
\]
with \(c,C>0\) independent of \(Q\). Dividing by \(k^3\) and
passing to the limit for each fixed \(Q\) yields
\(c\le C\frac{q}{Q}\), a contradiction for sufficiently large \(Q\).
\end{proof}

\Needspace{14\baselineskip}
The forward estimate used \(B_1B_2\le B^2/4\), which obscures
whether the two families concentrate together. We now retain
the product in \eqref{lin:level} and use velocity separation
and Lemma~\ref{lin:incidence} to count the initial rectangles
where both densities are large.

\begin{lemma}[Simultaneous concentration at the initial scale]\label{lin:simultaneous}
Consider a sequence of data \(J,d,D,b_1,b_2\) as in
Lemma~\ref{lin:initial}, with \(D\ge C_0d\) and \(B_1,B_2,B\)
defined by \eqref{lin:B}. Suppose that for some fixed \(C>0\)
and a parameter \(L\) that may vary along the sequence,
\begin{equation}\label{lin:flat}
 d\to\infty,\quad L\ge1,\quad \frac{D}{L}\to\infty,\quad
 \|b_i\|_{\ell^\infty}\le C L^{-\frac{1}{2}}\quad(i=1,2).
\end{equation}
Then for every fixed \(\kappa>0\),
\begin{equation}\label{lin:both}
 L\int_{\T_1\times3J}\mathbf{1}_{\{B>\kappa d\}} B_1B_2\,dx\,dt\longrightarrow0 .
\end{equation}
\end{lemma}
\begin{proof}
For fixed \(\kappa\) we eventually have \(\kappa d\ge C_1\), so
\eqref{lin:B-large} and \(\sum_{i,n}|b_{i,n}|^4\le 2C^2 L^{-1}\)
bound the same expression with \(B^2\) in place of \(B_1B_2\) by
\(O_\kappa(1)\). On \(\{B>\kappa d,\ \min(B_1,B_2)<\eta d\}\)
we have \(B_1B_2\le\frac{\eta}{\kappa} B^2\), giving a contribution
of \(O_\kappa(\eta)\) for each fixed \(\eta>0\). It suffices to
show that the set where both \(B_i\) are at least \(\eta d\) has measure
\(o\bigl(\frac{1}{Ld^2}\bigr)\).

To track the initial mass, define a measure \(\nu_i\) on \(\R\times\T_1\) by
\[
 d\nu_i(v,y)=\sum_{\theta}\mathbf1_{-2\theta}(v)
              |E_\theta b_i(y,0)|^2\,\frac{dv}{2d}\,dy,
\]
where the sum runs over the occupied intervals \(\theta\).
This measure has mass at most one and is supported on \(|v|\lesssim D\).
By \eqref{lin:flat} each \(\theta\) contributes mass at most
\(\frac{C^2d}{L}\), distributed uniformly over an interval of
length \(2d\). The intervals have disjoint interiors, so the
velocity marginal has density at most \(\frac{C^2}{2L}\). Each occupied
\(\theta\) lies within distance \(d\) of its support interval, so
the two velocity supports are separated by at least
\(2(D-2d)\ge D\) for \(C_0\ge4\).

We claim that for \(t\in3J\), with constants depending on \(\eta\),
\begin{equation}\label{lin:tubes}
 B_i(x,t)\ge\eta d\quad\Longrightarrow\quad
 \nu_i\left\{(v,y):\|y+vt-x\|_{\T_1}\le \frac{C_\eta}{d}\right\}\ge c_\eta .
\end{equation}
Indeed, for \(|s|\le A/d^2\), inserting a smooth cutoff equal to one
on \(\theta\) gives
\[
 |E_\theta b_i(z,s)|^2\lesssim_A d
 \int_{\T_1} (1+d\|z+2c_\theta s-y\|_{\T_1})^{-6}
             |E_\theta b_i(y,0)|^2\,dy.
\]
To see this, factor out the tangent phase at \(c_\theta\). The remaining
multiplier is the product of a fixed smooth cutoff in \(\frac{n-c_\theta}{d}\)
and \(e((n-c_\theta)^2s)\), with uniformly bounded rescaled derivatives.
The estimate follows by periodizing the kernel and applying
Cauchy--Schwarz.

In the convolution in \eqref{lin:B} the kernel has integral
\(O(A^{-2})\) over the shifts with
\(d|u+2c_\theta w|+d^2|w|>A\), by a change of variables. Since
\(\|E_\theta b_i\|_\infty^2\le d\|\mathbf1_\theta b_i\|_2^2\),
these shifts contribute \(O(dA^{-2})\) after summation. For the
remaining shifts put \((z,s)=(x-u,t-w)\). Then
\(|s|\le (A+2)d^{-2}\) and for every \(v\in-2\theta\),
\[
 |z+2c_\theta s-(x-vt)|
 \le |u+2c_\theta w|+|v+2c_\theta|\,|t|
 \le \frac{A+2}{d}.
\]
Averaging the kernel estimate over \(v\in-2\theta\) with normalized
measure and summing over \(\theta\), we get, for \(R\ge 2(A+2)\),
\[
 \frac{B_i(x,t)}{d}\le C A^{-2}
 +C_A\Big(\nu_i\{\|y+vt-x\|_{\T_1}\le \tfrac{R}{d}\}
                     +R^{-6}\Big).
\]
Taking \(A\) large in terms of \(\eta\) and then \(R=C_\eta\)
large in terms of \(A,\eta\) proves \eqref{lin:tubes}.

Partition \(\T_1\times3J\) into rectangles of width \(1/d\)
and height \(\frac1{Dd}\), truncating at the time endpoints.
Choose one point of the simultaneous level set in every rectangle
it meets. Velocity separation ensures that only \(O_\eta(1)\)
chosen points have times in any interval of length \(4/D\).
Indeed, for fixed \((v_i,y_i)\) in the respective supports, the
two tube conditions require
\[
 \|y_1-y_2+(v_1-v_2)t\|_{\T_1}\le \frac{2C_\eta}{d} .
\]
Since \(D\le|v_1-v_2|\lesssim D\), this restricts \(t\) to \(O(1)\)
subintervals of length \(O_\eta\bigl(\frac{1}{Dd}\bigr)\) within the given interval.
On each such subinterval, \(x\) lies within distance \(O_\eta(1/d)\)
of a fixed point on \(\T_1\). Hence at most \(O_\eta(1)\) rectangles
can occur for this pair. If \(\mathcal A\) indexes the chosen
points in the given time interval and \(U_{i,j}\) is the tube
in \eqref{lin:tubes} for the \(j\)-th point and family \(i\), then
\[
 c_\eta^2\#\mathcal A\le
 \int_{(\R\times\T_1)^2}\sum_{j\in\mathcal A}\mathbf1_{U_{1,j}\times U_{2,j}}
 \big((v_1,y_1),(v_2,y_2)\big)\,d\nu_1(v_1,y_1)\,d\nu_2(v_2,y_2)\lesssim_\eta1 .
\]

Greedy selection retains a fixed positive fraction of the points
with times separated by \(2/D\). Since \(3J\) shrinks to zero,
\eqref{lin:tubes} and Lemma~\ref{lin:incidence} for \(\nu_1\)
give \(o(D/L)\) points in total. Each rectangle has area at most
\(\frac1{Dd^2}\), so the simultaneous level set has measure
\(o\bigl(\frac1{Ld^2}\bigr)\). Since \(B_i\lesssim d\), its
contribution is \(o(1)\) for fixed \(\eta\), and letting
\(\eta\downarrow0\) proves \eqref{lin:both}.
\end{proof}

\Needspace{5\baselineskip}
\begin{proof}[Proof of Theorem~\ref{linear}~(ii)]
For two separated intervals as in \eqref{lin:product}, we first
use Lemma~\ref{lin:simultaneous} to show that
\(T\log(2+m)\to0\) and \(\mathcal P_J(a_1)\to0\) imply
\begin{equation}\label{lin:one}
 \|Ea_1 Ea_2\|_{L^3(\T_1\times J)}\to0.
\end{equation}
Here \(\|a_i\|_{\ell^2}\le1\), each support has at most \(m\)
points and the two intervals of length \(D\ge C_0d\) may vary
along the sequence. Discarding zero factors and intervals of
zero length, we have \(T\to0\) and hence \(d\to\infty\).
We center \(J\) at zero by adjusting the phases and apply the
common frequency translation preceding \eqref{lin:B}. Both
operations preserve the packet supremum on the corresponding
time interval.
By \eqref{lin:forward} and the proof of \eqref{lin:product}, the
region where the factors differ by a ratio greater than \(H^2\)
contributes \(O(H^{-6})\) to the cube of this norm. For fixed \(H\)
it therefore suffices to consider the sets \(A_\alpha\) defined with
the constant \(2H\). In \eqref{lin:delete} we also use \(2H\), so both retained
extensions have modulus at least \(\frac{\alpha}{4H}\) on \(A_\alpha\).
All applications of \eqref{lin:level} below are therefore to the
retained sequences with parameter \(4H\).

Since the levels \(\alpha<1\) contribute \(O(T)\), we may restrict
attention to \(\alpha\ge1\). For those levels with \(p_\alpha\le\tau\)
we choose \(\beta=C_1+d p_\alpha^{5/8}\) in \eqref{lin:level}.
Indeed, \(Td^2\le1\) gives \(T\beta^2\lesssim T+p_\alpha^{5/4}\).
By \eqref{lin:B-large} and \eqref{lin:delete} the integral term,
including its prefactor \(\alpha^2\), is bounded by
\[
 C_H p_\alpha^{\frac32}\log(2+p_\alpha^{-\frac58})
 \lesssim_H p_\alpha^{\frac54}\quad (0<p_\alpha\le\tau<1).
\]
Only \(O_H(\log(2+m))\) levels with \(\alpha\ge1\) can be nonempty.
Since \(\sum_\alpha p_\alpha\lesssim1\), we obtain
\[
 \sum_{\substack{\alpha\ge1\\p_\alpha\le\tau}}\alpha^6|A_\alpha|
 \lesssim_H T\log(2+m)+\tau^{\frac14}.
\]
At most \(C\tau^{-1}\) levels remain, so for fixed \(H,\tau\)
it suffices to treat a level maximizing \(\alpha^6|A_\alpha|\)
among them. We may pass to a subsequence on which the maximum
is positive.

To apply Lemma~\ref{lin:simultaneous} at this level, set
\(L=\alpha^2\). The original support interval of \(a_1\)
contains at most \(\lceil D\rceil\) integers, so on \(A_\alpha\)
\[
 \frac{\alpha}{2H}\le |Ea_1|\le\sqrt{\lceil D\rceil}\,\mathcal P_J(a_1).
\]
Hence \(L/D\lesssim H^2\mathcal P_J(a_1)^2\to0\).
It is essential here to use \(a_1\), since deletion need not
preserve smallness of the packet supremum. For the retained
coefficients the bound
\(\|b_i\|_\infty\le\frac{C_{2H}\sqrt{p_\alpha}}{\alpha}
\lesssim_H L^{-1/2}\) suffices to verify \eqref{lin:flat}.
For fixed \(\kappa>0\) take \(\beta=\kappa d\) in \eqref{lin:level}.
The integral term tends to zero by \eqref{lin:both}, since its
prefactor is exactly \(L\). Using \(Td^2\le1\), we obtain
\[
 \limsup \alpha^6|A_\alpha|\lesssim_H\kappa^2 .
\]
On the region of comparable amplitudes we used
\(\alpha\le |Ea_1 Ea_2|^{1/2}<2\alpha\), so each level
contributes at most \(64\alpha^6|A_\alpha|\) to the cube of the
norm. Summing the preceding bounds gives
\[
 \limsup\|Ea_1 Ea_2\|_{L^3(\T_1\times J)}^3
 \le C H^{-6}+C_H\big(\tau^{\frac14}+\tau^{-1}\kappa^2\big).
\]
Here \(C\) is absolute and \(C_H\) is independent of
\(\tau,\kappa\). Letting first \(\kappa\downarrow0\), then
\(\tau\downarrow0\) and finally \(H\to\infty\) proves \eqref{lin:one}.

To sum over Whitney pairs, we extend \eqref{lin:one} to the
whole time axis with weight \(\psi_D\). For fixed \(R\ge1\)
and \(t\) outside \(J\) within distance \(RD^{-2}\) of an
endpoint \(t_*\), summation by parts gives
\[
 \|Ea_1(\cdot,t)\|_\infty\lesssim_R
       \sqrt D\,\mathcal P_J(a_1).
\]
To verify this bound, translate the first frequency interval into
\([0,D+1]\) by an integer shift and put \(s=t-t_*\). The variation
of the phase satisfies
\[
 \sum_{0\le n\le D+1}|e((n+1)^2s)-e(n^2s)|
 \lesssim D^2|s|\le R .
\]
Every partial sum at \(t_*\) is bounded by
\(\sqrt{\lceil D\rceil}\mathcal P_J(a_1)\), by continuity even
for an open endpoint. Since
\(\int_{\T_1}|Ea_2(x,t)|^3\,dx\lesssim\sqrt D\), integration over the
two strips of total length at most \(2RD^{-2}\) gives a contribution
of \(O_R(\mathcal P_J(a_1)^3)\) to the weighted integral of
\(|Ea_1 Ea_2|^3\). The rest of the
complement contributes at most
\[
 C D^2\int_{\operatorname{dist}(t,J)>RD^{-2}}\psi_D(t)^3\,dt
 \lesssim R^{-2}.
\]
Taking the upper limit for fixed \(R\) and then sending \(R\) to
infinity gives \(\|\psi_D Ea_1 Ea_2\|_{L^3(\T_1\times\R)}\to0\).

We now apply \eqref{lin:whitney} to the sequence in
Theorem~\ref{linear}. The forward bound \eqref{lin:forward}
and the estimate outside \(J\) in its proof give \(b_{I,I'}=O(1)\).
For each fixed \(\eta>0\) we also have \(b_{I,I'}\to0\)
uniformly over pairs with \(\max(m_I,m_{I'})\ge\eta\).
Indeed, along any sequence of such pairs with nonzero masses,
normalize each restriction by its norm. The one of mass at
least \(\eta\) then has packet supremum at most
\(\eta^{-1/2}\mathcal P_J(a)\), since two frequency
intervals intersect in an interval or the empty set. The
weighted version of \eqref{lin:one} gives the asserted decay.

By \eqref{lin:massweights} with \(r=1\) the total weight of all
pairs is bounded, so the pairs just considered contribute \(o(1)\)
to \eqref{lin:whitney} for each fixed \(\eta>0\). For the remaining
pairs we split at \(\mu_a(9I)=r\) and use \eqref{lin:massweights}
and \eqref{lin:tinypair}. Together with the decay of \(G_0\)
proved after \eqref{lin:near}, this yields
\[
 \limsup\|Ea\|_{L^6(\T_1\times J)}^4
 \lesssim r^{\frac23}+\eta r^{-\frac43}\quad(0<r,\eta<1).
\]
Letting \(\eta\downarrow0\) for fixed \(r\) and then \(r\downarrow0\)
proves \eqref{lin:inverse} and completes the proof of
Theorem~\ref{linear}.
\end{proof}

\subsection{Consequences for free solutions}\label{sec:free-consequences}

\begin{proof}[Proof of the equivalence in Remark~\ref{intro:formulations}]
For \(a_n=\mathbf{1}_S(n)\langle f,e_n\rangle\), we have
\[
 (e^{it\partial_x^2}P_Sf)(x)
 =\frac{1}{\sqrt{2\pi}}Ea\Bigl(\frac{x}{2\pi},-\frac{t}{2\pi}\Bigr).
\]
Thus, with \(J'=-J/(2\pi)\),
\[
 \|e^{it\partial_x^2}P_S f\|_{L^6(J\times\T)}^6
 =\frac{1}{2\pi}\|Ea\|_{L^6(\T_1\times J')}^6,\quad
 \sup_{\substack{I,\ t\in J\\ x\in\T}}
 \frac{|(e^{it\partial_x^2}P_I P_S f)(x)|}{\sqrt{|I|}}
 =\frac{\mathcal P_{J'}(a)}{\sqrt{2\pi}} .
\]
Since \(\|P_S f\|_2=\|a\|_{\ell^2}\) and every sequence supported
on \(S\) arises in this way, the two forward estimates are equivalent.

For each \(\eps>0\), \eqref{lin:inverse} yields
\(\delta_\eps,c_\eps>0\) such that \(\mathcal P_J(a)\ge c_\eps\)
whenever \(\|a\|_{\ell^2}\le1\), \(|J|\log(2+m)\le\delta_\eps\)
and \(\|Ea\|_{L^6(\T_1\times J)}\ge\eps\). Indeed, if this failed
for some fixed \(\eps\), taking \(\delta_\eps=c_\eps=1/j\)
would give a sequence contradicting \eqref{lin:inverse}.
Restricting to unit vectors and changing variables now gives
\eqref{intro:inverse}, after decreasing the packet constant if
necessary to select an interval \(I\).

Conversely, suppose that the spacetime norms in \eqref{lin:inverse}
stay bounded away from zero along a subsequence. By \eqref{lin:forward}
and \(|J_j|\log(2+\#S_j)\to0\), the coefficient norms are then
bounded below by a positive constant. Dividing by these norms
preserves the vanishing of the packet suprema and can only increase
the spacetime norms, since \(\|a^{(j)}\|_{\ell^2}\le1\).
Changing variables back to \(\T\) now gives unit data violating
\eqref{intro:inverse} for all sufficiently large \(j\) in the subsequence.
\end{proof}

Below exponent six the dyadic amplitude sum converges without
a logarithmic loss. Although the next estimate follows from the
weak endpoint bound of Deng~et~al.~\cite[Theorem~1.1]{DFGGL},
we derive it directly from the preceding argument.

\begin{corollary}\label{lin:subcritical}
For \(2\le p<6\) and \(|J|\le1\),
\[
 \|Ea\|_{L^p(\T_1\times J)}\lesssim_p\|a\|_{\ell^2}.
\]
\end{corollary}
\begin{proof}
By H\"older's inequality it suffices to consider \(4<p<6\) and
\(T=1\). Write \(q=p/2\) and \(q'=\frac{q}{q-1}\). For fixed \(m\), let
\(\mathcal K_p\) be the finite supremum obtained by replacing \(L^6\)
with \(L^p\) in the definition of \(\mathcal K(1,m)\).
For a separated pair of normalized extensions, the
part with \(H^{-2}\le u_1/u_2\le H^2\) contributes at most
\[
 C_{p,H}\left(\sum_{\alpha<1}\alpha^p+
      \sum_{\alpha\ge1}\alpha^{p-6}(1+p_\alpha)\right)
 \lesssim_{p,H}1
\]
to the integral of \((u_1u_2)^q\), by \eqref{lin:levels} with \(2H\).
Both sums run over dyadic \(\alpha\), so the second converges
because \(p<6\). The complementary region contributes at most
\(2H^{-p}\mathcal K_p^p\). To sum these estimates over Whitney pairs,
let \(b^{(q)}_{I,I'}\) denote the quantity obtained from \(b_{I,I'}\)
by replacing the norm with \(L^q\). Outside \(J\), the contribution
to its \(q\)-th power is
\(O(D^{q-3})\), by integrating two powers in space, bounding the
other \(2q-2\) powers by Bernstein and using
\(\int_{\R\setminus J}\psi_D(t)^q\,dt\lesssim_q D^{-2}\).

The interpolation in \eqref{lin:whitney} now gives
\(\ell^{q'}(L^q)\to L^q\) at each scale. With
\(\gamma=2/q'-1\), H\"older and \(\sum_{\mathcal W_D}\mu_a(9I)\lesssim1\)
give
\begin{align*}
 \Big\|\sum_D G_D\Big\|_{L^q(\T_1\times J)}^2
 &\lesssim_p\sum_D\left(\sum_{\mathcal W_D}
    (b^{(q)}_{I,I'}\sqrt{m_I m_{I'}})^{q'}\right)^{\frac{2}{q'}}\\
 &\lesssim_p\sum_{D,\mathcal W_D}(b^{(q)}_{I,I'})^2
             \frac{m_I m_{I'}}{\mu_a(9I)^\gamma}.
\end{align*}
Since \(0<\gamma<1/3\) and \(\mu_a(9I)\le1\), the weights sum to
\(O(1)\) by \eqref{lin:massweights}. Including \eqref{lin:near} and
raising to the power \(q/2\), we obtain
\(\mathcal K_p^p\le C_{p,H}+C_p H^{-p}\mathcal K_p^p\).
Choosing \(H\) large enough in terms of \(p\) and absorbing the last
term gives a bound independent of \(m\), which extends to general
data by density.
\end{proof}

The concentration in Theorem~\ref{linear} gives both a smooth
test for profile extraction and a lower bound for a uniformity
norm. Suppose that \(S\) is finite, \(\|a\|_{\ell^2}\le1\),
\(\operatorname{supp}a\subset S\) and
\(\|Ea\|_{L^6(\T_1\times J)}\ge\eps\).
If \(T\log(2+\#S)\) is sufficiently small in terms of \(\eps\),
then the quantitative form of \eqref{lin:inverse} proved above
gives an interval \(I=\{l,\ldots,l+K-1\}\), a time \(t_0\in J\)
and a point \(x_0\in\T_1\) such that
\begin{equation}\label{lin:phase}
 \left|\sum_{n\in I}a_n e(nx_0+n^2t_0)\right|\ge c_\eps\sqrt K .
\end{equation}
We may decrease \(c_\eps\) to ensure \(t_0\in J\). By Cauchy--Schwarz,
\[
 \sum_{n\in I}|a_n|^2\ge c_\eps^2,\quad K\le c_\eps^{-2}\#S .
\]

To replace the sharp cutoff in \eqref{lin:phase}, fix any
nonzero \(p\in C_c^\infty(\R)\). There exist a dyadic integer
\(N\asymp_p K\), \(n_0\in\Z\) and \(x_1\in\T_1\) such that
\begin{equation}\label{lin:smoothpacket}
 N^{-\frac{1}{2}}\left|\sum_n p\bigl(\tfrac{n-n_0}{N}\bigr)a_n e(nx_1+n^2t_0)\right|
   \gtrsim_{\eps,p}1 .
\end{equation}
Indeed, choose a closed interval of positive length on which \(|p|\)
is bounded away from zero. Taking \(N/K\) sufficiently large depending
only on \(p\) and rounding the translation to an integer, we can
arrange that \(\frac{[l,l+K]-n_0}{N}\) lies in this interval.
To smooth the endpoints, take \(b\in C_c^\infty((0,1))\) with
\(0\le b\le1\) and \(b=1\) on \([\eta,1-\eta]\). By Cauchy--Schwarz,
replacing \(\mathbf{1}_I\) by \(b\bigl(\tfrac{n-l}{K}\bigr)\) in \eqref{lin:phase}
introduces an error of at most \((2\eta K+2)^{1/2}\), which is
bounded by \(\frac{c_\eps\sqrt K}{2}\) if we first choose \(\eta\) small and
then \(K\) large. The multiplier with symbol
\[
 \frac{b\bigl(\tfrac{n-l}{K}\bigr)}{p\bigl(\tfrac{n-n_0}{N}\bigr)}
\]
extended by zero off the support of the numerator has kernel
uniformly bounded in \(L^1(\T_1)\), by rescaling and periodization.
Applying this multiplier to the sum in \eqref{lin:smoothpacket}
recovers the smoothed sum, so the lower bound follows by taking
the supremum over \(x_1\). For bounded \(K\), Parseval's identity
and the mass bound on \(I\) give the same conclusion. Conversely,
summation by parts bounds the left-hand side of \eqref{lin:smoothpacket}
by \(C_p\mathcal P_J(a)\).

For real \(p\), let \(P_N\) have symbol \(p(n/N)\).
The left side of \eqref{lin:smoothpacket} is then the modulus of
the pairing of \(Ea(\cdot,t_0)\) with
\[
 N^{-\frac{1}{2}}e(n_0x)P_N\delta_{x_1}.
\]
Thus the leading coefficient of the quadratic phase detected
in \eqref{lin:phase} is the time \(t_0\) of the packet.

To express this correlation in terms of the Gowers uniformity
norm \cite{Gowers}, let \(G=\Z/(8K\Z)\) and set
\(g(r)=\sqrt K\,a_{l+r}\) for \(0\le r<K\) and \(g(r)=0\) elsewhere
in \(G\). With \(\mathcal C\) denoting complex conjugation and
\(\mathbb E\) normalized averaging, we have
\[
 \|g\|_{U^3(G)}^8=
 \mathbb E_{r,h_1,h_2,h_3\in G}
  \prod_{\omega\in\{0,1\}^3}
   \mathcal C^{|\omega|}g(r+\omega\cdot h).
\]
We claim that \(\|g\|_{U^3(G)}\ge c_\eps/8\). For any cube contributing
a nonzero term to the average, the representatives of its vertices in
\([0,K)\) form a cube in \(\Z\), since parallel edge differences are
congruent modulo \(8K\) and have absolute value less than \(K\).
Consequently multiplying \(g\) on its support by
\(e((l+r)x_0+(l+r)^2t_0)\) leaves its \(U^3\) norm unchanged, as the
third difference of the phase vanishes on each such cube. By
\eqref{lin:phase} the mean of the resulting function has modulus at
least \(c_\eps/8\), while repeated Cauchy--Schwarz bounds that modulus
by \(\|g\|_{U^3(G)}\).

For the comparison with Euclidean profiles in
Section~\ref{sec:nlprofiles}, we also need to control the free
evolution away from the time of concentration. After translating
that time to zero, we consider intervals that approach zero
but escape every bounded set in the rescaled variable \(N^2t\).

\Needspace{10\baselineskip}
\begin{lemma}[Decay away from the concentration time]\label{lin:profile-decay}
Let \(J=J_N\subset\R\) be a nonempty bounded interval of
length \(T=|J|\). Suppose that as \(N\to\infty\) through
positive integers,
\[
 T\log(2+N)\to0,\quad \sup_{t\in J}|t|\to0,\quad
 N^2\operatorname{dist}(0,J)\to\infty .
\]
Then for every fixed Schwartz function \(\phi\) on \(\R\),
\begin{equation}\label{lin:extinct}
 \left\|N^{-\frac{1}{2}}\sum_n\phi\bigl(\tfrac{n}{N}\bigr)e(nx+n^2t)\right\|_{L^6(\T_1\times J)}
 \longrightarrow0 .
\end{equation}
\end{lemma}
\begin{proof}
We first estimate the sum near rational times for
\(\phi\in C_c^\infty(\R)\). If \(N\) is a positive integer,
\(a,q\) are coprime integers with \(1\le q\le N\) and
\(|t-a/q|\le\frac1{Nq}\), then uniformly in \(x\in\T_1\),
\begin{equation}\label{lin:weyl}
 \left|\sum_n\phi\bigl(\tfrac{n}{N}\bigr)e(nx+n^2t)\right|
 \lesssim_\phi \frac{N}{\sqrt{q(1+N^2\bigl|t-\tfrac{a}{q}\bigr|)}} .
\end{equation}
Indeed, put \(\tau=N^2(t-a/q)\) and \(I(u,\tau)=\int_\R\phi(z)e(uz+\tau z^2)\,dz\). Splitting the sum into residue classes modulo \(q\) and applying Poisson summation, we obtain
\[
 \frac{N}{q}\sum_{l\in\Z}
 \left(\sum_{r\bmod q}e\bigl(\tfrac{ar^2+lr}{q}\bigr)\right)
 I\Bigl(N\bigl(x-\tfrac{l}{q}\bigr),\tau\Bigr).
\]
Expanding the squared modulus of the inner sum and grouping
pairs by their difference \(h\) leaves only \(q\mid 2h\), so
the modulus is at most \(\sqrt{2q}\). The second derivative
test gives \(|I(u,\tau)|\lesssim_\phi(1+|\tau|)^{-1/2}\),
while integration by parts gives
\(|I(u,\tau)|\lesssim_\phi(1+|u|)^{-2}\) for
\(|u|\ge C_\phi(1+|\tau|)\). Since the arguments in \(u\) are
spaced by \(N/q\ge\max(1,|\tau|)\), only boundedly many
terms require the first bound. Summing the second over the
remaining terms proves \eqref{lin:weyl}.

For \(\phi\in C_c^\infty(\R)\), Dirichlet's approximation
theorem covers \(J\) by the arcs in \eqref{lin:weyl}. Using
the spatial \(L^2\) bound for two factors and \eqref{lin:weyl}
for the other four, we bound the contribution of the arc at zero
to the sixth power in \eqref{lin:extinct} by
\(C_\phi(1+N^2\operatorname{dist}(0,J))^{-1}\). Each remaining
arc contributes at most \(C_\phi q^{-2}\). For each \(q\) at
most \(O(1+qT)\) arcs meet \(J\), so their total over all
nonzero centers, starting at the least denominator \(q_0\), is
bounded by
\[
 C_\phi\sum_{q_0\le q\le N}\frac{1+qT}{q^2}
 \lesssim_\phi q_0^{-1}+T\log(2+N)\longrightarrow0 ,
\]
where \(q_0^{-1}=0\) if there is no nonzero center. Indeed,
\(q_0^{-1}\le\sup_{t\in J}|t|+N^{-1}\to0\) by the defining
inequality for the arcs. For a general Schwartz function we
insert a smooth cutoff and apply \eqref{lin:forward} on
\(|n|\sim2^kN\). The coefficient norms decay faster than every
power of \(2^{-k}\), absorbing the loss \(C(1+k)^{1/6}\)
in \eqref{lin:forward} and giving a uniformly summable tail.
This proves \eqref{lin:extinct}.
\end{proof}

\subsection{Weighted six-wave near resonances}\label{sec:six}

Theorem~\ref{linear} also controls weighted counts of six-wave
near resonances. To interpret the arithmetic condition in
\eqref{six:weighted}, put \(\omega=e(1/3)\) and
\(z=(n_1-n_2)-\omega(n_2-n_3)\). The Eisenstein norm satisfies
\[
   2|z|^2=3(n_1^2+n_2^2+n_3^2)-(n_1+n_2+n_3)^2 .
\]
For the corresponding \(z'\) of the second triple, \(\Delta_1=0\)
thus gives \(3\Delta_2=2(|z|^2-|z'|^2)\). The two norms differ
by at most \(3H/2\) in the near-resonant sum, a restriction
we impose by localizing the sixth moment in time.

\begin{proof}[Proof of Corollary~\ref{cor:six}]
To majorize the allowed frequency differences by a nonnegative
Fourier weight, we take \(w(t)=(1-2H|t|)_+\). Its Fourier transform
is nonnegative and satisfies
\[
 \widehat w(\xi)=\frac1{2H}
   \left(\frac{2H}{\pi\xi}\sin\Bigl(\frac{\pi\xi}{2H}\Bigr)\right)^2
       \gtrsim H^{-1}\quad (|\xi|\le H).
\]
Setting \(U_i=E(|a^{(i)}|)\) and integrating first in \(x\), we obtain
\[
 \begin{aligned}
  &\int_\R w(t)\int_{\T_1} U_1U_2U_3\overline{U_4U_5U_6}\,dx\,dt\\
  &\quad =\sum_{\Delta_1(\mathbf n)=0}
    \widehat w(\Delta_2(\mathbf n))\prod_{i=1}^6|a^{(i)}_{n_i}|
  \gtrsim \frac1H
  \sum_{\substack{\Delta_1(\mathbf n)=0\\|\Delta_2(\mathbf n)|\le H}}
       \prod_{i=1}^6|a^{(i)}_{n_i}| .
 \end{aligned}
\]
By H\"older's inequality and \eqref{lin:forward}, the integral is bounded by
\[
 C\big(1+H^{-1}\log(2+m)\big)\prod_{i=1}^6\|a^{(i)}\|_{\ell^2},
\]
which proves \eqref{six:weighted}.

If all six sequences coincide and the sum is at least \(\eta H\),
the same identity yields
\[
 \int_{-\frac{1}{2H}}^{\frac{1}{2H}}\int_{\T_1}|E(|a|)|^6\,dx\,dt\gtrsim\eta .
\]
For \(C_\eta\) sufficiently large in the lower bound on \(H\),
\eqref{lin:phase} applied to \(|a|\) and the triangle inequality
give \eqref{six:inverse}. When \(a=m^{-1/2}\mathbf1_S\),
this reads
\[
 c_\eta\sqrt{m|I|}\le\#(S\cap I)\le\min(m,|I|),
\]
giving both the required size of \(I\) and the lower bound for
\(\#(S\cap I)\).

To prove sharpness for \(S=\{1,\ldots,m\}\), we derive separate
lower bounds of orders \(Hm^3\) and \(m^3\log(2+m)\). We first
group the \(m^3\) triples by their sum and the interval
\([jH,(j+1)H)\) containing their sum of squares. Since there are
\(O(m^3/H)\) classes for \(1\le H\le m^2\),
Cauchy--Schwarz gives at least \(cHm^3\) pairs of triples
with matching class labels.

For the logarithmic term, we parametrize the difference of two
exactly resonant triples by coprime positive integers \(p,q\)
and put \(r=\max(p,q)\). For \(r\le m/100\), choose
integers \(g,l\) between \(1\) and \(\frac{m}{20r}\), take an integer
\(n_3\) in \([m/3,2m/3]\) and set
\[
 \begin{aligned}
 n_1&=n_3-g(p+q)+ql,\quad n_2=n_3-gq-pl,\\
 (n_4,n_5,n_6)&=(n_1,n_2,n_3)+g(p,q,-p-q).
 \end{aligned}
\]
The restrictions on \(g,l\) and \(n_3\) ensure that all six
integers belong to \(S\). Writing \(v=(p,q,-p-q)\) and
\(w=(n_1,n_2,n_3)\), we have \(\sum_i v_i=0\) and
\(w\cdot v=-g(p^2+pq+q^2)=-\frac{g|v|^2}{2}\), so
\(|w+gv|^2=|w|^2\) and \(\Delta_1=\Delta_2=0\).
The difference determines \(g=\gcd(n_4-n_1,n_5-n_2)\), hence
\(p,q\), and \(n_1,n_3\) determine \(l\). Thus the parametrization
is injective. For dyadic \(2\le R\le m/100\), the number
of coprime pairs with \(R/2<r\le R\) is at least
\[
 R^2-\left(\frac{R}{2}\right)^2-R^2\sum_{j\ge2}j^{-2}\gtrsim R^2.
\]
Indeed, the last term bounds the number of pairs in \([1,R]^2\)
with a common divisor greater than one. Including the choices of
\(g,l,n_3\) gives at least \(cR^2(m/R)^2m=cm^3\)
sextuples per dyadic range. Summing over \(R\) gives the
logarithmic lower bound for large \(m\), while identical
triples suffice for bounded \(m\). Taking the larger of the two
lower bounds controls their sum up to a factor of two.
\end{proof}

\begin{remark}
Conversely, the weighted count in \eqref{six:weighted} recovers the
forward estimate \eqref{lin:forward}. For \(0<T\le1\), we center
\(J\) at zero by changing the phases of the coefficients and use the
weight \(v(t)=\Bigl(\frac{T}{\pi t}\sin\bigl(\frac{\pi t}{T}\bigr)\Bigr)^2\), which satisfies
\(v\gtrsim1\) on \(J\) and \(\widehat v(\xi)=T(1-T|\xi|)_+\).
Expanding the integral of \(v|Ea|^6\), taking absolute values and
applying \eqref{six:weighted} with \(H=T^{-1}\) gives
\eqref{lin:forward} in this range. The result for \(T>1\) follows
by partitioning \(J\) into intervals of length at most one.
\end{remark}

\begin{remark}\label{six:sharp-time}
The exact resonance count shows that the time scale in
\eqref{intro:forward} is optimal and that the threshold for
\(T\log(2+m)\) in the inverse estimate must depend on the lower
bound for the spacetime norm. To see this, let
\(b=m^{-1/2}\mathbf{1}_{\{1,\ldots,m\}}\). For any positive integer
\(L\), take \(a_{Lj}=b_j\) for \(1\le j\le m\) and set the remaining
coefficients equal to zero. Since \(Ea(x,t)=Eb(Lx,L^2t)\), periodicity
and the exact resonance count give, on every interval \(J\) of length
\(T\) with \(L^2T\ge2\),
\[
 \int_J\int_{\T_1} |Ea|^6\,dx\,dt
 \ge \frac{\lfloor L^2 T\rfloor}{L^2}
       \int_0^1\int_{\T_1} |Eb|^6\,dx\,dt
 \gtrsim T\log(2+m).
\]
For \(L=1\), averaging over time translations gives a lower bound \(cT\log(2+m)\) on some translate of \(J\) for every \(T>0\). A quadratic change of phase of \(b\) transfers this bound to \(J\) itself. On the other hand, an interval of length \(K\) contains at most \(1+K/L\) multiples of \(L\), so that
\[
 \mathcal P_J(a)\le\sup_{K\ge1}
 \frac{\min\bigl(m,1+\tfrac{K}{L}\bigr)}{\sqrt{mK}}
 \lesssim m^{-\frac{1}{2}}+L^{-\frac{1}{2}}.
\]
Taking \(L=m\) and \(T=\frac{\tau}{\log(2+m)}\) for any fixed \(\tau>0\), we see that the packet supremum tends to zero while the sixth moment stays bounded below by \(c\tau\).
\end{remark}

\begin{remark}
For complex coefficients one can retain the phases in the inverse estimate by using the triangular weight from the proof of Corollary~\ref{cor:six}. Put \(K_H(r)=2H\widehat w(r)\). If \(\|a\|_{\ell^2}=1\), \(\operatorname{supp}a\subset S\) and
\[
 \sum_{\Delta_1(\mathbf n)=0} K_H(\Delta_2(\mathbf n))
  a_{n_1}a_{n_2}a_{n_3}\overline{a_{n_4}a_{n_5}a_{n_6}}\ge\eta H ,
\]
then \eqref{lin:phase} holds for some \(|t_0|\le \frac{1}{2H}\), provided \(H\ge C_\eta\log(2+m)\). Indeed, the sum equals \(2H\int_\R w(t)\int_{\T_1}|Ea|^6\,dx\,dt\), so we can apply Theorem~\ref{linear} directly to \(a\).
\end{remark}

\section{Local theory, continuation and uniqueness}\label{sec:continuation}

Theorem~\ref{linear} controls the free evolution on intervals
whose length depends on the number of Fourier modes. To apply
it to \eqref{eq:nls}, we show that an a priori \(L^6\) bound
controls both the Sobolev norm and the high-frequency error in
the projected Duhamel formula. This prepares the comparison of
periodic and Euclidean solutions on shrinking intervals in
Section~\ref{sec:nlprofiles}, following Herr and Kwak
\cite[Section~7]{HK}. For uniqueness in Theorem~\ref{gwp}, we
also show that every distributional solution in \(C_tH^s_x\)
belongs to the space in which we construct the local flow.

We return to \(\T=\R/(2\pi\Z)\) and write
\(\widehat f(k)=\langle f,e_k\rangle\),
\(S(t)=e^{it\partial_x^2}\) and \(F(u)=\mu|u|^4u\).
For \(E\subset\Z\), let \(P_E\) denote orthogonal projection onto
the modes in \(E\), with \(P_{\le D}=P_{[-D,D]\cap\Z}\) and
\(P_{>D}=1-P_{\le D}\). We fix \(s>0\) and use
\(\|f\|_{H^s}^2=\sum_k\langle k\rangle^{2s}|\widehat f(k)|^2\),
where \(\langle k\rangle=\sqrt{1+|k|^2}\).

\subsection{Variation spaces and linear estimates}

To pass from free solutions to Duhamel integrals, we measure the
variation of each Fourier coefficient after removing the linear
oscillation. Following \cite{HHK,HKsmall,HTT}, we define the quadratic
variation norm of a right-continuous scalar function \(b\) on the
finite interval \(J=[a,b_1]\) by
\[
 \|b\|_{V^2(J)}^2=|b(a)|^2+
 \sup_{a=t_0<\cdots<t_m=b_1}
 \sum_{\nu=1}^m|b(t_\nu)-b(t_{\nu-1})|^2 .
\]
For \(\sigma\ge0\) we apply this norm mode by mode and set
\[
 \|u\|_{Y^\sigma(J)}^2=
 \sum_{k\in\Z}\langle k\rangle^{2\sigma}
 \|e^{itk^2}\widehat u(t,k)\|_{V^2(J)}^2 .
\]
Since \(b(t)=b(a)+(b(t)-b(a))\), the variation norm controls
\(\|u\|_{L^\infty_tH^\sigma_x(J)}\) up to an absolute constant.
To keep track of the dependence on the number of modes, we take
\(R\ge 2\) such that \(|J|\log R\le1\) and write
\(w_R(D)=\Bigl(1+\frac{\log(2+D)}{\log R}\Bigr)^{1/6}\).

\begin{lemma}\label{nl:variation}
If \(E\) is a finite set of at most \(D\) integers, \(D\ge1\), then
\begin{equation}\label{nl:transfer}
 \|P_Eu\|_{L^6(J)}\lesssim w_R(D)\|P_Eu\|_{Y^0(J)}.
\end{equation}
For \(H\in L^1(J\times\T)\), set
\(\mathcal D_a H(t)=\int_a^t S(t-r)H(r)\,dr\).
One can take this integral coefficientwise since
\(L^1_x\subset H^{-\sigma}_x\) for \(\sigma>1/2\).
For any finite \(E\), the Duhamel term satisfies
\begin{equation}\label{nl:dual}
 \|P_E\mathcal D_a H\|_{Y^0(J)}
 \lesssim\sup_{\substack{v=P_Ev\\ \|v\|_{Y^0(J)}\le1}}
 \left|\int_{J\times\T} H\overline v\,dx\,dt\right|.
\end{equation}
In particular, for any fixed \(B>0\) and \(1\le D\le R^B\),
\begin{equation}\label{nl:ret}
 \|P_{\le D}\mathcal D_a H\|_{L^6(J)}
 \lesssim_B\|H\|_{L^{\frac{6}{5}}(J)} .
\end{equation}
For the approximation underlying \eqref{nl:transfer}, assume
\(\#E\le D\) and \(\|P_Eu\|_{Y^0(J)}\le1\). Then
\(g(t)=S(-t)P_Eu(t)\) admits step approximations \(g_j\), \(j\ge0\),
sampled at the left endpoints of \(O(2^{2j})\) intervals, with
\begin{equation}\label{nl:steps}
\begin{aligned}
 \|g-g_j\|_{L^\infty_tL^2_x(J)}&\le2^{-j},\\
 \sup_{\|m\|_{\ell^\infty}\le1}
 \|m(-i\partial_x)(P_Eu-S(t)g_j)\|_{L^6(J)}
 &\lesssim w_R(D)\,2^{-\frac{2j}{3}}.
\end{aligned}
\end{equation}
The first bound in \eqref{nl:steps} also holds for \(E=\Z\).
For every \(2<p<6\) and every interval \(J\) of length at most one
we have
\begin{equation}\label{nl:subcritical}
 \|u\|_{L^p(J)}\lesssim_p\|u\|_{Y^0(J)}.
\end{equation}
\end{lemma}

\begin{proof}
Normalize \(\|P_Eu\|_{Y^0}=1\). By Parseval,
\(g(t)=S(-t)P_Eu(t)\) has \(L^2\) norm at most \(2\)
and quadratic variation at most \(1\). Moreover,
\(\sum_{k\in E}\sup_{t\in J}|\widehat u(t,k)|^2\le2\), so
coefficientwise right continuity gives right continuity in
\(L^2\) even for \(E=\Z\). For each \(j\ge0\), start at \(a\)
and sample \(g\) again when its distance from the last sample
first reaches or exceeds \(2^{-j}\), ending at \(b_1\) if no
such time exists. Right continuity ensures that each first
hitting time is attained. The resulting step function \(g_j\)
approximates \(g\) on \([a,b_1)\) with uniform error at most
\(2^{-j}\) and has at most \(1+2^{2j}\) intervals by the
variation bound.

With \(g_{-1}=0\), each difference \(g_j-g_{j-1}\) is constant on
the \(O(2^{2j})\) intervals of the common refinement and has norm
\(O(2^{-j})\). Applying the forward estimate of
Theorem~\ref{linear} on each interval and summing sixth powers gives
\[
 \|S(t)(g_j-g_{j-1})\|_{L^6(J)}
 \lesssim w_R(D)\,2^{\frac{j}{3}-j}.
\]
A spatial Fourier multiplier with symbol bounded by one preserves
the bounds on the step values. Since \(S(t)g_j\to P_Eu\) in
\(L^2(J\times\T)\), summing from level zero gives
\eqref{nl:transfer}, and summing above level \(j\) gives
\eqref{nl:steps}. Without a frequency cutoff the same sampling
argument and Corollary~\ref{lin:subcritical} give a bound of
\(O_p(2^{2j/p-j})\) at level \(j\) for data of unit
\(Y^0\) norm. The series converges for \(p>2\), proving
\eqref{nl:subcritical}.

For \eqref{nl:dual} fix a partition for each \(k\in E\).
The increments of the Duhamel interaction coefficients are
integrals of the corresponding coefficients of \(S(-t)H(t)\).
By \(\ell^2\) duality their joint norm is the supremum of the
absolute pairing of \(H\) with \(v=P_Ev\),
where \(e^{itk^2}\langle v(t),e_k\rangle\) is constant on each
half-open interval of the partition for \(k\). We normalize the
sum of the squared moduli of these constants over all modes and
intervals to one and set the terminal value to zero. For a given
mode, any partition samples a subsequence of the constants once
repetitions within a step are removed. Each constant then occurs
in at most two differences, so the squared variation is bounded
by four times the sum of the squared moduli. Including the initial
value and summing over modes yields \(\|v\|_{Y^0}^2\le5\).
Since the Duhamel term vanishes at \(a\), taking the supremum over
the original partitions proves \eqref{nl:dual}.

Finally, for \(1\le D\le R^B\) the weight \(w_R(2D+1)\) is
bounded in terms of \(B\). We may therefore apply
\eqref{nl:transfer} both to the projected Duhamel term and to the
test function in \eqref{nl:dual}, obtaining \eqref{nl:ret} by
H\"older's inequality.
\end{proof}

\subsection{Propagation of weighted norms}

To use \eqref{nl:ret} at low frequencies we must control the
tail above \(R^2\). A single estimate covers Sobolev weights
and weights whose order changes at a cutoff, with constants
independent of the cutoff.

Let \(W\) be a positive even weight on \(\R\). Suppose that for
some \(0<\alpha\le\beta\) and \(K\ge1\) we have
\begin{equation}\label{nl:orders}
 K^{-1}\left(\frac{\langle r\rangle}{\langle t\rangle}\right)^\beta
 \le \frac{W(r)}{W(t)}
 \le K\left(\frac{\langle r\rangle}{\langle t\rangle}\right)^\alpha
 \quad(0\le r\le t).
\end{equation}
Write \(\|u\|_{Y_W(J)}=\|W(-i\partial_x)u\|_{Y^0(J)}\).
For \(W(k)=\langle k\rangle^s\) this is the \(Y^s\) norm.
For \(0<s<1\) the weights
\(W_N(k)=\min\{\langle k\rangle,N^{1-s}\langle k\rangle^s\}\)
satisfy \eqref{nl:orders} with \((\alpha,\beta,K)=(s,1,1)\)
for every \(N\ge1\).

\begin{proposition}\label{nl:persist}
Let \(L<\infty\), \(R\ge2\) and \(J=[a,b_1]\) with
\(|J|\log R\le1\). There are constants \(\delta>0\) and
\(C<\infty\), depending only on \(\alpha,\beta,K,L\), with the
following property. If a smooth solution satisfies
\[
 \|u\|_{L^6(J)}\le L,\quad
 B=\|W(-i\partial_x)u(a)\|_2\le\delta W(R^2),
\]
then
\begin{equation}\label{nl:weighted}
 \|u\|_{Y_W(J)}+W(R^2)\|P_{>R^2}u\|_{L^6(J)}\le C B .
\end{equation}
In particular, if \(s>0\), \(\|u(a)\|_{H^s}\le R^s\) and
\(R\) is sufficiently large in terms of \(s,L\), then under the
same spacetime bound
\begin{equation}\label{nl:pers}
 \|u\|_{Y^s(J)}\lesssim_{s,L}R^s,\quad
 \|P_{>R^2}u\|_{L^6(J)}\lesssim_{s,L}R^{-s}.
\end{equation}
\end{proposition}

\begin{proof}
On \(I=[c,d]\subset J\), let \(X=\|u\|_{Y_W(I)}\) and
\(\ell=\|u\|_{L^6(I)}\). We first prove that
\begin{equation}\label{nl:local}
 X\le C_*\|W(-i\partial_x)u(c)\|_2+
 C_*\left(\ell^4+\frac{X}{W(R^2)}\ell^3\right)X ,
\end{equation}
where \(C_*\ge1\) depends only on the constants in
\eqref{nl:orders}. This estimate requires no smallness \mbox{assumption}.

For dyadic \(N\ge2\) let \(u_N=(P_{\le N}-P_{\le N/2})u\)
and put \(u_1=P_{\le1}u\). Telescoping \(F(P_{\le N}u)\) over
these scales singles out a factor \(u_N\) at each level. Up to
conjugation, the other four factors are \(P_{\le N}u\) or
\(P_{\le N/2}u\). The product is supported in \([-5N,5N]\),
so we only have to test the output at dyadic \(M\le8N\)
against \(v_M\) as in \eqref{nl:dual}.

Let \(D_0\) be the smallest dyadic integer at least \(R^2\).
First restrict the four remaining factors to \([-D_0,D_0]\).
The \(L^6\) boundedness of interval projections gives an
\(O(\ell)\) bound for each. Split the frequencies of \(u_N\)
and \(v_M\) into intervals of \(D_0\) consecutive integers.
For the pairing to be nonzero, the signed sum of two such
intervals must meet \([-4D_0,4D_0]\). Thus each interval has
only a bounded number of partners. Since \(w_R(D_0)\lesssim1\),
we can apply \eqref{nl:transfer} to the two localized factors,
use H\"older's inequality and sum by Cauchy--Schwarz in the
interval indices. This gives
\(C\ell^4\|u_N\|_{Y^0(I)}\|v_M\|_{Y^0(I)}\).

For the remaining terms we telescope the product of the four
factors over dyadic \(D>D_0\). This introduces one factor \(u_D\)
and leaves three factors supported in \([-D,D]\). Repeating
the interval decomposition at length \(D\), we apply
\eqref{nl:transfer} to \(u_D\) and the two localized factors.
Since \(\|u_D\|_{Y^0(I)}\lesssim \frac{X}{W(D)}\), the additional cost is
\[
 C\ell^3\|u_N\|_{Y^0(I)}\|v_M\|_{Y^0(I)} X
       \sum_{D>D_0}\frac{w_R(D)^3}{W(D)} .
\]
By \eqref{nl:orders}, the summand at \(D=2^jD_0\) is at most
\(\frac{C(1+j)^{1/2}2^{-j\alpha}}{W(R^2)}\), which is summable
since \(\alpha>0\). Also \(W(k)\asymp W(N)\) on the \(N\)-th
block and \(\frac{W(M)}{W(N)}\lesssim(M/N)^\alpha\) for
\(M\le8N\). Multiplying by \(W(M)\), using \eqref{nl:dual} and
summing in \(\ell^2_M\) by convolution in the dyadic indices
proves the nonlinear bound in \eqref{nl:local}. The free
evolution supplies the first term.

Choose \(\eta>0\) with \(C_*\eta^4<1/4\) and divide \(J\)
into at most \(P=1+\bigl\lceil(L/\eta)^6\bigr\rceil\) intervals with
\(\ell\le\eta\). We may assume \(B>0\), since otherwise mass
conservation gives \(u=0\). Suppose the initial weighted norm on
a piece is at most \(A B\), with \(1\le A\le(4C_*)^P\).
For smooth solutions \(X\) on initial segments is continuous
in the right endpoint, since the integral of
\(\|W(-i\partial_x)F(u)\|_2\) controls the additional variation.
At a first crossing of \(X=2C_* A B\), the right side of
\eqref{nl:local} would be strictly less than \(X\) provided
\(2C_*^2(4C_*)^P\delta\eta^3<1/4\).
With this choice of \(\delta\) we therefore have \(X\le2C_* A B\),
so the endpoint norm is at most \(4C_* A B\).

Iterating from \(A=1\) bounds the norm on each piece.
To join adjacent pieces, extend the interaction representation
on the first by its last value. The difference vanishes on
the first piece and has the original increments on the
second. The triangle inequality over at most \(P\) pieces gives
\(\|u\|_{Y_W(J)}\lesssim B\). Finally, by
\eqref{nl:transfer} on the blocks \(D>R^2\), retaining only
frequencies above the cutoff in the first block,
\[
 \|P_{>R^2}u\|_{L^6(J)}
 \lesssim B\sum_{D>R^2}\frac{w_R(D)}{W(D)}
 \lesssim \frac{B}{W(R^2)}.
\]
This proves \eqref{nl:weighted}. For the Sobolev weight the
ratio \(\frac{B}{W(R^2)}\) is at most \(R^{-s}\), giving \eqref{nl:pers}.
\end{proof}

\Needspace{11\baselineskip}
\subsection{Local well-posedness}

For \(s>0\), the spacetime norm is uniformly small on short
intervals for functions in a fixed \(Y^s\) ball. This turns
the nonlinear bound in \eqref{nl:local} into a contraction
estimate.

\begin{lemma}\label{nl:localflow}
For \(s>0\), the integral equation
\(u(t)=S(t-a)u(a)-i\mathcal D_a F(u)(t)\) associated with
\eqref{eq:nls} is locally well-posed in the space
\[
 X^s(J)=C(J,H^s(\T))\cap Y^s(J)
\]
endowed with the \(Y^s(J)\) norm. The lifespan has a positive lower
bound on bounded subsets of \(H^s\), and the resulting solutions
conserve the \(L^2\) norm and satisfy the Sobolev estimate \eqref{nl:pers}.
\end{lemma}
\begin{proof}
The variation norm controls the uniform \(H^s\) norm and is lower
semicontinuous under pointwise convergence of Fourier coefficients,
so \(X^s(J)\) is complete. We first show that for some
\(b_s(\tau)\to0\) as \(\tau\downarrow0\),
\begin{equation}\label{nl:smalltime}
 \|v\|_{L^6(J)}\le b_s(\tau)\|v\|_{Y^s(J)}
 \quad (|J|\le\tau\le1).
\end{equation}
For dyadic \(D\ge2\), Bernstein's inequality in the spatial
variable bounds the contribution of frequencies up to \(D\) by
\(C\tau^{1/6}D^{1/3}\|v\|_{Y^s}\). Above \(D\),
\eqref{nl:transfer} with \(R=2\) bounds the operator norm by
\(\sum_{N>D}C(1+\log N)^{1/6}N^{-s}\), where \(N\) is dyadic.
This tail tends to zero as \(D\to\infty\), uniformly in \(\tau\), so we can
first choose \(D\) large and then make the low-frequency
contribution small by shortening the time interval.

For a finite Fourier sum \(v\), we apply the argument leading to
\eqref{nl:local} with \(R=2\) to the Duhamel term alone. Inserting
\eqref{nl:smalltime} gives
\[
 \|\mathcal D_a F(v)\|_{Y^s(J)}
 \lesssim_s (b_s(\tau)^4+b_s(\tau)^3)\|v\|_{Y^s(J)}^5 .
\]
Polarization over the real numbers gives the corresponding product
estimate for the symmetric five-linear map, with a constant
depending only on \(s\). Fourier truncations converge in \(X^s(J)\),
so this map extends by continuity to the whole space. Moreover,
\eqref{nl:smalltime} gives convergence of the nonlinearities in
\(L^{6/5}\), which identifies every Fourier coefficient of the
extension on the diagonal with that of the Duhamel integral.
Writing \(b=b_s(\tau)\) and telescoping the five slots, we deduce
\[
 \|\mathcal D_a(F(v)-F(w))\|_{Y^s}
 \le C_s(b^4+b^3)(\|v\|_{Y^s}+\|w\|_{Y^s})^4\|v-w\|_{Y^s}.
\]
For initial data of norm at most \(B>0\), choose \(\tau\) so that
\(C_s(b^4+b^3)(4B)^4\le1/2\). Since the free solution has norm at
most \(B\), the integral map preserves the closed ball of radius
\(2B\) and is a contraction there. We thus obtain a common lifespan
on the data ball and locally Lipschitz dependence on the initial
value. To extend uniqueness to any common interval of existence,
we apply the difference estimate on successive short subintervals,
using that restriction increases the norm by at most a fixed factor.

For mass conservation, apply \(P_{\le N}\) to both the initial
datum and the nonlinearity. The projected solution \(u^{(N)}\)
has the same contraction bound, so
\[
 \|u^{(N)}-u\|_{Y^s(J)}
 \le 2\|(1-P_{\le N})u\|_{Y^s(J)}\longrightarrow0 .
\]
Self-adjointness of the projection and
\(\operatorname{Im}\int_\T F(u^{(N)})\overline{u^{(N)}}\,dx=0\)
give mass conservation for \(u^{(N)}\), which passes to \(u\)
by uniform convergence in \(L^2_x\).

The approximation of the Duhamel integral also gives
\eqref{nl:local} for \(u\in X^s\). To apply the continuity
argument of Proposition~\ref{nl:persist}, it remains to check
continuity of the variation norm as the right endpoint varies.
For finitely many modes this follows from absolute continuity of
the Fourier coefficients in the interaction representation, and
the remaining modes are uniformly small in \(Y^s\).
\end{proof}

\subsection{Uniqueness for distributional solutions}\label{sec:automatic}

To apply uniqueness in \(X^s\) to distributional solutions in
\(C_tH^s_x\), we first recover \(L^6\) integrability from the
equation and then the variation bound. Since initially only
\(|u|^5\) is known to be locally integrable, we truncate the
sixth power by setting, for \(A>0\),
\[
 \Psi_A(z)=\min\{|z|^6,A|z|^5\}.
\]
Since this function increases with \(|z|\) and satisfies
\(\Psi_A(cz)\le c^6\Psi_A(z)\) for \(c\ge1\), we have
\(\Psi_A(\sum_{j=1}^m z_j)\le m^6\sum_{j=1}^m\Psi_A(z_j)\).
The dependence on the largest Fourier coefficient in the next
estimate will control the \(L^1\) part of the forcing uniformly
in \(A\).

\begin{lemma}\label{auto:free}
Suppose that \(N\ge2\), \(0<T=|I|\le1\) and
\(\operatorname{supp}\widehat f\subset[-N,N]\). With
\(M=\|f\|_2\) and \(b=\sup_k|\langle f,e_k\rangle|\), we have,
for every \(\eps>0\),
\begin{equation}\label{auto:moment}
 \int_{I\times\T}\Psi_A(S(t)f)\,dx\,dt
 \lesssim_\eps N^\eps\big(T M^6+A b M^4\big).
\end{equation}
\end{lemma}

\begin{proof}
By the change of variables following Theorem~\ref{linear} and the
identity \(\Psi_A((2\pi)^{-1/2}z)=(2\pi)^{-3}\Psi_{\sqrt{2\pi}A}(z)\),
it suffices to work with \(Ea\) on \(\T_1\times J\), again denoting
the time length by \(T\le1\). We write \(d=\lfloor T^{-1/2}\rfloor\),
\(b=\|a\|_\infty\), and choose a large integer \(B>2\) depending
only on \(\eps\). Starting from \([-N,N+1)\), we recursively
subdivide the frequency interval. For a half-open interval \(P\)
of length \(D\) in this construction, write
\(M_P=\|\mathbf1_P a\|_2\) and \(U=E_Pa\), discarding intervals
of zero mass.

We stop subdividing as soon as \(D<B C_0d\). Every interval
at this stage still satisfies \(D\ge1\), so the bound
\(\|U\|_\infty\lesssim\min(\sqrt D M_P,D b)\) gives
\[
 \int_{\T_1\times J}\Psi_A(U)\,dx\,dt
 \le A T M_P^2\|U\|_\infty^3
 \lesssim A T D^2 b M_P^4\lesssim_B A b M_P^4.
\]
When \(D\ge B C_0d\), we divide \(P\) into \(B\) equal half-open
intervals \(P_i\). On the set \(\mathcal B\subset\T_1\times J\) where two nonadjacent
pieces satisfy \(|E_{P_i}a|,|E_{P_j}a|\ge \frac{|U|}{2B}\), we claim that
\begin{equation}\label{auto:broad}
 \int_{\mathcal B}\Psi_A(U)\,dx\,dt\lesssim_B
 \log(2+N)\big(T M_P^6+A b M_P^4\big).
\end{equation}
To prove this estimate, normalize by setting \(V=U/M_P\),
\(a'=\frac{a\mathbf1_P}{M_P}\), \(b'=\|a'\|_\infty\) and \(A'=A/M_P\),
so that \(\Psi_A(U)=M_P^6\Psi_{A'}(V)\). The region
\(|V|\le1\) contributes at most \(T\) to the integral of
\(\Psi_{A'}(V)\), while on \(|V|>1/b'\) we can use
\(\Psi_{A'}(V)\le A'b'|V|^6\) together with \eqref{lin:forward}.

For the intermediate range, let
\(E_\alpha=\mathcal B\cap\{\alpha\le |V|<2\alpha\}\) for dyadic
\(1\le\alpha\le 1/b'\). At each point of \(E_\alpha\) there
is a nonadjacent pair for which both restricted waves, normalized
by the same \(M_P\), have modulus at least \(\frac{\alpha}{2B}\).
For each pair, we enlarge the intervals away from their gap until
both have length equal to the gap, extending the restricted
sequences by zero. Since the gap is at least \(C_0d\), we may
apply \eqref{lin:fixed} to \(\mathbf1_{P_i}a'\) and
\(\mathbf1_{P_j}a'\) with \(H=2B\). Each sequence has norm at
most one, and disjointness bounds their combined fourth-power sum by
\((b')^2\|a'\|_2^2=(b')^2\). As \(d\lesssim N\) at this stage,
summing over the pairs yields
\[
 \alpha^6 |E_\alpha|
 \lesssim_B T+\alpha^2 (b')^2\log(2+N).
\]
Multiply by \(\min(1,A'/\alpha)\) and sum over the
levels. Since \(1=\|a'\|_2\le\sqrt{2N+1}\,b'\), there are
\(O(\log(2+N))\) levels, and the second term is summable because
\(\sum_{\alpha\le1/b'} A'\alpha (b')^2\lesssim A'b'\).
Rescaling and using \(b'\le b/M_P\) now gives \eqref{auto:broad}.

At any remaining point with \(U\ne0\), all pieces of size at
least \(\frac{|U|}{2B}\) lie in a pair of adjacent intervals. The other
pieces contribute at most \(\frac{|U|}{2}\) in modulus, so
\(|U|\le2|E_{P'}a|\) for the union \(P'\) of that pair. We thus
repeat the argument on all such unions at a cost of \(2^6\) in the
truncated moment. Each union has length \(2D/B\), and each frequency
belongs to at most two unions, giving
\(\sum_{P'} M_{P'}^p\le2M_P^p\) for \(p=4,6\). Consequently the
total contribution at generation \(j\) from stopped intervals and
the sets \(\mathcal B\) is bounded by \(128^j\) times the right-hand
side of \eqref{auto:broad} for the original interval. The depth is
at most \(1+\frac{\log(2N+1)}{\log\bigl(\frac{B}{2}\bigr)}\), so choosing \(B\) with
\(\frac{\log128}{\log\bigl(\frac{B}{2}\bigr)}<\eps/2\) leaves enough room in \(N^\eps\)
to absorb the logarithmic factor.
\end{proof}

Applied to the Duhamel formula, Lemma~\ref{auto:free} gives a
shell estimate linear in the full truncated moment. The decay
of its coefficient at high frequencies will allow us to sum
and absorb these terms before removing the truncation.

\begin{proposition}\label{auto:uniq}
Let \(s>0\) and let \(J\) be a compact interval of positive length.
Suppose \(u\in C(J,H^s(\T))\) solves \eqref{eq:nls} in distributions
in the interior of \(J\), with \(|u|^5\) locally integrable there.
Then \(u\in L^6(J\times\T)\) and \(u\in X^s(J)\).
In particular, two such solutions agreeing at any one time coincide.
\end{proposition}

\begin{proof}
\firstproofstep{1}{The truncated shell estimate}
Fix a compact subinterval \(I\) of the interior of \(J\) with
\(|I|\le1\). The quantity \(Z_A=\int_{I\times\T}\Psi_A(u)\,dx\,dt\)
is finite because \(\Psi_A(u)\le A|u|^5\). Splitting the
nonlinearity as \(F(u)=H+G\), where
\(H=\mathbf1_{\{|u|\le A\}}F(u)\), we have
\begin{equation}\label{auto:split}
 \|H\|_{L^{\frac{6}{5}}(I)}^{\frac{6}{5}}+A\|G\|_{L^1(I)}=Z_A .
\end{equation}
For dyadic \(N\ge2\), let \(P\) project onto \(N/2<|k|\le N\)
and write \(u_N=Pu\), \(\ell_N=(1+\log(2+N))^{1/6}\). The
choice \(M=C_s(1+\|u\|_{C(J,H^s)})N^{-s}\) ensures that
\(\sup_t\|u_N(t)\|_2\le M\). We will show that for every \(\eps>0\),
\begin{equation}\label{auto:shell}
 \int_{I\times\T}\Psi_A(u_N)\,dx\,dt
 \lesssim_\eps N^\eps
 \left[M^6+(M^{\frac{24}{5}}+M^4) Z_A\right] .
\end{equation}

To control the contribution of \(H\) at the scale \(M\), divide
\(I\) into successive intervals \(I_l=[a_l,b_l]\) with
\(\|H\|_{L^{6/5}(I_l)}\le M/\ell_N\), taking equality except
possibly on the last one. By \eqref{auto:split} their number is
at most \(1+(\ell_N/M)^{6/5}Z_A\). To justify the Duhamel formula
on these intervals, we test the distributional equation against
a spatial Fourier mode and obtain
\[
 \frac{d}{dt}\big(e^{itk^2}\langle u(t),e_k\rangle\big)
 =-i e^{itk^2}\langle F(u(t)),e_k\rangle\quad\text{in }\mathcal D'(I^\circ).
\]
The right-hand side belongs to \(L^1(I)\), so the continuous
coefficient on the left is absolutely continuous. Consequently
on \(I_l\) we may write
\[
 v_l(t)=S(t-a_l)u_N(a_l)-iP\mathcal D_{a_l}H(t),\quad
 w_l=u_N-v_l=-iP\mathcal D_{a_l}G .
\]
By \eqref{nl:transfer} and \eqref{nl:dual} with \(R=2\),
\[
 \|v_l\|_{Y^0(I_l)}\lesssim M+\ell_N\|H\|_{L^{\frac{6}{5}}(I_l)}
 \lesssim M,\quad
 \|v_l\|_{L^6(I_l)}\lesssim\ell_N M .
\]
It follows that \(\int_{I_l\times\T}\Psi_A(v_l)\,dx\,dt\lesssim\ell_N^6 M^6\).
For the remaining term \(g(t)=S(-t)w_l(t)\), the bounds for
\(u_N\) and \(v_l\) give \(\sup_{I_l}\|g(t)\|_2\lesssim M\),
while the integral formula gives \(g(a_l)=0\) and, for
\(a_l\le r\le t\le b_l\),
\[
 \sup_k|\langle g(t)-g(r),e_k\rangle|
 \le q_l(t)-q_l(r),\quad
 q_l(t)=\int_{a_l}^t\|G(\tau)\|_{L^1_x}\,d\tau .
\]

For \(j\ge0\) put \(\delta_j=2^{-j}M\) and sample \(g\) at
\(a_l\) and at the first times when \(q_l\) reaches successive
positive multiples of \(\delta_j\). Holding each sample until
the next one gives a step function \(g_j\) for which every
coefficient of \(g-g_j\) is bounded by \(\delta_j\). With
\(g_{-1}=0\), the nested partitions make \(g_j-g_{j-1}\)
constant on each interval of the finer partition. Its \(L^2\)
norm is at most \(CM\), and its coefficients are bounded by
\(C\delta_j\), using the \(L^2\) bound itself when \(j=0\).
Because \(g(a_l)=0\), the first interval contributes zero, so
there are at most \(\frac{q_l(b_l)}{\delta_j}\) nonzero pieces. This
count cancels the factor \(\delta_j\) in the second term of
Lemma~\ref{auto:free}, while the lengths in the first term sum
to at most \(|I_l|\). We conclude that
\[
 \int_{I_l\times\T}\Psi_A\bigl([S(t)(g_j(t)-g_{j-1}(t))](x)\bigr)\,dx\,dt
 \lesssim_\eps N^{\frac{\eps}{2}}
       \big(|I_l| M^6+A M^4 q_l(b_l)\big).
\]
We stop at \(j_*=\lceil 2\log_2 N\rceil\), since the remaining wave
\(S(t)(g-g_{j_*})\) has at most \(2N+1\) modes and is therefore
bounded pointwise by \(CN\delta_{j_*}\le \frac{CM}{N}\). Its contribution
to the truncated integral is at most \(C|I_l| M^6 N^{-6}\).
Combining the \(O(\log(2+N))\) terms in \(w_l\) costs a fixed
power of the logarithm, which we absorb into the remaining
\(N^{\eps/2}\). For \(v_l\), the bound on the number of intervals
gives a total contribution of at most
\(C(\ell_N^6 M^6+\ell_N^{36/5}M^{24/5}Z_A)\).
Combining these bounds with \(\sum_l |I_l|\le1\) and
\(\sum_l A q_l(b_l)=A\|G\|_{L^1(I)}\le Z_A\) proves
\eqref{auto:shell}.

\proofstep{2}{Removal of the truncation}
To sum \eqref{auto:shell} uniformly in \(A\), take
\(\omega_N=c_s N^{-s/4}\)
for dyadic \(N\ge1\), with \(c_s\) chosen so that
\(\sum_N\omega_N=1\), and include the block \(u_1=P_{\le1}u\).
Since \(\sum_N\|u_N\|_{L^2(I)}<\infty\), the expansion of \(u\)
converges absolutely almost everywhere. We may therefore use
\(|u|\le\sup_N \frac{|u_N|}{\omega_N}\) and the growth bound for \(\Psi_A\)
to obtain
\[
 Z_A\le \sum_N\omega_N^{-6}\int_{I\times\T}\Psi_A(u_N)\,dx\,dt.
\]
Applying \eqref{auto:shell} with \(\eps=s\) for \(N\ge N_0\),
we use \(\omega_N^{-6}N^s=c_s^{-6}N^{5s/2}\) and the three
powers of \(M\) to deduce
\[
 Z_A\le C_{s,u,N_0}
 + C_{s,u}\sum_{N\ge N_0}
 \big[N^{-\frac{7s}{2}}+(N^{-\frac{23s}{10}}+N^{-\frac{3s}{2}}) Z_A\big].
\]
For the finitely many lower modes, Bernstein's inequality and
\(\Psi_A(z)\le |z|^6\) give the first constant. Both constants
depend on \(u\) only through its \(C(J,H^s)\) norm and are
independent of \(I\) and \(A\). Since \(s>0\), we can choose
\(N_0\) so that the coefficient of \(Z_A\) in the dyadic tail
is at most \(1/2\). The finiteness of \(Z_A\) for each fixed
\(A\) allows us to absorb this term before passing to the limit.
Monotone convergence as \(A\to\infty\) gives a bound uniform in
\(I\), and exhaustion of the interior together with a finite
subdivision yields \(u\in L^6(J)\). In particular, \(F(u)\) is
integrable on the whole interval, so the coefficientwise integral
equation extends by continuity to both endpoints.

\proofstep{3}{Recovery of \(\headingmath{X^s}\) and uniqueness}
The spacetime bound gives \(F(u)\in L^{6/5}(J)\), so we
can repeat the partition argument of Step~1 on any \(I\subset J\)
of length at most one with \(H=F(u)\) and \(G=0\). Then \(u_N=v_l\)
on \(I_l\), and summing the sixth powers of the estimates for
\(v_l\) yields
\[
 \|u_N\|_{L^6(I)}^6
 \lesssim \ell_N^6 M^6+
          \ell_N^{\frac{36}{5}}M^{\frac{24}{5}}\|u\|_{L^6(I)}^6 .
\]
In particular, \(\|u_N\|_{L^6(I)}\lesssim_{s,u}
\ell_N^{6/5}N^{-4s/5}\). To exploit this decay in the integral
equation, observe that \(P F(P_{\le N/16}u)=0\) for \(N\ge16\)
by Fourier support. Subtracting this term ensures that at least
one factor carries a frequency above \(N/16\). Consequently
\eqref{nl:dual}, \eqref{nl:transfer} and H\"older's inequality give
\[
 \|u_N\|_{Y^0(I)}
 \lesssim M+\ell_N\|u\|_{L^6(I)}^4
             \sum_{D>\frac{N}{16}}\|u_D\|_{L^6(I)}
 \lesssim_{s,u} N^{-s}+\ell_N^{\frac{11}{5}}N^{-\frac{4s}{5}}.
\]
Here \(D\) is dyadic, and we used the boundedness of interval
projections on \(L^6_x\). The low modes have finite variation
by absolute continuity of their interaction coefficients.
For the high modes, squaring the estimate and multiplying by
\(N^s\) gives a bound of
\(C_{s,u}(N^{-s}+\ell_N^{22/5}N^{-3s/5})\), which is summable
over dyadic \(N\) for every \(s>0\)
and hence gives \(u\in X^{s/2}(I)\).

This intermediate regularity suffices to identify \(u\) with the
local solution. Indeed, with \(a=\min I\), Lemma~\ref{nl:localflow}
and its proof at regularity \(s/2\) place
\(S(t-a)u(a)-i\mathcal D_a F(u)\) in \(X^{s/2}(I)\).
Its Fourier coefficients agree with those of \(u\) by Step~2,
so \(u\) is a mild solution there.

At any interior time \(t_0\), construct the \(X^s\) solution
with datum \(u(t_0)\) in both time directions, using the symmetry
\(u(t,x)\mapsto\overline{u(-t,x)}\). Reversing time preserves
the variation seminorm and exchanges the endpoint values, both
controlled by the full norm. We can take the same lifespan
\([t_0-\tau,t_0+\tau]\) with \(0<\tau\le1/2\) depending only
on \(s\) and \(\|u\|_{C(J,H^s)}\), independently of the distance
from \(t_0\) to either endpoint. On compact subintervals of
\([t_0-\tau,t_0+\tau]\cap J^\circ\) containing
\(t_0\), uniqueness in \(X^{s/2}\) identifies the two
solutions, and continuity in \(H^s\) extends the identity to
any endpoint of \(J\) reached by the local solution. Finitely
many such intervals cover \(J\), so joining the variation
bounds as in Proposition~\ref{nl:persist} gives \(u\in X^s(J)\).
Uniqueness now follows in both time directions from
Lemma~\ref{nl:localflow}.
\end{proof}

\Needspace{10\baselineskip}

\section{Euclidean profiles and global well-posedness}\label{sec:nlprofiles}

We now prove the spacetime bound needed in
Proposition~\ref{nl:persist}. Failure of the bound on intervals
of length \(\frac{c}{\log R}\) for every \(c>0\) would allow
us to apply \eqref{lin:inverse} to a sequence of projected data.
The main task is to compare each resulting profile on the line
with its periodic evolution throughout the shrinking interval,
which may be unbounded in rescaled time.

\subsection{Comparison of the free evolutions}

For profile decompositions of the mass-critical equation on
the line we refer to \cite{CK}. To compare the Euclidean and
periodic evolutions, suppose throughout that \(R_n\to\infty\),
\(J_n=[0,T_n]\), \(T_n>0\) and
\begin{equation}\label{nl:time}
 T_n\log R_n\longrightarrow0 .
\end{equation}
Write \(P_n=P_{\le R_n^2}\) and let \(S_\R\) denote the free
Schr\"odinger group on \(\R\). Since Theorem~\ref{linear}
depends only on the number of modes, we may allow packets
with arbitrarily large carrier frequencies.

A frame consists of integers \(\lambda_n\to\infty\), \(\xi_n\in\Z\)
and points \((t_n,x_n)\in J_n\times\T\) with
\(\lambda_n=O(R_n^d)\) for some fixed \(d>0\).
To each frame we associate the centered projection
\begin{equation}\label{nl:centered}
 \Pi_n=P_{\{k\in\Z:\,|k-\xi_n|\le\lambda_n^2\}} .
\end{equation}
When \(\lambda_n+|\xi_n|=O(R_n)\), we may also use the common
projection \(\Pi_n=P_n\). Both choices retain every fixed multiple
of the packet width around \(\xi_n\) for large \(n\), and the
logarithm of the number of modes is \(O(\log R_n)\).

Suppressing the index \(n\) on the scale and frequency, take
the representative of \(z=x-x_n-2\xi(t-t_n)\) in \([-\pi,\pi)\)
and define
\[
 G_n(t)\phi(x)=\sqrt{\lambda}
 e^{i\xi(x-x_n)-i(t-t_n)\xi^2}\phi(\lambda z),\quad
 A_n\phi=S(-t_n)\Pi_nG_n(t_n)\phi .
\]
Thus \(G_n(t)\) follows the moving center, and \(A_n\) transports
the projected packet at \(t_n\) back to time zero.
With \(\sigma=\lambda^2(t-t_n)\) the corresponding embeddings
of a solution and its forcing are
\[
 E_n U(t)=G_n(t)U(\sigma),\quad E'_n H(t)=\lambda^2G_n(t)H(\sigma).
\]
A change of variables shows that \(E_n\) and \(E'_n\) are
contractions from Euclidean spacetime to \(J_n\times\T\) in
\(L^6\) and \(L^{6/5}\), respectively, and that \(G_n(t)\) and
\(A_n\) are contractions in \(L^2\). More precisely, the adjoint
of \(G_n(t)\) reverses the change of variables and removes the
phase before extending by zero outside
\(\mathcal I_n=[-\pi\lambda_n,\pi\lambda_n)\). Thus
\[
 G_n(t)G_n(t)^*=\mathrm{Id}_{L^2(\T)},\quad
 G_n(t)^*G_n(t)\phi=\mathbf 1_{\mathcal I_n}\phi .
\]

\begin{lemma}\label{nl:extinction}
For any frame with either allowed projection, \(A_n^*A_n\phi\to\phi\) in \(L^2(\R)\) for every
\(\phi\in L^2(\R)\). Moreover,
\begin{equation}\label{nl:comparelinear}
 \|S(t)A_n\phi-E_n[S_{\R}(\sigma)\phi]\|_{L^6(J_n)}\longrightarrow0.
\end{equation}
For \(|\sigma|\le B\) with \(B\) fixed, the convergence also holds
uniformly in \(L^2_x\).
\end{lemma}
\begin{proof}
We begin with a profile \(\phi\) whose unitary Fourier transform
on \(\R\) is smooth and compactly supported. To compute the
periodic evolution explicitly, we replace
\(\sqrt{\lambda}\phi(\lambda z)\) in \(G_n\) by its periodization
\(\sum_{m\in\Z}\sqrt{\lambda}\phi(\lambda(z+2\pi m))\).
At time \(t_n\), rapid decay makes the error \(o(1)\) in \(L^2\),
and the Fourier coefficients of the resulting data are
\[
 \lambda^{-\frac{1}{2}}e^{-ikx_n}\widehat\phi\bigl(\tfrac{k-\xi}{\lambda}\bigr).
\]
These coefficients are supported in
\(|k-\xi|\le C_\phi\lambda\), so either allowed projection retains
them for large \(n\). This proves asymptotic isometry and hence
\(A_n^*A_n\phi\to\phi\) by \(0\le A_n^*A_n\le1\). If
\(\lambda_n+|\xi_n|=O(R_n)\), the same formula gives
\begin{equation}\label{nl:tight}
 \lim_{C\to\infty}\limsup_n\|P_{>CR_n}A_n\phi\|_2=0 .
\end{equation}
Contractivity extends these statements to all \(\phi\in L^2(\R)\).

By \eqref{nl:time}, \(T_n\log(2+\operatorname{rank}\Pi_n)\to0\).
The projected initial error therefore evolves to an \(o(1)\)
term in \(L^6(J_n)\) by Theorem~\ref{linear} and in
\(L^\infty_tL^2_x\) by unitarity. The free evolution of the
periodized data is obtained by replacing \(\phi\) with
\(S_\R(\sigma)\phi\) in the periodization and using the phase
and translation in \(G_n(t)\). For bounded \(\sigma\) the
Euclidean solutions are uniformly bounded in Schwartz space,
so the terms with \(m\ne0\) sum to \(o(1)\) in both norms.

For \(|\sigma|>B\), the Euclidean \(L^6\) norm tends to zero as
\(B\to\infty\). To obtain the corresponding estimate on the
circle, we first let \(n\to\infty\) and then \(B\to\infty\).
After removing the modulation by Galilean invariance, we can
apply Lemma~\ref{lin:profile-decay} with \(N=\lambda_n\) and
weight \(\widehat\phi\) on either side of \(t_n\) in the time
variable \(-\frac{t-t_n}{2\pi}\). Indeed, if the iterated upper limit
were positive, there would exist \(B_\ell\to\infty\) and
\(n_\ell\to\infty\) such that the norm on one of those intervals
stays bounded away from zero. In the new variable the length is
at most \(\frac{T_{n_\ell}}{2\pi}\), both endpoints tend to zero, and
\(\lambda_{n_\ell}^2\) times the distance to zero is at least
\(\frac{B_\ell}{2\pi}\). Since \(T_n\log(2+\lambda_n)\to0\), this
contradicts \eqref{lin:extinct}. Uniform linear bounds on the line
and the circle extend the comparison to \(L^2\) data by density.
\end{proof}

We distinguish concentrations by comparing their scales,
frequencies and centers in one frame. Suppressing \(n\), we
call frames \(i,j\) separated if
\begin{equation}\label{nl:separate}
 \frac{\lambda_i}{\lambda_j}+\frac{\lambda_j}{\lambda_i}
 +\frac{|\xi_i-\xi_j|}{\lambda_i}+\lambda_i^2|t_i-t_j|
 +\lambda_i\,\operatorname{dist}_{\T}
 (x_i-x_j-2\xi_j(t_i-t_j),0)\longrightarrow\infty.
\end{equation}
For separated frames, \(A_{in}^*A_{jn}\to0\) in the weak
operator topology. To prove this, it suffices by density to test
against functions with smooth, compactly supported Fourier
transforms. When the ratio of the smaller scale to the larger
one tends to zero, the formula for the Fourier coefficients
bounds the pairing, up to \(o(1)\), by a constant times
\(\sqrt{\frac{\min(\lambda_i,\lambda_j)}{\max(\lambda_i,\lambda_j)}}\).
At comparable scales, separation in frequency gives disjoint
Fourier supports up to an \(o(1)\) error.

Suppose next that the scales are comparable and
\(\lambda_i^2|t_i-t_j|\to\infty\). We evaluate the pairing at
\(t_i\), applying \eqref{lin:weyl} to the periodized solution
for frame \(j\) and using the \(O(\lambda_i^{-1/2})\) bound on
the spatial \(L^1\) norm of the packet for frame \(i\). With
\(\tau=-\frac{t_i-t_j}{2\pi}\) and a Dirichlet approximant \(a/q\)
at scale \(\lambda_j\), the absolute value of the pairing is
bounded, up to \(o(1)\), by a constant times
\[
 \sqrt{\frac{\lambda_j}{\lambda_i}}
 \Bigl(q\bigl(1+\lambda_j^2\bigl|\tau-\tfrac{a}{q}\bigr|\bigr)\Bigr)^{-\frac{1}{2}}.
\]
For comparable scales this expression tends to zero whenever
\(q\to\infty\). If \(q\) stays bounded along a subsequence, then
\(a=0\) eventually because \(\tau\to0\), and the decay follows
from \(\lambda_j^2|\tau|\to\infty\). When the rescaled frequency
and time differences stay bounded, spatial separation gives the
same conclusion by the uniform \(L^2\) comparison for bounded
rescaled times. Every subsequence has a further subsequence
covered by one of these arguments, proving weak convergence.

Conversely, if the expression in \eqref{nl:separate} stays
bounded, then after passage to a subsequence there is a
unitary operator \(U\) on \(L^2(\R)\) such that for every
\(\phi\in L^2(\R)\),
\begin{equation}\label{nl:equiv}
 \|A_{jn}\phi-A_{in}U\phi\|_2\longrightarrow0 .
\end{equation}
To see this, we evolve both data freely to \(t_i\) and use the
bounded-time comparison for frame \(j\). Passing to the coordinates
\(y=\lambda_i(x-x_i)\) and removing the phase of frame \(i\), we
find that the evolution associated with frame \(j\) agrees on
compact \(y\)-sets, up to an error tending to zero in \(L^2\), with
\[
 c_n\,\sqrt{r_n}e^{ib_n y}
 (S_\R(d_n)\phi)(r_n y+h_n),
\]
where \(|c_n|=1\), \(r_n=\lambda_j/\lambda_i\),
\(b_n=\frac{\xi_j-\xi_i}{\lambda_i}\), \(d_n=\lambda_j^2(t_i-t_j)\),
and \(h_n=\lambda_j(x_i-x_j-2\xi_j(t_i-t_j))\), with the spatial
difference represented in \([-\pi,\pi)\). After extraction these
bounded parameters converge, with \(\lim r_n>0\). Their limits
define the unitary \(U\). In frame \(i\) the norms converge to
\(\|\phi\|_2=\|U\phi\|_2\) by asymptotic isometry, so local
\(L^2\) convergence implies strong convergence and \eqref{nl:equiv}.

The change of coordinates also compares spacetime profiles. For \(1<p<\infty\) write
\(E_n^{(p)}U=\lambda^{3/p-1/2}E_nU\), so that
\(E_n^{(6)}=E_n\) and \(E_n^{(6/5)}=E'_n\).
For frames with bounded relative parameters, pass to the
subsequence in \eqref{nl:equiv}. For each \(U\in L^p(\R^2)\)
there is then a fixed \(V\in L^p(\R^2)\) such that
\begin{equation}\label{nl:eqspace}
 \|E_{jn}^{(p)}U-E_{in}^{(p)}V\|_{L^p(J_n)}\longrightarrow0.
\end{equation}
Indeed, in the coordinates of the first frame the second profile
is given on compact sets by
\[
 c_n r_n^{\frac{3}{p}}e^{i(b_n y-b_n^2\sigma)}
 U(r_n^2\sigma+d_n,r_n(y-2b_n\sigma)+h_n).
\]
For compactly supported smooth \(U\) the transformed supports stay
in a fixed compact set in these coordinates, before restricting
time to \(J_n\). The parameters converge along the chosen
subsequence, giving \eqref{nl:eqspace} first for these functions
and then by density.

We record the spacetime orthogonality of separated frames in a
form that applies to both the solution and its dual tests. For
\(1<p<\infty\), \(0<q<p\) and \(U,V\in L^p(\R^2)\),
\begin{equation}\label{nl:mixed}
 \int_{J_n\times\T}|E_{in}^{(p)}U|^q |E_{jn}^{(p)}V|^{p-q}\,dx\,dt
 \longrightarrow0 .
\end{equation}
By density and H\"older's inequality it suffices to consider bounded,
compactly supported functions. The \(i\)-th packet has amplitude
\(O(\lambda_i^{3/p})\), time support of length \(O(\lambda_i^{-2})\)
and spatial support within \(O(\lambda_i^{-1})\) of its moving center.
If \(\lambda_i/\lambda_j\to0\), the volume of the \(j\)-th support
bounds the integral by \(O\bigl((\lambda_i/\lambda_j)^{3q/p}\bigr)\).
When \(\lambda_j/\lambda_i\to0\) we interchange \(i,j\)
and replace \(q\) by \(p-q\).

At comparable scales \(\lambda_i\asymp\lambda_j\asymp\lambda\),
separation in rescaled time makes the supports disjoint. If
\(v=|\xi_i-\xi_j|\) satisfies \(v/\lambda\to\infty\), the relative
speed \(2v\) permits at most \(O(1+v/\lambda^2)\) passages in
the common time interval, each of duration \(O\bigl(\frac{1}{\lambda v}\bigr)\).
Multiplication by the spatial width and the amplitude factors gives
\(O(\lambda/v+1/\lambda)\) in \eqref{nl:mixed}. If the rescaled
frequency and time differences stay bounded, spatial separation
makes the supports disjoint. This proves \eqref{nl:mixed} by
subsequence extraction.

For a finite family of separated frames we apply
\[
 \big||z+w|^p-|z|^p-|w|^p\big|
 \lesssim_p |z|^{p-1}|w|+|z||w|^{p-1}
\]
successively. By \eqref{nl:mixed} with \(q=1,p-1\) this gives
\begin{equation}\label{nl:additive}
 \left\|\sum_j E_{jn}^{(p)}U_j\right\|_{L^p(J_n)}^p
      =\sum_j\|E_{jn}^{(p)}U_j\|_{L^p(J_n)}^p+o_n(1).
\end{equation}
This identity holds for finite-dimensional vector-valued functions
with Euclidean norm. In particular \eqref{nl:mixed} at \(p=6\),
\(q=3\) gives the estimate needed for the quintic interaction,
\begin{equation}\label{nl:product}
 \|(E_{in}U)(E_{jn}V)\|_{L^3(J_n)}\longrightarrow0
                   \quad(U,V\in L^6(\R^2)).
\end{equation}

\Needspace{10\baselineskip}
\subsection{Extraction of Euclidean profiles}

We use \eqref{lin:inverse} to find a new profile whenever the free
evolution of the remainder has a nonvanishing spacetime norm.
By \eqref{nl:equiv}, a previously extracted profile cannot reappear
in a frame with bounded relative parameters.

\begin{proposition}\label{nl:decomp}
Let \(J_n=[0,T_n]\), \(R_n\to\infty\) and \(T_n\log R_n\to0\).
Suppose \((f_n)\) is bounded in \(L^2(\T)\) with
\(\#\operatorname{supp}\widehat f_n=O(R_n^d)\) for some fixed
\(d>0\). After passage to a subsequence there are pairwise
separated frames with projections \eqref{nl:centered} and
profiles \(\phi_j\in L^2(\R)\) such that
\[
 f_n=\sum_{j=1}^m A_{jn}\phi_j+r_n^m,\quad
 \|f_n\|_2^2=\sum_{j=1}^m\|\phi_j\|_2^2+\|r_n^m\|_2^2+o_n(1)
\]
for every fixed \(m\), and
\begin{equation}\label{nl:remainder}
 \lim_{m\to\infty}\limsup_n\|S(t)r_n^m\|_{L^6(J_n)}=0 .
\end{equation}
If the family is finite or empty we retain the last remainder.
If in addition \(P_nf_n=f_n\) and \eqref{nl:tight} holds with
\(f_n\) in place of \(A_n\phi\), the decomposition can be taken
with \(\lambda_{jn}+|\xi_{jn}|=O_j(R_n)\) and the common
projection \(\Pi_{jn}=P_n\) for every \(j\).
\end{proposition}

\begin{proof}
\firstproofstep{1}{Extraction of a single profile}
Suppose \(\|S(t)f_n\|_{L^6(J_n)}\ge\eta>0\). To iterate the
extraction, we need a frame in which \(A_n^*f_n\rightharpoonup\phi\)
along a subsequence, with a positive lower bound for \(\|\phi\|_2\)
depending only on \(\eta\) and the uniform \(L^2\) bound. To ensure that the
packet detected by \eqref{lin:inverse} has width tending to
infinity, we first remove the largest Fourier coefficients.

Let \(a_k^*\) be the decreasing rearrangement of
\(|\widehat f_n(k)|\), extended by zero. Choose \(K_n\to\infty\)
such that
\[
 \sqrt{K_n}T_n^{\frac{1}{6}}\to0,\quad \sqrt{K_n}a_{K_n+1}^*\to0 .
\]
For example, we may minimize \(K(a_{K+1}^*)^2\) over the integers
from \(\lceil T_n^{-1/12}\rceil\) to \(\lfloor T_n^{-1/6}\rfloor\).
The product of the minimum and the sum of \(1/K\) over this range
is bounded by \(\|f_n\|_2^2\), so the minimum is
\(O\bigl(\frac{1}{\log(T_n^{-1})}\bigr)\). Removing the first \(K_n\) coefficients
has negligible effect on the spacetime norm, since the removed
wave has spatial supremum norm at most \(C\sqrt{K_n}\|f_n\|_2\)
and hence \(L^6(J_n)\) norm \(O(\sqrt{K_n}T_n^{1/6})=o(1)\).

By \eqref{nl:time} and the polynomial support bound,
Remark~\ref{intro:formulations} applies to the remaining wave
after normalization. It gives a time \(t_n\in J_n\), a point
\(x_n\in\T\) and an interval \(I_n\) of \(\lambda_n\) integers.
The corresponding unit packet at time \(t_n\) is
\[
 p_n(x)=(2\pi\lambda_n)^{-\frac12}
                  \sum_{k\in I_n}e^{ik(x-x_n)} .
\]
By \eqref{lin:forward}, the \(L^2\) norm of the remaining datum
is bounded away from zero. Hence \eqref{intro:inverse} gives
a positive lower bound on the modulus of the pairing of the
remaining wave with \(p_n\) depending only on \(\eta\) and
the uniform norm bound. Each retained coefficient is
at most \(a_{K_n+1}^*\) in modulus, so the pairing is at most
\(\sqrt{\lambda_n}\,a_{K_n+1}^*\). Hence
\[
 \frac{K_n}{\lambda_n}\lesssim K_n(a_{K_n+1}^*)^2\longrightarrow0 .
\]
This forces \(\lambda_n\to\infty\) and also allows us to restore
the removed coefficients, since Cauchy--Schwarz bounds the change
in the pairing by \(\|f_n\|_2\sqrt{\frac{K_n}{\lambda_n}}=o(1)\).

Set \(\xi_n=\min I_n\) and \(m_n=\#\operatorname{supp}\widehat f_n\).
Cauchy--Schwarz bounds the restored pairing by
\(\|f_n\|_2\sqrt{\frac{m_n}{\lambda_n}}\). Thus
\(\lambda_n=O(m_n)=O(R_n^d)\) with no restriction on \(\xi_n\).
Under the additional tightness hypothesis we can make the
contribution from outside \([-CR_n,CR_n]\) arbitrarily small.
The contribution from inside is \(O\Bigl(\sqrt{\frac{CR_n}{\lambda_n}}\Bigr)\)
and vanishes if the intervals are disjoint. The pairing therefore
forces \(\lambda_n=O(R_n)\) and intersection with
\([-CR_n,CR_n]\), giving the stronger bound on the frame.

For large \(n\), either projection contains \(I_n\) in its
frequency range, so \(\Pi_np_n=p_n\). Removing the carrier
\(\xi_n\) gives \(G_n(t_n)^*p_n\) explicitly as
\[
 \mathbf 1_{[-\pi\lambda_n,\pi\lambda_n)}(y)
 (2\pi)^{-\frac{1}{2}}\lambda_n^{-1}
 \sum_{k=0}^{\lambda_n-1}e^{\frac{iky}{\lambda_n}}.
\]
The Riemann sums converge locally uniformly to the inverse
Fourier transform of \(\mathbf1_{[0,1]}\). Since the rescaled
packets and their limit all have \(L^2\) norm one, convergence
is strong in \(L^2(\R)\).
Since \(G_n(t_n)G_n(t_n)^*p_n=p_n\),
\[
 \langle A_n^*f_n,G_n(t_n)^*p_n\rangle_{\R}
 =\langle S(t_n)f_n,p_n\rangle_{\T}.
\]
Passing to a weakly convergent subsequence of \(A_n^*f_n\), we
use strong convergence of the unit test packets to transfer the
lower bound on the pairing to the norm of the weak limit.

\proofstep{2}{Iteration and control of the remainder}
Starting with \(r_n^0=f_n\), we pass to a subsequence along which
the spacetime norm of the free evolution tends to its upper limit.
If this limit is zero, the decomposition is complete. Otherwise
we apply Step~1 and subtract \(A_{1n}\phi_1\).
Weak convergence and the asymptotic isometry give the asserted splitting
of the squared norm and imply that \(A_{1n}^*r_n^1\) converges
weakly to zero. The support of the subtracted profile contains
at most \(2\lambda_{1n}^2+1\) modes for the centered projection.
Thus the remainder still has polynomially many modes. The degree
may increase after each extraction, but \eqref{nl:time} suffices
at every fixed step. With the common projection, subtraction
preserves both its range and tightness by \eqref{nl:tight}.

For each fixed \(m\), the mass decomposition gives
\(\limsup_n\|r_n^m\|_2\le\sup_n\|f_n\|_2\). Thus, discarding finitely
many terms at each step, we may repeat the argument with the same
norm bound \(1+\sup_n\|f_n\|_2\). By \eqref{nl:equiv}, each new frame
is separated from all the preceding ones, since the remainder
converges weakly to zero in each of those frames. The weak
orthogonality proved above ensures that this property is preserved
after subtraction of the new profile.

To control the remainder, at each stage we take a subsequence realizing
the upper limit \(b_m\) of the free spacetime norm of \(r_n^m\).
If \(b_m>0\), we apply Step~1 with the largest dyadic threshold
not exceeding \(b_m/2\), taking a diagonal subsequence to
preserve all fixed-stage limits. If \(b_m\ge\eta>0\) infinitely often,
the thresholds at those stages lie in a finite set, since
\eqref{lin:forward} and \eqref{nl:time} bound \(b_m\)
independently of \(m\). Infinitely many profiles would then
have a common positive lower bound on their norms, contradicting
the mass identity. This proves \eqref{nl:remainder}.
\end{proof}

\subsection{Transfer of the Euclidean spacetime bound}

For the rest of the argument we use the common projection
\(P_n\). In the coordinates of each frame, the initial time
\(a_n=-\lambda_n^2t_n\) converges after extraction to
\(a\in[-\infty,0]\). For \(H\in L^{6/5}(\R^2)\) set
\[
 D_a H(\sigma)=\int_a^\sigma S_\R(\sigma-\rho)H(\rho)\,d\rho .
\]
When \(a\) is finite, we interpret the integral as an oriented
integral. We will use the Euclidean Strichartz estimates \cite{KT}
\[
 \|S_\R(\cdot)\phi\|_{L^6(\R^2)}\lesssim\|\phi\|_2,\quad
 \|D_a H\|_{L^6(\R^2)}+\|D_a H\|_{L^\infty_\sigma L^2_x}
 \lesssim\|H\|_{L^{\frac{6}{5}}(\R^2)} ,
\]
where time reversal gives the second estimate on either side of
\(a\). With these conventions, our comparison takes the form
\begin{equation}\label{nl:duh}
 \|P_n\mathcal D_0 E'_n H-E_n D_a H\|_{L^6(J_n)}
 \longrightarrow0 .
\end{equation}
Both operators are uniformly bounded by \eqref{nl:ret} and
the Euclidean estimates. For finite \(a\) we may discard the
part of \(H\) before \(a\). It contributes nothing if \(a_n\ge a\).
If \(a_n<a\), both contributions, including the oriented
integral for \(\sigma<a\), are bounded by
\(C\|\mathbf1_{[a_n,a]}H\|_{L^{6/5}}=o(1)\) since
\(\sigma\ge a_n\). By density it suffices to treat smooth \(H\)
compactly supported strictly after \(a\).

For fixed \(\rho\) in the time support of \(H\), the corresponding
periodic time \(r=t_n+\rho/\lambda^2\) is positive for all large
\(n\). When \(r>T_n\), both integrands vanish because
\(\sigma=\lambda^2(t-t_n)<\rho\) on \(J_n\) and \(\rho>a\).
For the remaining indices, the change of variables in the first
integral gives the integrand
\[
 \mathbf 1_{t\ge r} S(t-r)P_nG_n(r)H(\rho)
\]
with respect to \(\rho\). To compare it with the Euclidean
integrand, let \(\widetilde G_n\) denote the embedding for the
frame based at \(r\) and \(x_n+2\xi(r-t_n)\). The moving centers
coincide, and \(\widetilde G_n(t)=e^{-i\xi^2(r-t_n)}G_n(t)\)
both at \(r\) and at \(t\), so the constant phases cancel.
Applying Lemma~\ref{nl:extinction} to this frame along the
subsequence with \(r\le T_n\), we find that the preceding
integrand differs from
\[
 \mathbf 1_{t\ge r} G_n(t)S_\R(\sigma-\rho)H(\rho)
\]
by \(o(1)\) in \(L^6(J_n)\). Since the norm of the difference is
bounded by \(C\|H(\rho)\|_2\), Minkowski's inequality and the
dominated convergence theorem give \eqref{nl:duh}.

\Needspace{11\baselineskip}

We combine the single-profile comparison \eqref{nl:duh} with
the separation estimate \eqref{nl:product} for mixed terms and
the high-frequency bound \eqref{nl:pers} to obtain the following
uniform estimate.

\begin{proposition}\label{nl:bound}
Let \(s>0\) and \(0<M<\infty\), with \(M<\|Q\|_{L^2(\R)}\) in the focusing case.
There exist constants \(c>0\), \(L<\infty\) and \(R_0\ge2\),
depending only on \(s,M\), such that for \(R\ge R_0\), every
solution in \(X^s([0,T])\) with \(\|u(0)\|_2\le M\) and
\(\|u(0)\|_{H^s}\le R^s\) satisfies
\[
 \|u\|_{L^6([0,T]\times\T)}\le L
 \quad \left(0<T\le \frac{c}{\log R}\right)
\]
provided that the solution exists on \([0,T]\).
\end{proposition}
\begin{proof}
\firstproofstep{1}{Euclidean nonlinear profiles}
If the assertion were false, we could choose counterexamples with
\(c=1/n\), \(L=n\) and \(R_0=\max(2,n)\). This would give \(R_n\ge R_0\) and
solutions \(u_n\) on \(J_n=[0,T_n]\) satisfying the stated
initial bounds with \(R=R_n\), \(T_n\log R_n\le 1/n\) and
\(\|u_n\|_{L^6(J_n)}>n\). For the projected data
\(f_n=P_nu_n(0)\), the Sobolev bound gives
\(\|P_{>CR_n}f_n\|_2\le C^{-s}\), which implies \eqref{nl:tight}.
Moreover, writing \(m_n=\#([-R_n^2,R_n^2]\cap\Z)\), we have
\[
 T_n\log(2+m_n)\lesssim T_n\log R_n\le \frac{1}{n}.
\]
Thus the product on the left tends to zero, as required for
the inverse estimate. The second assertion of
Proposition~\ref{nl:decomp} now gives a decomposition of \(f_n\)
with the common projection \(P_n\).

Passing to a common subsequence, we may assume that
\(a_j=\lim_n(-\lambda_{jn}^2t_{jn})\) exists for each profile.
We associate to \(\phi_j\) the solution \(U_j\) on the line of
the integral equation
\[
 U_j(\sigma)=S_\R(\sigma)\phi_j-iD_{a_j}F(U_j)(\sigma).
\]
For finite \(a_j\) we prescribe the datum \(S_\R(a_j)\phi_j\) at
time \(a_j\). When \(a_j=-\infty\), we instead construct the
incoming solution by contraction on a negative half-line where
the free \(L^6\) norm is sufficiently small. The dual Strichartz
estimate then bounds
\(\|U_j(\sigma)-S_\R(\sigma)\phi_j\|_2\) by
\(C\|U_j\|_{L^6((-\infty,\sigma]\times\R)}^5\), which tends to
zero as \(\sigma\to-\infty\). In both cases, mass conservation
and the mass decomposition give
\(\|U_j(\sigma)\|_2=\|\phi_j\|_2\le M\). Thus every profile lies
in the range of Dodson's scattering results
\cite{DodsonF,DodsonD}, including the strict mass restriction in
the focusing case. In particular, each \(U_j\) extends globally
with finite \(L^6(\R^2)\) norm. Since
\(\sum_j\|\phi_j\|_2^2\le M^2\), the small-data bound
\(\|U_j\|_6\lesssim\|\phi_j\|_2\) applies to all but finitely
many profiles, so
\[
 B=1+\left(\sum_j\|U_j\|_{L^6(\R^2)}^6\right)^{\frac{1}{6}}<\infty .
\]

\proofstep{2}{Error in the projected equation}
To transfer this bound to the torus, set
\(v_n^m=\sum_{j\le m}E_{jn}U_j\), retaining all profiles
if fewer than \(m\) occur and interpreting an empty sum as zero.
For fixed \(m\), \eqref{nl:additive} at \(p=6\) gives
\[
 \|v_n^m\|_{L^6(J_n)}^6
 =\sum_{j\le m}\|E_{jn}U_j\|_{L^6(J_n)}^6+o_n(1)
 \le (B-1)^6+o_n(1).
\]
For each mixed term in \(F(v_n^m)\), applying \eqref{nl:product}
to two distinct profiles and bounding the other three in \(L^6\)
gives convergence to zero in \(L^{6/5}\).
We control the corresponding projected
Duhamel integrals by \eqref{nl:ret}. For the terms involving a
single profile, the identity \(F(E_{jn}U_j)=E'_{jn}F(U_j)\)
allows us to use \eqref{nl:comparelinear} and \eqref{nl:duh}.
Summing the resulting estimates for fixed \(m\) gives
\[
 \|v_n^m-S(t)f_n+iP_n\mathcal D_0 F(v_n^m)\|_{L^6(J_n)}
 \le \|S(t)r_n^m\|_{L^6(J_n)}+o_{n\to\infty}(1).
\]
Since the error may depend on \(m\), we first take the upper limit
in \(n\) and then use \eqref{nl:remainder} to obtain
\begin{equation}\label{nl:defect}
 \lim_{m\to\infty}\limsup_n
 \|v_n^m-S(t)f_n+iP_n\mathcal D_0 F(v_n^m)\|_{L^6(J_n)}=0 .
\end{equation}

\proofstep{3}{Comparison with the periodic solution}
With \(B\) fixed independently of \(m\), take \(n\) so large that
\(\|u_n\|_{L^6(J_n)}>n>B+1\). Let \(I_n\subset J_n\)
be the initial interval ending when the spacetime norm of \(u_n\)
first reaches \(B+1\). On \(I_n\), Proposition~\ref{nl:persist}
and Lemma~\ref{nl:localflow} with this fixed bound give
\[
 \|u_n-S(t)f_n+iP_n\mathcal D_0 F(u_n)\|_{L^6(I_n)}
 =\|(1-P_n)u_n\|_{L^6(I_n)}\le C_{s,B+1}R_n^{-s}=o(1).
\]
For fixed \(m\), Step~2 gives \(\|v_n^m\|_{L^6(J_n)}\le B\)
for large \(n\). Suppose that the \(L^6(I_n)\) norms of the
two errors in the projected equation sum to at most \(\gamma\).
Given a small
\(\delta>0\), we partition \(I_n\) according to the integral of
\(|u_n|^6+|v_n^m|^6\) into
\(P\le 1+C(B+1)^6\delta^{-6}\) subintervals on each of which
the sum of the two \(L^6\) norms is at most \(\delta\). Denote the
\(L^6\) norm of the difference on the \(p\)-th subinterval by
\(d_p\). Subtracting the two approximate integral equations and
retaining the contributions from all preceding subintervals yields
\[
 d_p\le \gamma+C\delta^4\sum_{h\le p} d_h
\]
by \eqref{nl:ret} on \(I_n\) applied to the difference of the
nonlinearities restricted to each subinterval, together with the
pointwise Lipschitz estimate for \(F\). Choosing \(C\delta^4<1/2\)
allows us to absorb the term with \(h=p\), and induction gives
\[
 d_p\le 2\gamma(1+2C\delta^4)^{p-1},\quad
 \|u_n-v_n^m\|_{L^6(I_n)}
 \le 2P^{\frac{1}{6}}\gamma(1+2C\delta^4)^{P-1}.
\]
Since \(P\) is bounded in terms of \(B\) and \(\delta\) alone,
we can choose \(\gamma\) so that the last expression is less
than \(1/2\). We then fix \(m\) by \eqref{nl:defect} and take
\(n\) large using the high-frequency estimate. Combining the
resulting comparison with \(\|v_n^m\|_{L^6(J_n)}\le B\) gives
\(\|u_n\|_{L^6(I_n)}<B+1/2\), contrary to the definition of \(I_n\).
\end{proof}

\subsection{Global existence and the focusing threshold}

The length of the interval in Proposition~\ref{nl:bound}
allows us to iterate even if the Sobolev norm grows by a fixed
factor at each step.
\begin{proof}[Proof of Theorem~\ref{gwp}]
Fix \(M_0>0\) with \(M_0\ge\|u_0\|_2\) and, in the focusing case,
\(M_0<\|Q\|_{L^2(\R)}\). Take \(M=M_0\) in
Proposition~\ref{nl:bound}. Decreasing \(c\) to at most one
and increasing \(R_0\) if necessary, we combine this estimate
with Proposition~\ref{nl:persist} and Lemma~\ref{nl:localflow}
to obtain, for \(R\ge R_0\) and \(\|u_0\|_{H^s}\le R^s\),
\[
 \sup_{0\le t\le \frac{c}{\log R}}\|u(t)\|_{H^s}\le C_{s,M}R^s .
\]
Initially this estimate holds on every closed initial subinterval
on which the solution exists. Since the local lifespan is bounded
below on bounded subsets of \(H^s\), the estimate itself guarantees
extension to the right endpoint.

To iterate, choose \(R=\max(R_0,\|u(0)\|_{H^s}^{1/s})\) and
\(D>1\) with \(D^s\ge C_{s,M}\). By conservation of mass and time
translation, the bound at the end of each step supplies the
initial bound for the next step with \(R_j=D^jR\). The increments
\(\frac{c}{\log R+j\log D}\) have divergent sum, so the solution exists
for all positive times. Complex conjugation and time reversal
give the extension to negative times. Indeed, for continuous
solutions this transformation conjugates and reverses the
interaction coefficients, interchanging \(k\) and \(-k\).
Reversing the partition preserves the sum of squared increments,
and the original \(V^2\) norm controls the new initial value.

Every compact time interval is covered by finitely many steps.
Joining the variation norms on adjacent intervals as in the proof
of Proposition~\ref{nl:persist} puts the solution in \(X^s\)
on the whole interval. Applying \eqref{nl:smalltime} on a finite
partition into intervals of length at most one gives \(u\in L^6\)
and hence \(F(u)\in L^{6/5}\). The group property of \(S(t)\)
then joins the local Duhamel formulas, showing that \(u\) is a
mild solution and therefore a distributional solution. Conversely,
Proposition~\ref{auto:uniq} places any competing distributional
solution in the same uniqueness class up to and including the
initial time.

For data in a bounded set satisfying the mass condition we may
choose the same initial \(R\). The number of steps covering
\([-A,A]\) then depends only on \(R,s,M_0,A\), giving a uniform
\(H^s\) bound there. Lemma~\ref{nl:localflow} supplies a common
lifespan and Lipschitz constant, so finite iteration in both
directions gives the asserted Lipschitz estimate. For smooth
data, solutions at integer regularities \(k>s\) agree by
uniqueness. Approximation by Fourier truncations therefore
identifies the flow with the unique continuous extension of
the smooth flow.
\end{proof}

\Needspace{4\baselineskip}
\begin{remark}[Sharpness of the focusing mass threshold]\label{rem:focusing-threshold}
Although spatially constant solutions exist globally at every mass,
Theorem~\ref{gwp} cannot hold for all data of mass \(M_{\R}(Q)\)
when \(\mu=-1\). Indeed, the example of Ogawa and Tsutsumi
\cite{OT}, as stated in \cite[Theorem~4]{BGT}, gives a smooth
solution on \([0,T_*)\times\T\) with \(0<T_*<\infty\) such that
\[
 |u(t,x)|^2\,dx\rightharpoonup M_{\R}(Q)\,\delta_{x_*}
       \quad\text{as }t\uparrow T_*
\]
in the sense of measures. By mass conservation, testing this
convergence against \(1\) gives \(M(u(0))=M_{\R}(Q)\).
If \(u(t)\) converged strongly in \(L^2(\T)\) to some \(f\) as
\(t\uparrow T_*\), then \(|u(t)|^2\) would converge to \(|f|^2\)
in \(L^1(\T)\), contradicting concentration at a point.
For any \(s>0\), a global \(C_tH^s_x\) distributional solution
with the same initial datum would agree with \(u\) on every
interval \([0,T]\), \(0<T<T_*\), by Proposition~\ref{auto:uniq}
and would therefore provide precisely such a strong \(L^2\) limit.

To obtain arbitrarily short forward lifespans at this same mass,
choose \(0<t_n\uparrow T_*\) and take \(u(t_n)\) as initial data.
The corresponding solutions \(u_n(t)=u(t_n+t)\) blow up at times
\(T_*-t_n\downarrow0\) and admit no continuous \(L^2\) extension
through those times.
\end{remark}

\section*{Acknowledgments}
Lei Zhang's work was partially supported by the National Key Research and Development Program of China (Grant No.~2023YFC2206100), the National Natural Science Foundation of China (Grant No.~12231008), and the Fundamental Research Funds for the Central Universities (Grant No.~2026BRSXB003).  Fan Xu's work was partially supported by the China Postdoctoral
Science Foundation (Grant No.~2026M801181) and the Postdoctoral
Fellowship Program of China Postdoctoral Science Foundation
(Grant No.~GZC20261670).

\Needspace{11\baselineskip}
\section*{Declarations}
\noindent\textbf{Data availability.} No datasets were generated or analyzed in this study.

\noindent\textbf{Competing interests.} No competing interests have been reported.

\noindent\textbf{Use of generative AI.} OpenAI Codex assisted in developing and checking parts of the mathematical arguments and in editing the manuscript, especially the sharp short-time Strichartz estimate and its inverse in Theorem 1.2. The authors take responsibility for the final content.

\Needspace{8\baselineskip}
\begingroup
\linespread{1}\selectfont

\endgroup
\end{document}